\documentclass{amsart}

\usepackage[a4paper,top=3cm,bottom=3cm,left=2.8cm,right=2.8cm]{geometry}

\usepackage[english]{babel}
\usepackage{hyperref,amssymb,amsmath,amsthm,color,mathtools,tikz,float,subfig,dirtytalk,csquotes,orcidlink,enumitem}
\usetikzlibrary{patterns, decorations.pathreplacing, calc}

\numberwithin{equation}{section}

\newcommand{\anor}[1]{\left\|#1\right\|_{*}}
\newcommand{\Mts}{M_{d,s}}

\newtheorem{example}{Example}[section]
\newtheorem{ex}[example]{Example}
\newtheorem{dhef}[example]{Definition}
\newtheorem{lemma}[example]{Lemma}

\newtheorem{prop}[example]{Proposition}
\newtheorem{theo}[example]{Theorem}
\newtheorem{cor}[example]{Corollary}
\theoremstyle{definition}
\newtheorem{remark}[example]{Remark}

\def\elle#1{L^{#1}}
\def\elleom#1{L^{#1}(\Omega)}

\def\BVom{BV(\Omega;\{-1,1\})}
\def\Sd{\mathbb{S}^{d-1}}
\renewcommand{\phi}{\varphi}
\def\Der#1{\nabla^{(#1)}}

\newlist{assumption}{enumerate}{1}
\setlist[assumption,1]{label=(\roman*),ref=(\roman*)}

\def\H{{\mathcal{H}^{d-1}}}

\def\io{\int_\Omega}

\def\norma#1#2{ \|#1 \|_{#2}}
\def \e{\varepsilon}
\def\Hks{H^{k+s}(\Omega)}

\def\semin#1#2{ [#1 ]_{#2}}

\def\N{\mathbb{N}}
\def\Z{\mathbb{Z}}

\def\R{\mathbb{R}}

\newcommand{\abs}[1]{\big|#1\big|}
\newcommand{\labs}[1]{|#1|}
\newcommand{\norm}[1]{\left\|#1\right\|}

\DeclareRobustCommand{\rchi}{{\mathpalette\irchi\chi}}
\newcommand{\irchi}[2]{\raisebox{\depth}{$#1#2$}}

\makeatletter

\def\author@andify{\nxandlist{\unskip,\penalty-1 \space\ignorespaces}%
  {\unskip,\penalty-1 \space\ignorespaces}{\unskip,\penalty-2 \space\ignorespaces}}
\makeatother

\title[nonlocal gradient theory of phase-transitions]{Higher-order nonlocal gradient theory of phase transitions: the higher-dimensional case}
\author{Andrea Braides
\orcidlink{0000-0003-1612-2785}}\email{braides@mat.uniroma2.it}
\address{Department of Mathematics, University of Rome Tor Vergata, via della Ricerca Scientifica 1, 00133, Rome, Italy}
\author{Marco Picerni
\orcidlink{0009-0004-4364-4831}}\email{mpicerni@sissa.it}
\address{SISSA, via Bonomea 265, 34136, Trieste, Italy}

\begin{document}

\begin{abstract}
    We compute the $\Gamma$-limit, under the appropriate scaling, of a double-well functional perturbed by a squared Gagliardo seminorm of order $k+s$ built on an arbitrary, possibly non-Euclidean norm of $\R^d$. Compactness is proved by a slicing argument, and the $\Gamma$-limit is an anisotropic surface energy whose density is given by a $d$-dimensional cell formula. By a Fourier argument on the periodicity cell, this density is bounded from above and from below by explicit multiples of the one-dimensional surface tension. For the Euclidean norm, the two bounds coincide: the surface tension is an explicit multiple of the one-dimensional one, one-dimensional profiles are optimal, and the limits of the suitably normalised surface tension as $s\to0^+$ and $s\to1^-$ follow from the one-dimensional case. The two $\Gamma$-limit inequalities rest on two tools of independent interest: a modification theorem, which replaces a competitor by one that coincides with a mollified interface near the boundary of a cell at a controlled cost in energy, and a localised interpolation estimate, which controls all the derivatives of intermediate order, at the natural scaling, by the energy on a slightly larger set, for every kernel in the class considered here and with no additive constant. 
\end{abstract}

	 \maketitle
\section{Introduction}

Singular perturbations are widely used to select minimizers in non-convex variational problems where multiple minimizers exist. In phase-transition theories, these problems often involve an integral functional that depends on a scalar variable $u$ through a ``double-well potential'' $W$, which has two distinct minimizers $\alpha$ and $\beta$. A classical example is the Cahn--Hilliard theory \cite{CahnHilliard}, where the energy functional is perturbed by a term involving the gradient of $u$ and dependent on a small-parameter:
\begin{equation}\label{CH}
\int_\Omega W(u)dx + \e^{2}\int_\Omega |\nabla u|^2 dx.
\end{equation}
As $\e \to 0$, minimizers under a volume constraint converge to functions that take only the values $\alpha$ and $\beta$, with an interface between the phases that minimizes the perimeter of the set $\{u=\alpha\}$ in $\Omega$. This minimal-interface criterion, initially conjectured by Gurtin \cite{Gurtin}, was proved by Modica \cite{Modica}, using the $\Gamma$-convergence results of a previous seminal paper by Modica and Mortola \cite{ModicaMortola} (cf. \cite{DalMasoBook, BraidesBook}). The result states that functionals obtained by suitably rescaled functionals \eqref{CH} $\Gamma$-converge to the functional
\begin{equation}
m_W \,\text{Per}(\{u=\alpha\};\Omega),
\end{equation}
defined on a class of functions only taking the values $\alpha$ and $\beta$,
where Per$(A;\Omega)$ denotes the perimeter of $A$ in $\Omega$, and the surface tension $m_W$ is determined solely by $W$. A way to characterize $m_W$ is by solving the one-dimensional minimization problem
\begin{equation}
m_W = \min \Big\{ \int_{-\infty}^{+\infty} \left(W(v) + |v'|^2 \right) dt : v(-\infty)=\alpha,\ v(+\infty)=\beta \Big\}
\end{equation}
(see \cite{FonsecaTartar}). It is customary to suppose that $\alpha=-1$ and $\beta=1$, which is not restrictive, and we will adapt this convention in the rest of the paper.

The classical Cahn--Hilliard model (and the related result in \cite{Modica})  has been extended in various directions, including higher-order gradient perturbations \cite{FonsecaMantegazza, BDS-higherorder}:
\begin{equation}
\int_\Omega W(u)dx + \e^{2k}\io|\nabla^{(k)} u|^2dx.
\end{equation}
Interestingly, the corresponding surface tension remains independent of the dimension of the ambient space, provided that the norm used on the $k$-tensors is orthogonally invariant; that is, invariant under the natural action of the orthogonal group. In particular, such a norm satisfies $\abs{\nu^{\otimes k}}=\abs{e_1^{\otimes k}}$ for every $\nu\in\Sd$, which (after normalisation) is what makes the energy of a one-dimensional profile $u(x)=v(x\cdot\nu)$ equal to the one-dimensional energy of $v$. 

Motivated by nonlocal variational problems, fractional Sobolev perturbations have also been considered, leading to functionals of the form
\begin{equation}\label{F-e-s}
\int_\Omega W(u)dx+ \e^{2s}\semin{u}{H^{s}(\Omega)}^2
\end{equation}
where $\semin{u}{H^{s}(\Omega)}$ denotes the Gagliardo seminorm in the fractional Sobolev space $H^{s}(\Omega)$ with $s \in (0,1)$. 
These functionals exhibit, after scaling by $1/\e$, different behaviours depending on the value of $s$. For $s > 1/2$, the $\Gamma$-limits are of perimeter type, with a surface tension $m_s$ depending on $s$, and for $s<1/2$, the $\Gamma$-limit is of fractional perimeter type \cite{PVi-GammaLim-s01,SVa-nonlocal-ext}. For $s=1/2$, a further logarithmic scaling is needed to obtain a meaningful $\Gamma$-limit, which is a perimeter-type functional \cite{ABS, ABS-full}. In \cite{Picerni-s12},  the third author characterized the asymptotic behaviour of the surface tensions $m_s$ at $s=1/2$, thus establishing (in combination with \cite{ADpM-FracPer}) a continuity result of $\Gamma$-limits for all $s\in(0,1)$.

A significant recent development by Solci \cite{Solci-higherorder} established that, in dimension one, higher-order fractional perturbations also admit a perimeter-type $\Gamma$-limit, and that functionals can be slightly modified in such a way that the corresponding surface tension $m_s$ is a continuous function for $s\in(\frac12,+\infty)$. For the higher-dimensional case, we mention the work of Dal Maso, Fonseca, and Leoni \cite{DalFonLeo16} dealing with similar results for anisotropic perturbations of higher order $1+s$, showing that the functionals 
\[
\mathcal{F}_{\e}(u):=\frac{1}{\e} \int_{\Omega} W(u(x)) d x+\e^{1+2s} \int_{\Omega} \int_{\Omega} J_{\e}(x-y)|\nabla u(x)-\nabla u(y)|^2 d x d y,
\]
with $J$ an anisotropic convolution kernel satisfying suitable growth conditions, $\Gamma$-converge to an anisotropic perimeter functional.

\bigskip
    In this work, we investigate a class of functionals that incorporate general higher-order nonlocal perturbations given by $H^{k+s}$ Gagliardo seminorms in dimension $d>1$
    \begin{equation}\label{intro:def:functional}
    F_\e(u) = \frac{1}{\e} \int_\Omega W(u)dx + \e^{2(k+s)-1} \int_\Omega \int_\Omega \frac{|\nabla^{(k)} u(x) - \nabla^{(k)} u(y)|^2}{\anor{x-y}^{d+2s}} dx dy,
    \end{equation}
    where $k\ge1$ is an integer, $s\in(0,1)$, $\Omega \subset \mathbb{R}^d$ is an open and bounded set, and $\anor\cdot$ is an arbitrary norm on $\R^d$. The integer $k$ and the exponent $s$ are fixed throughout the paper.
     Our main result (Theorem~\ref{Theo:Gammalimit}) establishes that these functionals $\Gamma$-converge in $\elleom2$ to the anisotropic perimeter functional
    \[
    F(u)=\int_{S_u}\psi(\nu_u)\,d\H ,\qquad u\in\BVom ,
    \]
    whose surface tension $\psi$ is given by the $d$-dimensional cell formula \eqref{gamma:psi}. 

    Slicing remains the tool that yields compactness, exactly as for $k+s\le1$; what changes is the description of the limit. For $k+s\le1$, the surface tension is the value of a one-dimensional optimal profile problem, and the slicing that gives compactness also identifies it. In our case, it is given instead by a cell formula in $\R^d$, and slicing alone does not reduce it to a one-dimensional problem. This is done using a Fourier argument on the periodicity cell (Proposition~\ref{Prop:1d-reduction}), which shows that for every $\nu\in\Sd$
    \[
    \underline\kappa_\nu^{\frac1{2(k+s)}}\,m^1_{k+s}\ \le\ \psi(\nu)\ \le\ \kappa_\nu^{\frac1{2(k+s)}}\,m^1_{k+s} ,
    \]
    where $m^1_{k+s}$ is the one-dimensional surface tension of \cite{Solci-higherorder}, and $\underline\kappa_\nu\le\kappa_\nu$ are explicit constants that depend only on $\nu$, $d$, $s$, and $\anor\cdot$. The upper bound is attained by one-dimensional profiles; the lower bound follows by comparing the Fourier symbol of the kernel with that of its restriction to the lines of direction $\nu$. The two constants coincide for the Euclidean norm, so that
    \[
    m^d_{k+s}=\kappa_{d,s}^{\frac1{2(k+s)}}\,m^1_{k+s},\qquad \kappa_{d,s}=\frac{\pi^{\frac{d-1}2}\,\Gamma(\frac12+s)}{\Gamma(\frac d2+s)} ,
    \]
    and every minimiser of the cell problem is one-dimensional; if $s\ge\frac12$, they also coincide in every direction $\nu$ such that $\anor\cdot$ is invariant under the reflection across $\Pi_\nu$. The Euclidean case is an analog for $k+s>1$ in the periodic setting of the cell formula of the result of Palatucci, Savin, and Valdinoci \cite{PSV13} that the one-dimensional minimiser is a minimiser in every dimension; their proof relies on a sliding argument, which is not available for higher-order problems. As a further consequence, in the Euclidean case, the behaviour of the surface tension as $s\to0^+$ and $s\to1^-$ reduces to the one-dimensional one: suitably normalised, $m^d_{k+s}$ converges to the surface tension of the local problem of order $k$ as $s\to0^+$, and to that of order $k+1$ as $s\to1^-$ (Corollary~\ref{Cor:endpoints}), as in dimension one \cite{Solci-higherorder}.

    Two additional points deserve to be emphasized. First, we believe that the interpolation estimate of Section~\ref{Sec:interpolation} is of independent interest: it controls $\e^{2\ell-1}\norma{\Der\ell u}{\elle2(A)}^2$ by the energy on a slightly larger set for every intermediate order $\ell\le k$, for every kernel in the class of \cite{DalFonLeo16}, and without extending $u$ outside the domain. Second, the moment condition on the kernel for problems of order $k\ge1$ is $\int(1\wedge\abs z^2)J(z)dz<+\infty$ rather than $\int(\abs z\wedge\abs z^2)J(z)dz<+\infty$. This restores the whole range $s\in(0,1)$, which in \cite{DalFonLeo16} was restricted to $s>\frac12$ (see Remark~\ref{Rmk:moment}).

\smallskip
    The paper is organised as follows. In Section~\ref{Sec:compactness} we prove a slicing lemma for higher-order Gagliardo seminorms and the compactness theorem. Section~\ref{Sec:interpolation} contains the localised interpolation estimate, and Section~\ref{Sec:modification} contains the modification theorem. In Section~\ref{Sec:Gammalimit} we introduce the cell formula, prove the one-dimensional bounds of Proposition~\ref{Prop:1d-reduction} and their consequences for $s\to0^+$ and $s\to1^-$ (Corollary~\ref{Cor:endpoints}), the bounds and the continuity of $\psi$, and the $\Gamma$-liminf and $\Gamma$-limsup inequalities, which together give Theorem~\ref{Theo:Gammalimit}.

\subsection{Notation}If $A$ is a set, then $\chi_A$ denotes the characteristic function of $A$; that is, $\chi_{A}(y)=1$ for $y \in A$ and $\chi_{A}(y)=0$ for $y \notin A$. 
Throughout the paper, $d>1$ and $k\ge1$ are fixed integers, and $s\in(0,1)$ is a fixed exponent. Given two vectors $x$ and $y$ in $\R^d$, the symbol $x\cdot y$ denotes their scalar product, and $\abs x:=(x\cdot x)^{1/2}$ denotes the Euclidean norm. 
$\Sd$ denotes the unit sphere in $\R^d$. Given $\nu\in\Sd$, we define the orthogonal hyperplane to $\nu$ as
\[
\Pi_\nu=\{y\in \R^d\mid y\cdot\nu=0\}.
\]
Often, given an orthonormal basis $e_1,\dots,e_d$ of $\R^d$, we write $\Pi_j$ instead of $\Pi_{e_j}$.
Moreover, given an open set $\Omega$, a measurable function $u:\Omega\to\R$, a vector $\nu\in\Sd$, and $y\in\Pi_{\nu}$, we use the notation
\[\Omega_{y,\nu}=\{t\in \R\mid y+t\nu\in\Omega\}\]
and define the function $u_{y,\nu}\colon\Omega_{y,\nu}\to\R$ as $u_{y,\nu}(t)=u(y+t\nu)$ (the {\em section} of $u$ on the one-dimensional set $\Omega_{y,\nu}$).
For a linear map $L:\R^d\to\R^d$, we write
\[\norm L:=\sup\{\abs{Lz}:\abs z\le1\}\]
for the operator norm induced by the Euclidean norm. Whenever an operator norm appears without further specification, it is this. Throughout, $\anor\cdot$ denotes a fixed norm on $\R^d$, and $c_{\anor\cdot},C_{\anor\cdot}>0$ are such that $c_{\anor\cdot}\abs z\le\anor z\le C_{\anor\cdot}\abs z$ for every $z\in\R^d$.

We use standard notation for the spaces of functions of bounded variation $BV(\Omega)$, for sets of finite perimeter, for Lebesgue spaces $L^p(\Omega)$, and for Sobolev spaces $W^{k,p}(\Omega)$, for $p\ge 1$ and $k\in \N$ (with the usual convention that $W^{0,p}=L^p$). $L^0(\Omega)$ denotes the space of measurable functions equipped with the distance given by convergence in measure.
For $k\in \N$ and $s\in(0,1)$, the space $W^{k+s,p}(\Omega)$ is the fractional Sobolev space of functions in  $W^{k,p}(\Omega)$ such that each of the $k$-th order derivatives belongs to 
$W^{s,p}(\Omega)$. Moreover, if $p=2$, we use the notation $H^{k+s}$ for $W^{k+s,2}$. We refer to \cite{MR4567945} for an introduction to these spaces and for the relevant notation. In particular, 
\[\semin{u}{W^{k+s,p}(\Omega)}^p=\int_\Omega\int_\Omega \frac{|\nabla^{(k)}u(x)-\nabla^{(k)}u(y)|^p}{|x-y|^{d+sp}}dxdy\]
will denote the $k$-th order Gagliardo seminorm. Throughout, the norm on $k$-th order tensors appearing in the integral is the Hilbert--Schmidt (Frobenius) norm, $\abs T^2=\sum_{i_1,\dots,i_k}T_{i_1\cdots i_k}^2$. 

Every $R$ in the orthogonal group $O(d)$ acts on $k$-tensors by
\[
\big(R^{\otimes k}T\big)[w_1,\dots,w_k]:=T\big[R^{-1}w_1,\dots,R^{-1}w_k\big],\qquad w_1,\dots,w_k\in\R^d,
\]
We call a norm on $k$-tensors \emph{orthogonally invariant} when $\abs{R^{\otimes k}T}=\abs T$ for every $R\in O(d)$ and every $T$. The Hilbert--Schmidt norm is orthogonally invariant because $R^{\otimes k}$ is an orthogonal transformation of $(\R^d)^{\otimes k}$ for the Hilbert--Schmidt scalar product. This convention is fixed once and for all and is used through the following two consequences. First, $\abs{\nu^{\otimes k}}=\abs\nu^k=1$ for every $\nu\in\Sd$, so that a profile depending on one variable only, $u(x)=v(x\cdot\nu)$, satisfies $\abs{\Der ku(x)}=\abs{v^{(k)}(x\cdot\nu)}$ with no factor depending on the direction $\nu$. Secondly, the norm is orthogonally invariant, and this is what makes the rotation identity in the proof of Proposition~\ref{Prop:psi-continuity} exact rather than approximate. 
 $\operatorname{Sym}^k(\R^d)$ denotes the space of symmetric $k$-tensors on $\R^d$, and for $T\in\operatorname{Sym}^k(\R^d)$ and $\xi\in\Sd$, we write $T[\xi^{\otimes k}]$ for the value of $T$ on $(\xi,\dots,\xi)$; accordingly, $\partial^{(k)}_\xi u:=\Der ku\,[\xi^{\otimes k}]$ is the $k$-th derivative of $u$ in the direction $\xi$.

\section{Compactness}\label{Sec:compactness}
In this section, we assume that $\Omega$ is an open subset of $\R^d$, and we consider the following conditions on the double-well potential $W$ appearing in \eqref{intro:def:functional}.
\begin{assumption}[label={\rm(W\arabic*)},ref={\rm(W\arabic*)}]
    \item\label{HP1:W wells} $W:\R\to[0,+\infty)$ is a continuous function with $W(z)=0$ if and only if $z\in\{-1,1\}$;
    \item\label{HP1:W coercive} $W(z)\geq \min\{\alpha_W(\abs{z}-1)^2, \beta_W\}$ for every $z\in\R$, with $\alpha_W$, $\beta_W>0$.
\end{assumption}
Assumption \ref{HP1:W coercive} will be strengthened in Section~\ref{Sec:interpolation} (see \ref{HP2:W quadratic} below), where further hypotheses on $W$ are introduced; the results of this section only use \ref{HP1:W wells} and \ref{HP1:W coercive}. We recall the following slicing result.
\begin{lemma}\label{Lemma:Slicing}
    Assume that $u\in W^{k+s,p}(\Omega)$. Then for $\H$-almost every  $\nu\in\mathbb{S}^{d-1}$ and $\H$-almost every  $y\in\Pi_\nu$, the function
    $u_{y,\nu}$
    belongs to $W^{k+s,p}(\Omega_{y,\nu})$, with $\Omega_{y,\nu}=\{t\in\R\mid y+t\nu\in\Omega\}$, and the following hold:
    \begin{equation}\label{slicing:derivatives}
        \int_{\Pi_\nu}\int_{\Omega_{y,\nu}} \Big(\abs{u_{y,\nu}}^p+\sum_{\ell=1}^k|u_{y,\nu}^{(\ell)}|^p\Big)\,dt\,d\H(y)<+\infty,
    \end{equation}
    \begin{multline}\label{slicing:seminorm}
        \int_\Omega\int_\Omega\frac{\abs{\partial^k_{\mathbf i} u(x)-\partial^k_{\mathbf i} u(x')}^p}{\anor{x-x'}^{d+sp}}dx\,dx'
        \\=
        \frac{1}{2}\int_{\mathbb{S}^{d-1}}\anor{\nu}^{-(d+sp)}\int_{\Pi_\nu}\int_{\Omega_{y,\nu}}\int_{\Omega_{y,\nu}}\frac{\abs{\partial^k_{\mathbf i}u(y+t\nu)-\partial^k_{\mathbf i}u(y+\tau\nu)}^p}{\abs{t-\tau}^{1+sp}} dt\,d\tau \,d\H(y)\,d\H(\nu)
    \end{multline}
    for every partial derivative of order $k$ of $u$, $\partial^k_{\mathbf i} u=\partial_{x_{i_1}}\cdots \partial_{x_{i_k}}u$ with $\mathbf i=(i_1,\dots,i_k)\in\{1,\dots,d\}^k$.
\end{lemma}
\begin{proof}
    All the integrands below are non-negative and Borel measurable, extended by $0$ outside $\Omega$. Hence, we can apply Fubini--Tonelli theorem without furthert integrability assumption.

    \emph{Step $1$ (sections of Sobolev functions).}  Fix $\nu\in\Sd$ and $R\in O(d)$ with $Re_d=\nu$. The function $\tilde u:=u\circ R$ belongs to $W^{k,p}(R^{-1}\Omega)$, and $\Der j\tilde u(x)[w_1,\dots,w_j]=\Der ju(Rx)[Rw_1,\dots,Rw_j]$ for $j\le k$; 
    in particular $\partial^{(j)}_{e_d}\tilde u(x)=\partial^{(j)}_\nu u(Rx)$. For $j\le k-1$, the function $\partial^{(j)}_{e_d}\tilde u$ belongs to $W^{1,p}(R^{-1}\Omega)$,
    has a representative of it that is locally absolutely continuous on $\H$-almost every line parallel to $e_d$, with classical derivative equal to $\partial^{(j+1)}_{e_d}\tilde u$ almost everywhere on that line. Since the indices $j$ are finitely many, and two representatives of the same function coincide almost everywhere on $\H$-almost every line by Fubini's theorem, the restriction of $\tilde u$ to $\H$-almost every line parallel to $e_d$ belongs to $W^{k,p}_{\rm loc}$, and its $j$-th derivative is the restriction of $\partial^{(j)}_{e_d}\tilde u$. Finally, $R$ maps $\Pi_{e_d}$ isometrically onto $\Pi_\nu$, and the lines parallel to $e_d$ onto those parallel to $\nu$. Hence, for $\H$-almost every $y\in\Pi_\nu$, the section $u_{y,\nu}$ belongs to $W^{k,p}_{\rm loc}(\Omega_{y,\nu})$, and for every $\ell\in\{0,\dots,k\}$
    \begin{equation}\label{slicing:chainrule}
        (u_{y,\nu})^{(\ell)}(t)=\partial^{(\ell)}_\nu u(y+t\nu)=\Der\ell u(y+t\nu)\big[\nu^{\otimes\ell}\big]
        \qquad\text{for almost every }t\in\Omega_{y,\nu}.
    \end{equation}
    Since $\abs{T[\nu^{\otimes\ell}]}\le\abs T$ for $\abs\nu=1$, Fubini's theorem and \eqref{slicing:chainrule} yield
    \[
    \begin{split}
    \int_{\Pi_\nu}\int_{\Omega_{y,\nu}}\Big(\abs{u_{y,\nu}}^p+\sum_{\ell=1}^k\abs{u^{(\ell)}_{y,\nu}}^p\Big)dt\,d\H(y)
    &=\int_\Omega\Big(\abs u^p+\sum_{\ell=1}^k\abs{\partial^{(\ell)}_\nu u}^p\Big)dx\\
    &\le\norma u{\elleom p}^p+\sum_{\ell=1}^k\norma{\Der\ell u}{\elleom p}^p,
    \end{split}
    \]
    which is finite and proves \eqref{slicing:derivatives} for every $\nu$. 

    \emph{Step $2$ (formula of a change of variables).} We claim that for every Borel function $G:\R^d\times\R^d\to[0,+\infty]$
    \begin{eqnarray}\label{slicing:BP}
       &&\hskip-.5cm \int_{\R^d}\int_{\R^d}G(x,x')\,dx\,dx'\\ \nonumber
        &&=\int_{\Sd}\int_{\Pi_\nu}\iint_{\{t<\tau\}}G(y+\tau\nu,y+t\nu)\,\abs{t-\tau}^{d-1}\,dt\,d\tau\,d\H(y)\,d\H(\nu).
    \end{eqnarray}
    Indeed, the translation $x=x'+z$ and Fubini's theorem give
    $\iint G(x,x')dxdx'=\iint G(x'+z,x')\,dz\,dx'$. We integrate in $z$ in polar coordinates, $z=r\nu$ with $r>0$ and $\nu\in\Sd$, so that $dz=r^{d-1}dr\,d\H(\nu)$, and we split $x'=y+t\nu$ with $y\in\Pi_\nu$ and $t\in\R$, so that $dx'=dt\,d\H(y)$. This gives
    \[
    \int_{\R^d}\int_{\R^d}G(x,x')\,dx\,dx'
    =\int_{\Sd}\int_0^{+\infty}\int_{\Pi_\nu}\int_\R G\big(y+(t+r)\nu,\,y+t\nu\big)\,r^{d-1}\,dt\,d\H(y)\,dr\,d\H(\nu),
    \]
    and the substitution $\tau=t+r$, which maps $\{r>0,\ t\in\R\}$ bijectively onto $\{t<\tau\}$ with unit Jacobian and $r=\tau-t$, turns the two inner integrals into the right-hand side of \eqref{slicing:BP}.

    \emph{Step $3$ (application to the kernel).} Apply \eqref{slicing:BP} to
    \[
    G(x,x'):=\rchi_\Omega(x)\,\rchi_\Omega(x')\,\frac{\abs{\partial^k_{\mathbf i} u(x)-\partial^k_{\mathbf i} u(x')}^p}{\anor{x-x'}^{d+sp}},
    \]
    which is Borel, non-negative, and symmetric. If $x=y+\tau\nu$ and $x'=y+t\nu$ with $y\in\Pi_\nu$, then $x-x'=(\tau-t)\nu$, so the $1$-homogeneity of the norm $\anor\cdot$ gives
    \[
    \frac{\labs{t-\tau}^{d-1}}{\anor{x-x'}^{d+sp}}
    =\frac{\labs{t-\tau}^{d-1}}{\anor{\nu}^{d+sp}\labs{t-\tau}^{d+sp}}
    =\frac{\anor{\nu}^{-(d+sp)}}{\labs{t-\tau}^{1+sp}} .
    \]
    Moreover, $\rchi_\Omega(y+t\nu)=\rchi_{\Omega_{y,\nu}}(t)$ by the definition of $\Omega_{y,\nu}$. Since $G$ is symmetric, exchanging the names of the variables $t$ and $\tau$ shows that the integral over $\{t<\tau\}$ equals the integral over $\{t>\tau\}$, hence one half of the integral over $\R^2$, and \eqref{slicing:BP} becomes exactly \eqref{slicing:seminorm}.

    \emph{Step $4$ (estimates in $W^{k+s,p}$ of the sections).} Write \eqref{slicing:seminorm} for each of the finitely many partial derivatives $\partial^k_{\mathbf i} u$ of order $k$ and sum. The left-hand sides are finite because $u\in W^{k+s,p}(\Omega)$ and $c_{\anor\cdot}\labs z\le\anor z$; therefore, for $\H$-almost every $\nu\in\Sd$ and $\H$-almost every $y\in\Pi_\nu$, all quantities $\semin{(\partial^k_{\mathbf i} u)_{y,\nu}}{W^{s,p}(\Omega_{y,\nu})}$ are finite. By \eqref{slicing:chainrule} with $\ell=k$,
    $(u_{y,\nu})^{(k)}=\sum_{\mathbf i}\nu_{i_1}\cdots\nu_{i_k}\,(\partial^k_{\mathbf i}u)_{y,\nu}$
    is a linear combination, with coefficients bounded by $1$, of those sections, so that $\semin{(u_{y,\nu})^{(k)}}{W^{s,p}(\Omega_{y,\nu})}<+\infty$ as well. Together with Step 1, this gives $u_{y,\nu}\in W^{k+s,p}(\Omega_{y,\nu})$ and concludes the proof.
\end{proof}

\begin{remark}\label{Rmk:slicing-refs}
    Identity \eqref{slicing:BP} is the case ``two points on one line'' of the affine Blaschke--Petkantschin formula, for which we refer to \cite[Theorem 7.2.7]{SchneiderWeil}; the elementary derivation given in Step 2 is that of \cite[Proposition 2.2]{DalFonLeo16}, and for $k=0$ and $\anor\cdot=\labs\cdot$, the whole statement is \cite[Theorem 6.47]{MR4567945}. Step 3 is the only point of Sections~\ref{Sec:compactness}--\ref{Sec:modification} at which the anisotropy of the kernel produces a genuine directional dependence, namely the weight $\anor\nu^{-(d+sp)}$; since $C_{\anor\cdot}^{-(d+sp)}\le\anor\nu^{-(d+sp)}\le c_{\anor\cdot}^{-(d+sp)}$ uniformly in $\nu\in\Sd$, that weight is absorbed by the constants in every estimate of Section~\ref{Sec:interpolation} and of the compactness section, and it survives only in the value of the surface tension, where it produces the anisotropy of $\psi$ (see Section~\ref{Sec:Gammalimit}, and in particular Remark~\ref{Rmk:1d-anisotropic}(iii)).
\end{remark}

We can now prove the following compactness result.

\begin{theo}[Compactness]\label{Theo:compactness}
    Let $W$ satisfy assumptions \ref{HP1:W wells} and \ref{HP1:W coercive}. Assume that $\Omega\subset\R^d$ is open and bounded, that $u_\e\in\Hks$, and that $F_\e(u_\e)\leq S<+\infty$ for all $\e>0$.
    Then, there exists a set $E\subset\Omega$ of finite perimeter such that, up to subsequences, $u_\e$
    converges to $2\rchi_E-1 $ in measure.
    Moreover, if
    \begin{equation}\label{growth_p_W}
        W(z)\geq C_1\labs{z}^p-C_2\quad\text{for some }p\geq1
    \end{equation}
    then the convergence is in $\elleom p$.
\end{theo}

The proof, which follows that of \cite[Theorem 3.1]{DalFonLeo16}, is divided into two steps: in the first part, we prove that the sequence $u_\e$ is precompact with respect to convergence in measure using a slicing technique. In the second step, we use Lemma \ref{Lemma:Slicing} and the one-dimensional results from \cite{Solci-higherorder} to conclude that any limit point of the sequence is of the form \(2\rchi_E-1\) for some set $E$ of finite perimeter. 

We start with a preliminary proposition.
\begin{prop}\label{Prop:Slicing_func_F}
    For every $\e>0$ and $v\in \Hks$, we have
    \begin{equation}
        F_\e(v)\geq \int_{\Sd}\int_{\Pi_\nu} F^{1d}_\e(v_{y,\nu};\Omega_{y,\nu})\,d\H(y)\,d\H(\nu),
    \end{equation}
    where
    \begin{multline}
    F_\e^{1d}(v;\Omega_{y,\nu})\\ \coloneq
    \frac1\e\frac{1}{\H(\Sd)}\int_{\Omega_{y,\nu}}W(v)dt +\e^{2(k+s)-1}\frac{\anor{\nu}^{-(d+2s)}}2\int_{\Omega_{y,\nu}}\int_{\Omega_{y,\nu}}
        \frac{\labs{v^{(k)}(t)-v^{(k)}(\tau)}^2}{\labs{t-\tau}^{1+2s}}dtd\tau.
    \end{multline}
\end{prop}
\begin{proof}
    By Fubini's theorem, for every $\nu\in\Sd$ we have
    \[
    \frac{1}{\e}\io W(v)dx=
    \frac{1}{\e}\int_{\Pi_\nu}\int_{\Omega_{y,\nu}}W(v_{y,\nu})dtd\H(y) .
    \]
    Averaging over all $\nu\in\Sd$, it follows that
$$ \frac{1}{\e}\io W(v)dx
        =
    \frac{1}{\e}\int_{\Sd}\int_{\Pi_\nu}\int_{\Omega_{y,\nu}} \frac{1}{\H(\Sd)}W(v_{y,\nu})dt\,d\H(y)\,d\H(\nu).$$

    For the seminorm, we apply the change of variables \eqref{slicing:BP} to the symmetric function
    \[G(x,x'):=\rchi_\Omega(x)\rchi_\Omega(x')\,\frac{\labs{\Der kv(x)-\Der kv(x')}^2}{\anor{x-x'}^{d+2s}},\]
    and we argue as in Step 3 of the proof of Lemma~\ref{Lemma:Slicing}. For fixed $\nu$, we then use the bound $\labs{T-T'}\ge\labs{T[\nu^{\otimes k}]-T'[\nu^{\otimes k}]}$ for $k$-tensors $T,T'$ (Cauchy--Schwarz inequality for the Hilbert--Schmidt scalar product, $\labs{\nu^{\otimes k}}=1$) and the identity \eqref{slicing:chainrule} with $\ell=k$, which give
    \begin{multline*}
    \e^{2(k+s)-1}\io\io\frac{\labs{\Der kv(x)-\Der kv(x')}^2}{\anor{x-x'}^{d+2s}}dx\,dx'
    \\
    \ge\int_{\Sd}\int_{\Pi_\nu}\e^{2(k+s)-1}\frac{\anor\nu^{-(d+2s)}}2\int_{\Omega_{y,\nu}}\int_{\Omega_{y,\nu}}\frac{\abs{v_{y,\nu}^{(k)}(t)-v_{y,\nu}^{(k)}(\tau)}^2}{\labs{t-\tau}^{1+2s}}dt\,d\tau\,d\H(y)\,d\H(\nu),
    \end{multline*}
    and conclude the proof.
\end{proof}
We can now prove Theorem~\ref{Theo:compactness}.
\begin{proof}[Proof of Theorem {\rm\ref{Theo:compactness}}]
First of all, we remark that
    $0\leq \io W(u_\e)\,dx\leq S\e\to 0$;
    thus, by the assumptions on $W$, we know that $\labs{u_\e}\to1$ in measure.
    For every $N> 0$, define the truncation
    \begin{equation}
        T_N(z)=\min\{\max\{z,-N\},N\},\qquad z\in\R,
    \end{equation}
    and note that
    \begin{equation}\label{ConvMeasTroncate}
        u_\e-T_1(u_\e)\to0\quad\text{in measure.}
    \end{equation}
    If \eqref{growth_p_W} also holds, then we have
    $\labs{u_\e-T_1(u_\e)}^p\leq \labs{u_\e}^p\leq \tilde C (W(u_\e)+1)$,
    which allows us 
    to conclude that
    \begin{equation}\label{ConvLpTroncate}
        u_\e-T_1(u_\e)\to0\quad\text{in }\elleom p.
    \end{equation}

{\em Step $1$ (the sequence $\{u_{\e}\}_\e$ is precompact in $L^0(\Omega)$).} 
By \eqref{ConvMeasTroncate}, it suffices to show that the sequence $(T_1(u_\e))_\e$ is precompact in $L^0(\Omega)$.

We claim that there exists a collection $\nu_1, \ldots, \nu_d \in \Sd$ of linearly independent vectors such that, up to a subsequence, we have
\begin{equation}\label{Cond_indep_vec}
    S_i\coloneq\lim _{\e\rightarrow 0} \int_{\Pi_{\nu_i}} {F}_{\e}^{1d}\left((u_\e)_{y,\nu_i}; \Omega_{y,\nu_i}\right) d \H (y)<+\infty
\end{equation}
for every $i\in\{1, \ldots, d\}$.
To show this, we first note that by Proposition~\ref{Prop:Slicing_func_F} we have
\begin{equation}\label{Sliced_F1d_bounded}
    \int_{\Sd} \int_{\Pi_\nu} 
    {F}_{\e}^{1d}\left((u_\e)_{y,\nu}; \Omega_{y,\nu}\right) 
    d \H (y) d \H (\nu) \leq S
\end{equation}
for every $\e>0$.
Using Fatou's lemma, we then have that
$$
\int_{\Sd} \liminf _{\e\to0} \int_{\Pi_\nu} {F}_{\e}^{1d}\left((u_\e)_{y,\nu}; \Omega_{y,\nu}\right) d \H (y) d \H (\nu) \leq S.
$$
Hence, the inner $\liminf$ is finite for $\H$-almost every $\nu\in\Sd$. In particular, there exists $\nu_1 \in\Sd$ such that
$$
 \liminf_{\e\to 0}\int_{\Pi_{\nu_1}}
    {F}_{\e}^{1d}\left((u_\e)_{y,{\nu_1}}; \Omega_{y,{\nu_1}}\right) d \H(y)=: S_1<+\infty
$$
and we can extract a subsequence (not relabeled) such that \eqref{Cond_indep_vec} holds for $i=1$.
We proceed by induction. Assume that we have found a collection $\nu_1, \ldots, \nu_j \in\Sd$, $1 \leq j<d$ of linearly independent vectors and a subsequence (not relabeled) such that \eqref{Cond_indep_vec} holds for every $i\in\{1, \ldots, j\}$. Note that this subsequence
still satisfies \eqref{Sliced_F1d_bounded}, so that the $\liminf$ above is again finite for $\H$-almost every $\nu$; since the intersection of $\Sd$ with the linear span of $\nu_1,\dots,\nu_j$ is $\H$-negligible, we can iterate the procedure above to find $\nu_{j+1} \in\Sd$, linearly independent of $\nu_1, \ldots, \nu_j$, such that \eqref{Cond_indep_vec} holds for $i\in\{1, \ldots, j+1\}$, proving the assertion. As a side remark, we note that we may also obtain that the $\nu_i$ form an orthonormal basis (following the arguments in \cite[Proof of Theorem 2.6]{SolciSIAM} and \cite{BDS-higherorder}, based on regrouping interactions to introduce an integration on the Stiefel manifold; that is, on the $d$-ples of orthonormal bases).

\smallskip
Now, let $\delta>0$ be fixed. For every $\e>0$ and $1\leq i\leq d$, consider the sets
\[A^i_\e=\Big\{y\in \Pi_{\nu_i}\,\colon F^{1d}_\e((u_{\e})_{y,\nu_i};\Omega_{y,\nu_i})\geq\frac{ S_i+1}{\delta}\Big\},\]
and define $v_\e^i\in\elle0(\Omega)$ as follows:
\[\begin{cases}
     (v_\e^i)_{y,\nu_i}\coloneq T_1((u_\e)_{y,\nu_i})\quad&\text{if }y\notin A^i_\e  \\
     (v_\e^i)_{y,\nu_i}\coloneq 0 \quad\quad&\text{if }y\in A^i_\e .
\end{cases}\]
Applying Markov's inequality to \eqref{Cond_indep_vec} we get $\H(A^i_\e)<\delta$ for $\e$ small enough, which implies that
\[\limsup_{\e\to 0}\norma{T_1(u_\e)-v_\e^i}{\elleom2}^2\leq\limsup_{\e\to0}\H(A^i_\e)\operatorname{diam}(\Omega)\leq\delta\operatorname{diam}(\Omega),\]
since $\labs{T_1(u_\e)-v^i_\e}\le1$ and this function vanishes on the sections $y\notin A^i_\e$.

By \cite[Theorem 2]{Solci-higherorder}, which only uses the lower bound \ref{HP1:W coercive} on $W$ (assumption (H1) of that paper), for every $y \in \Pi_{\nu_i}$, the set $\big\{(1-\chi_{A_\e^i}(y))(u_\e)_{y,\nu_i}: \e>0\big\}$ is relatively compact in $L^0\left(\Omega_{y,\nu_i}\right)$ because the corresponding one-dimensional energies are bounded by $(S_i+1)/\delta$.
Therefore, the same property holds for the set of the truncated functions $$\big\{(1-\chi_{A_\e^i}(y))(T_1(u_\e))_{y,\nu_i}: \e>0\big\},$$
 which, being bounded by $1$, is then relatively compact in $L^p(\Omega_{y,\nu_i})$ for every $p<+\infty$.
It follows that, for every fixed $y \in \Pi_{\nu_i}$, the set $\big\{(v_\e^i)_{y,\nu_i}:\e>0\big\}$ is relatively compact in $L^2\left(\Omega_{y,\nu_i}\right)$. Since this property is valid for every $i\in\{1, \ldots, d\}$, and $\delta$ is arbitrary, we can apply the characterization by slicing of precompact sets of $L^2(\Omega)$ given by \cite[Theorem 6.6]{ABS-full} and obtain that the set $\big\{T_1(u_\e): \e>0\big\}$ is relatively compact in $L^2(\Omega)$, hence in $L^0(\Omega)$ and, its elements being bounded by $1$, in $\elleom p$ for every $p<+\infty$.
This, by \eqref{ConvMeasTroncate} (respectively, \eqref{ConvLpTroncate}) implies that the set $\left\{u_\e: \e>0\right\}$ is relatively compact in $L^0(\Omega)$ (respectively, $\elleom p$). Hence, there exists a subsequence (not relabeled), such that $u_\e$ converges in $L^0(\Omega)$ (respectively, $\elleom p$) and almost everywhere to some function $u$. Moreover, as we pointed out in the beginning of the proof, $\labs{u_\e}$ tends to $1$ in measure. Thus $u(x) \in\{-1,1\}$ for almost all $x \in \Omega$.

\smallskip

{\em Step $2$ ($u\in\BVom$).}  By Fubini's theorem, up to subsequences, we know that, for $\H$-almost every $y\in\Pi_{\nu_i}$ and every $N>0$,
$T_N((u_\e)_{y,\nu_i})$ tends to $ T_N(u_{y,\nu_i})$ in $\elle2(\Omega_{y,\nu_i})$,
or, equivalently,
$(u_\e)_{y,\nu_i}$ tends to $ u_{y,\nu_i}$ in measure in $\Omega_{y,\nu_i}$.
Moreover, an application of Fatou's Lemma to \eqref{Cond_indep_vec} implies that
\begin{equation}\label{Cond_slicing_BV}
    \int_{\Pi_{\nu_i}}    \liminf_{\e\to 0} F_\e^{1d}((u_\e)_{y,\nu_i};\Omega_{y,\nu_i})\,d\H(y)\leq S_i<+\infty.
\end{equation}
Thus,
\begin{equation}
    \liminf_{\e\to 0} F_\e^{1d}((u_\e)_{y,\nu_i};\Omega_{y,\nu_i})<+\infty
\end{equation}for $\H$-almost every $y\in\Pi_{\nu_i}$. The one-dimensional functional $F^{1d}_\e(\cdot;\Omega_{y,\nu_i})$ differs from the one studied in \cite{Solci-higherorder} only by the two positive constants $1/\H(\Sd)$ and $\anor{\nu_i}^{-(d+2s)}/2$ in front of the potential and the seminorm, respectively. The $\Gamma$-liminf inequality of \cite[Theorem 1]{Solci-higherorder} also uses an upper quadratic bound for $W$ near $\pm1$ (assumption (H2) there); since replacing $W$ with $\widetilde W(z):=\min\{W(z),\alpha_W(\labs z-1)^2\}$ does not increase the energy and $\widetilde W$ satisfies both \ref{HP1:W coercive} and that upper bound, we may apply it to $\widetilde W$. By that inequality and a homogeneity argument (see Step 1 of the proof of Proposition~\ref{Prop:1d-reduction} below) there is therefore a constant $c=c(d,s,\anor\cdot,W)>0$ such that
\[c\,\#S(u_{y,\nu_i})\leq \liminf_{\e\to 0} F_\e^{1d}((u_\e)_{y,\nu_i};\Omega_{y,\nu_i})\]
for $\H$-almost every $y\in\Pi_{\nu_i}$, where $S(u_{y,\nu_i})$ is the jump set of $u_{y,\nu_i}$ in $\Omega_{y,\nu_i}$. Since $u$ only attains the values $-1$ and $1$, this means that
\[
\abs{Du_{y,\nu_i}}(\Omega_{y,\nu_i})\leq \frac{2}{c}\liminf_{\e\to 0} F_\e^{1d}((u_\e)_{y,\nu_i};\Omega_{y,\nu_i})<+\infty.
\]
It follows that
\[
\int_{\Pi_{\nu_i}} \abs{Du_{y,\nu_i}}(\Omega_{y,\nu_i})\,d\H(y)
\leq
\frac{2}{c}\int_{\Pi_{\nu_i}} \liminf_{\e\to 0} F_\e^{1d}((u_\e)_{y,\nu_i};\Omega_{y,\nu_i})\,d\H(y)<+\infty
\]
for $i\in\{1, \ldots, d\}$. Now, it suffices to apply the characterization by slicing of BV functions given by \cite[Remark 3.104]{AmbrosioFuscoPallara} to conclude that $u\in\BVom$.\end{proof}

\section{A localised interpolation estimate}\label{Sec:interpolation}

From now on, we take $p=2$. In this section and in the following ones, besides \ref{HP1:W wells}, we assume that $\alpha_W>0$ and $t_0\in(0,1)$ exist such that
\begin{assumption}[start=3,label={\rm(W\arabic*)},ref={\rm(W\arabic*)}]
    \item\label{HP2:W quadratic} $W(z)\geq \alpha_W(\abs{z}-1)^2$ for every $z\in\R$;
    \item\label{HP2:W increasing} $W$ is increasing on $[1,+\infty)$ and on $[-1,-1+t_0]$;
    \item\label{HP2:W decreasing} $W$ is decreasing on $(-\infty,-1]$ and on $[1-t_0,1]$.
\end{assumption}
Assumption \ref{HP2:W quadratic} is a strengthening of \ref{HP1:W coercive}; it is the only one used in this section (see Remark~\ref{Rmk:necessity} for its necessity). The monotonicity assumptions \ref{HP2:W increasing}--\ref{HP2:W decreasing}, which are those of \cite{DalFonLeo16}, are used only in Step 4 of the proof of Theorem~\ref{Theo:Modification}.

\subsection{Outline of the strategy}

The goal of this section is Theorem~\ref{Theo:interpolation}: for every intermediate order $\ell\in\{1,\dots,k\}$ the quantity $\e^{2\ell-1}\int_A\labs{\Der\ell u}^2dx$ is controlled by the energy $F_\e(u;\cdot)$ on a slightly larger set, with no smallness assumption on $\e$ and no additive constant. By the slicing identity of Lemma~\ref{Lemma:Slicing} and by Theorem~\ref{Theo:tensornorm}, the $d$-dimensional statement follows from the one-dimensional one, Theorem~\ref{Theo:interp1d}, which carries the whole difficulty and is proved in three steps.

For a function $v$ on an interval, the one-dimensional energy $F^\xi_\e(v;\cdot)$ of \eqref{interp:energies1d} has two terms: the potential $\frac1\e\int W(v)\,dt$, which measures the distance of $v$ from the wells $\pm1$, and the nonlocal term $\mathcal E^\xi_\e(v;\cdot)$, which measures the oscillation of $v^{(k)}$ at scale $\e$. The difficulty comes from the fact that neither controls a derivative of $v$ by itself: the nonlocal term vanishes on polynomials of degree $k$, so it does not see the size of $v^{(k)}$. The estimate must combine the two terms, and Remark~\ref{Rmk:necessity} shows that the quadratic growth \ref{HP2:W quadratic} of $W$ is necessary for this.

Assumption \ref{J2} below provides $\alpha<\beta$ in $[-\gamma_J,\gamma_J]$, with $\beta-\alpha\ge\delta_J$, such that the sliced kernel is not too small on the $[\alpha,\beta]$. We use as tools the difference and the average of $g$ over the corresponding {\em window} of length $\e(\beta-\alpha)$,
\[
\Delta_\e g(t):=g(t-\e\alpha)-g(t-\e\beta),
\qquad
M_\e g(t):=\frac1{\beta-\alpha}\int_\alpha^\beta g(t-\e\rho)\,d\rho ,
\]
which are linked by the fundamental theorem of calculus: $(M_\e g)'=\Delta_\e g/(\e(\beta-\alpha))$.

We then estimate the derivatives of the highest order. We split $v^{(k)}$ into its window average $M_\e v^{(k)}$ and the deviation $(\mathrm{Id}-M_\e)v^{(k)}$. The deviation is an average of differences $v^{(k)}(t)-v^{(k)}(\tau)$ with $\labs{t-\tau}\le\e\gamma_J$, and by Cauchy--Schwarz and \ref{J2} its square is bounded by the integrand of the nonlocal term (Lemma~\ref{Lemma:M}\ref{M4}): the deviation is paid by the kernel. The average has one derivative less since $M_\e v^{(k)}=\Delta_\e v^{(k-1)}/(\e(\beta-\alpha))$. Averaging $k$ times removes all derivatives, and the telescoping identity
\[
v^{(k)}=\sum_{i=0}^{k-1}M_\e^{\,i}\big(\mathrm{Id}-M_\e\big)v^{(k)}+\frac{\Delta_\e^kv}{\big(\e(\beta-\alpha)\big)^k}
\]
(Lemma~\ref{Lemma:M}\ref{M3}) yields Theorem~\ref{Theo:telescoping}:
\[
\e^{2k-1}\int_A\labs{v^{(k)}}^2dt\leq C_T\Big(\mathcal E^\xi_\e\big(v;(A)^{k\e\gamma_J}\big)+\frac1\e\int_A\abs{\Delta_\e^kv}^2dt\Big).
\]
No intermediate derivative appears on the right-hand side, so nothing has to be absorbed, and no smallness of $\e$ is needed.

We then estimate the {\em bottom term} (as opposed to the {\em top} derivative) $\frac1\e\int_A\labs{\Delta_\e^kv}^2dt$ by the energy. By \eqref{interp:Delta-explicit}, $\Delta^k_\e v(t)$ is an alternating binomial combination of the values of $v$ at $k+1$ points within distance $k\e\gamma_J$ of $t$; it annihilates constants, so $\labs{\Delta^k_\e v(t)}^2\le4^k$ times an average of $\labs{v-c}^2$ at those points for any constant $c$. If $v$ has a sign at all of them, we take $c=\pm1$ accordingly, and $(\labs v-1)^2\le W(v)/\alpha_W$ by \ref{HP2:W quadratic}: this is paid by the potential. Otherwise, $v$ vanishes within distance $k\e\gamma_J$ of $t$, and only the crude bound \eqref{interp:crude-pointwise} is available, which leaves a remainder $\labs Z/\e$, where $Z$ is the set of such $t$. We control it by counting the zeros of $v$ at a mutual distance of order $\e$: around each, either $\labs v\le\frac12$ on an interval of length $2\e$, which costs a fixed amount of potential, or $v$ leaves the strip $\{\labs v\le\frac12\}$ within distance $\e$, a transition too short to be paid by the potential but which requires a derivative of order $1/\e$, paid by the energy through the top-order estimate (Lemma~\ref{Lemma:L3}). Hence $\labs Z\le C\e F^\xi_\e$ (Lemma~\ref{Lemma:Bfine}), and $\e^{2k-1}\int_A\labs{v^{(k)}}^2dt\le C\,F^\xi_\e$ on a slightly larger set.

For $1\le\ell<k$, we cut $A$ into windows $I$ of length $\e$ and use the classical interpolation inequality at scale $\e$ on each
\[
\e^{2\ell-1}\int_I\abs{v^{(\ell)}}^2dt\leq C(k)\bigg(\frac1\e\int_I\abs{v-\varsigma}^2dt+\e^{2k-1}\int_I\abs{v^{(k)}}^2dt\bigg),
\]
valid for every constant $\varsigma$. If $v$ has a sign on $I$, we take for $\varsigma$ the corresponding well, and the first term is paid by the potential; the windows where $v$ changes sign contain a zero and are counted as above. Summing and using the top-order estimate, we obtain Theorem~\ref{Theo:interp1d}.

\smallskip
Two conventions are in force throughout. First, since the wells of $W$ are $\pm1$, we call \emph{transition} a passage of $v$ through the strip $\{\labs v\le\frac12\}$, a fixed neighbourhood of the level $0$ that separates the two wells. On that strip, \ref{HP2:W quadratic} gives
\[
W(v)\ \ge\ \alpha_W\big(\labs v-1\big)^2\ \ge\ \frac{\alpha_W}4 ,
\]
so that a transition that takes a length $\ell$ to be completed costs at least $\frac{\alpha_W}{4}\frac\ell\e$ in potential energy; a transition much shorter than $\e$ is invisible to the potential and has to be paid by the seminorm instead, which is the content of Lemma~\ref{Lemma:L3}. The threshold $\frac12$ has no special role: any fixed level in $(0,1)$ would do, and only the constants would change. Secondly, all the one-dimensional statements below are invariant under rescaling \eqref{interp:scaling}, and we use it repeatedly to normalise $\e=1$.

\subsection{The kernel class}

Throughout this section $J:\R^d\setminus\{0\}\to[0,+\infty]$ is a measurable even function. Following \cite[(1.5)]{DalFonLeo16} we set $J_\e(z):=\e^{-d}J(z/\e)$, and for $\xi\in\Sd$ we introduce the \emph{sliced kernels}
\begin{equation}\label{interp:sliced}
    J^\xi(t):=J(t\xi)\labs{t}^{d-1},\qquad J^\xi_\e(t):=\frac1\e J^\xi\Big(\frac t\e\Big)=J_\e(t\xi)\labs t^{d-1},
\end{equation}
as in \cite[(2.20), (2.23)]{DalFonLeo16}. We shall use the following two hypotheses.
\begin{assumption}[start=1,label={\rm(J\arabic*)},ref={\rm(J\arabic*)}]
    \item\label{J1} \emph{Moment.} $\displaystyle M_J:=\int_{\R^d}\big(1\wedge\labs z^2\big)J(z)\,dz<+\infty$.
    \item\label{J2} \emph{Directional non-degeneracy} (\cite[(2.1)--(2.2)]{DalFonLeo16}). There exist $\gamma_J>0$, $\delta_J\in(0,2\gamma_J]$ and $c_J>0$ such that for every $\xi\in\Sd$ there are $\alpha(\xi)<\beta(\xi)$ in $[-\gamma_J,\gamma_J]$ with
    \begin{equation}\label{interp:J2}
        \beta(\xi)-\alpha(\xi)\geq\delta_J,\qquad \int_{\alpha(\xi)}^{\beta(\xi)}\frac{dt}{J^\xi(t)}\leq c_J.
    \end{equation}
\end{assumption}

\begin{remark}[The moment \ref{J1} and the range of $s$]\label{Rmk:moment}
    The moment condition assumed in \cite[(1.6)]{DalFonLeo16} is the stronger assumption $\int_{\R^d}(\labs z\wedge\labs z^2)J(z)dz<+\infty$, which for $J(z)=\anor z^{-d-2s}$ restricts the range of $s$ to $s>\frac12$ (see \cite[(1.7)]{DalFonLeo16}), since $\int_1^{+\infty}r^{-2s}dr=+\infty$ for $s\le\frac12$. For the problems considered here, the weight $\labs z$ in the tail is not needed: it enters only through upper bounds for $\int_{|z|\ge R}J(z)dz$ with $R\ge1$, and in the recovery-type estimates it comes from the pointwise bound $|\Der k\tilde u_\e(x)-\Der k\tilde u_\e(y)|^2\le 4C_\theta^2\e^{-2k}$, which is already of the form $1\wedge\labs{z}^2$. Replacing $\labs z\wedge \labs z^2$ by $1\wedge\labs z^2$ everywhere therefore costs nothing and restores the whole range $s\in(0,1)$.
\end{remark}

\begin{ex}\label{Ex:anisotropic-fractional}\rm
    The kernel of \eqref{intro:def:functional}, $J(z)=\anor{z}^{-(d+2s)}$ with $\anor\cdot$ a norm on $\R^d$, satisfies \ref{J1} for every $s\in(0,1)$ (by Remark~\ref{Rmk:moment} and the equivalence of norms) and \ref{J2}: indeed
    \begin{equation}\label{interp:sliced-fractional}
        J^\xi(t)=\anor{\xi}^{-(d+2s)}\labs t^{-1-2s},
    \end{equation}
    so \eqref{interp:J2} holds with $\alpha(\xi)=\gamma_J/2$, $\beta(\xi)=\gamma_J$, $\delta_J=\gamma_J/2$ and $c_J=C_{\anor\cdot}^{d+2s}\gamma_J^{2+2s}$, uniformly in $\xi$. Moreover $\e^{2k-1}J_\e(z)=\e^{2(k+s)-1}\anor z^{-(d+2s)}$, so functional \eqref{intro:def:functional} is exactly of the form treated below.
\end{ex}

For open sets $A$, $B\subset\R^d$ we write, consistently with the notation \eqref{HksAB} introduced in Section~\ref{Sec:modification} below,
\begin{equation}\label{interp:energies}
    \mathcal J_\e(u;A,B):=\e^{2k-1}\int_A\int_B J_\e(x-y)\big|\Der ku(x)-\Der ku(y)\big|^2dxdy,
\end{equation}
$\mathcal J_\e(u;A):=\mathcal J_\e(u;A,A)$ and $F_\e(u;A):=\frac1\e\int_AW(u)dx+\mathcal J_\e(u;A)$. In one dimension, for $\xi\in\Sd$ and $I\subset\R$ open,
\begin{equation}\label{interp:energies1d}
    \mathcal E^\xi_\e(v;I):=\e^{2k-1}\int_I\int_I J^\xi_\e(t-\tau)
    |v^{(k)}(t)-v^{(k)}(\tau)|^2dtd\tau,
    \quad
    F^\xi_\e(v;I):=\frac1\e\int_IW(v)dt+\mathcal E^\xi_\e(v;I).
\end{equation}
For $A\subset\R^d$ and $r>0$ we set $(A)^r:=\{x:\operatorname{dist}(x,A)<r\}$ and $(A)_r:=\{x\in A:\operatorname{dist}(x,\partial A)>r\}$ as in \cite[(3.1)]{DalFonLeo16}. Finally, we note the \emph{exact} scale invariance that will allow us to normalize $\e=1$: setting $v_*(t):=v(\e t)$, one has $v^{(j)}_*(t)=\e^jv^{(j)}(\e t)$ and therefore, for every $j\ge0$ and every open $I$,
\begin{equation}\label{interp:scaling}
    \e^{2j-1}\int_I|v^{(j)}|^2dt=\int_{I/\e}|v_*^{(j)}|^2dt,
    \qquad
    F^\xi_\e(v;I)=F^\xi_1(v_*;I/\e).
\end{equation}

In the one-dimensional statements below, $v$ always belongs to $W^{k,2}(I)$ for the open set $I\subset\R$ which is specified in each statement. Since $k\ge1$, the one-dimensional Sobolev embedding gives $W^{k,2}(I)\hookrightarrow C^{k-1}(I)\subset C^0(I)$, and it is this continuous representative of $v$ that is used in all the pointwise and sign arguments. Throughout, we abbreviate $\gamma:=\gamma_J$, $\delta:=\delta_J$, $\alpha:=\alpha(\xi)$, $\beta:=\beta(\xi)$, so that $[\alpha,\beta]\subset[-\gamma,\gamma]$ and $\beta-\alpha\ge\delta$.

\subsection{The averaging operator}

\begin{dhef}\label{Def:Delta-M}
    Let $I\subset\R$ be open, let $\e>0$ and let $g:I\to\R$ be measurable and locally integrable. For every $t$ such that $[t-\e\gamma,t+\e\gamma]\subset I$ we define the {\em shift} and the {\em window average}  (at scale $\e$), respectively, as
    \[
    \Delta_\e g(t):=g(t-\e\alpha)-g(t-\e\beta),\qquad
    M_\e g(t):=\frac1{\beta-\alpha}\int_\alpha^\beta g(t-\e\rho)\,d\rho .
    \]
    For $m\ge1$ we write $\Delta_\e^m:=\Delta_\e\circ\dots\circ\Delta_\e$ and $M^{\,m}_\e:=M_\e\circ\dots\circ M_\e$ ($m$ times), which are defined at every $t$ with $[t-m\e\gamma,t+m\e\gamma]\subset I$; equivalently, $\Delta^m_\e g$ and $M^{\,m}_\e g$ are defined on $(I)_{m\e\gamma}$. Explicitly,
    \begin{equation}\label{interp:Delta-explicit}
        \Delta_\e^mg(t)=\sum_{i=0}^m(-1)^i\binom mi\, g\big(t-\e h_{m,i}\big),
        \qquad h_{m,i}:=(m-i)\alpha+i\beta\in[-m\gamma,m\gamma],
    \end{equation}
    so that the $m+1$ \emph{sample points} $t-\e h_{m,i}$ of $\Delta^m_\e g$ at $t$ all lie in $[t-m\e\gamma,t+m\e\gamma]$, and the same is true of the points on which $M^{\,m}_\e g(t)$ depends. 
\end{dhef}

\begin{lemma}[Algebra of $M_\e$]\label{Lemma:M}
    Assume \ref{J2} and let $I\subset\R$ be open. Then the following hold.
    \begin{assumption}
        \item\label{M1} If $B\subset\R$ is open with $(B)^{\e\gamma}\subset I$ and $g\in\elle2\big((B)^{\e\gamma}\big)$, then $M_\e g\in\elle2(B)$ and
        $\norma{M_\e g}{\elle2(B)}\le\norma{g}{\elle2((B)^{\e\gamma})}$.
        \item\label{M2} If $g\in\elle1_{\rm loc}(I)$ then $M_\e$ and $\Delta_\e$ commute with each other and with translations on $(I)_{2\e\gamma}$. If moreover $g\in W^{1,1}_{\rm loc}(I)$, then $M_\e g\in W^{1,1}_{\rm loc}\big((I)_{\e\gamma}\big)$ and $(M_\e g)'=M_\e(g')$ there.
        \item\label{M3} If $g\in\elle1_{\rm loc}(I)$ then $M_\e g$ is locally absolutely continuous on $(I)_{\e\gamma}$ and
        \[(M_\e g)'=\frac{\Delta_\e g}{\e(\beta-\alpha)}\qquad\text{almost everywhere on }(I)_{\e\gamma} .\]
        Consequently, if $v\in W^{k,1}_{\rm loc}(I)$, then on $(I)_{k\e\gamma}$
        \[M_\e^{\,k}v^{(k)}=\big(M_\e^{\,k}v\big)^{(k)}=\frac{\Delta_\e^kv}{(\e(\beta-\alpha))^k} .\]
        \item\label{M4} If $g\in\elle2_{\rm loc}(I)$ then, for almost every $t\in(I)_{\e\gamma}$,
        \[\labs{(\mathrm{Id}-M_\e)g(t)}^2\leq\frac{c_J}{\delta^2}\int_{\labs{t-\tau}\le\e\gamma}J^\xi_\e(t-\tau)\labs{g(t)-g(\tau)}^2d\tau .\]
    \end{assumption}
\end{lemma}
\begin{proof}
  {\ref{M1}.} By Jensen's inequality applied to the probability measure $\frac{d\rho}{\beta-\alpha}$ on $[\alpha,\beta]$,
    $\labs{M_\e g(t)}^2\le\frac1{\beta-\alpha}\int_\alpha^\beta\labs{g(t-\e\rho)}^2d\rho$. Integrating over $t\in B$ and using Fubini's theorem,
    \[\int_B\labs{M_\e g}^2dt\le\frac1{\beta-\alpha}\int_\alpha^\beta\bigg(\int_B\labs{g(t-\e\rho)}^2dt\bigg)d\rho\le\int_{(B)^{\e\gamma}}\labs g^2dt ,\]
    because $\labs{\e\rho}\le\e\gamma$ for every $\rho\in[\alpha,\beta]$, so that $B-\e\rho\subset(B)^{\e\gamma}$.

    {\ref{M2}.} Both $M_\e$ and $\Delta_\e$ are finite or continuous averages of translations, and translations commute with one another; the commutation follows by Fubini's theorem, all the integrals being absolutely convergent on the stated set. If $g\in W^{1,1}_{\rm loc}(I)$, then for almost every $t\in(I)_{\e\gamma}$ and every $\rho$ the difference quotients of $g(\cdot-\e\rho)$ converge in $\elle1_{\rm loc}$ to $g'(\cdot-\e\rho)$, and $M_\e$ is bounded on $\elle1$ of the relevant sets (by Jensen's inequality, as in the proof of \ref{M1}), whence $(M_\e g)'=M_\e (g')$.

    {\ref{M3}.} The substitution $r=t-\e\rho$ turns the average into an integral with variable endpoints:
    \begin{equation}\label{interp:M-primitive}
        M_\e g(t)=\frac1{\e(\beta-\alpha)}\int_{t-\e\beta}^{t-\e\alpha}g(r)\,dr .
    \end{equation}
    Fix a compact interval $K$ contained in a connected component of $(I)_{\e\gamma}$. For $t\in K$ the intervals $[t-\e\beta,t-\e\alpha]$ are contained in $I$, and their union $L$ is an interval contained in $I$, because $K$ is connected. Fix $c\in L$; writing
    $\int_{t-\e\beta}^{t-\e\alpha}g(r)\,dr=\int_c^{t-\e\alpha}g(r)\,dr-\int_c^{t-\e\beta}g(r)\,dr$ and recalling that the indefinite integral of a function in $\elle1(L)$ is absolutely continuous with derivative equal to the integrand at every Lebesgue point, we conclude that $M_\e g$ is absolutely continuous on $K$ and that
    $(M_\e g)'(t)=\frac{g(t-\e\alpha)-g(t-\e\beta)}{\e(\beta-\alpha)}$ at every $t$ such that $t-\e\alpha$ and $t-\e\beta$ are Lebesgue points of $g$, hence for almost every $t$. 

    For the second assertion, let $v\in W^{k,1}_{\rm loc}(I)$. Applying $k$ times the last identity of \ref{M2} gives $M^{\,k}_\e v^{(k)}=(M^{\,k}_\e v)^{(k)}$ on $(I)_{k\e\gamma}$. On the other hand, applying the first assertion to $g:=M^{\,k-1}_\e v\in\elle1_{\rm loc}\big((I)_{(k-1)\e\gamma}\big)$ and then the commutation \ref{M2},
    \[\big(M^{\,k}_\e v\big)'=\frac{\Delta_\e M^{\,k-1}_\e v}{\e(\beta-\alpha)}=\frac{M^{\,k-1}_\e\Delta_\e v}{\e(\beta-\alpha)} ,\]
    and $k-1$ further iterations, applied to $\Delta_\e v,\Delta^2_\e v,\dots$, give $\big(M^{\,k}_\e v\big)^{(k)}=\big(\e(\beta-\alpha)\big)^{-k}\Delta^k_\e v$,  of the same identity.

    {\ref{M4}.} For almost every $t\in(I)_{\e\gamma}$,
    \[(\mathrm{Id}-M_\e)g(t)=\frac1{\beta-\alpha}\int_\alpha^\beta\big(g(t)-g(t-\e\rho)\big)d\rho ,\]
    and the Cauchy--Schwarz inequality with the weight $J^\xi$, followed by \eqref{interp:J2}, gives
    \[
    \begin{split}
    \bigg(\int_\alpha^\beta\big(g(t)-g(t-\e\rho)\big)d\rho\bigg)^2
    &\le\bigg(\int_\alpha^\beta\frac{d\rho}{J^\xi(\rho)}\bigg)\bigg(\int_\alpha^\beta J^\xi(\rho)\labs{g(t)-g(t-\e\rho)}^2d\rho\bigg)\\
    &\le c_J\int_\alpha^\beta J^\xi(\rho)\labs{g(t)-g(t-\e\rho)}^2d\rho .
    \end{split}
    \]
    In the last integral, we substitute $\tau=t-\e\rho$. Since $J^\xi_\e(t-\tau)=\frac1\e J^\xi\big(\frac{t-\tau}\e\big)=\frac1\e J^\xi(\rho)$ and $d\tau=\e\,d\rho$, we have $J^\xi(\rho)\,d\rho=J^\xi_\e(t-\tau)\,d\tau$, while $\rho\in[\alpha,\beta]\subset[-\gamma,\gamma]$ becomes $\labs{t-\tau}\le\e\gamma$. Enlarging the domain of integration to the whole window $\{\labs{t-\tau}\le\e\gamma\}$ and dividing by $(\beta-\alpha)^2\ge\delta^2$, we obtain \ref{M4}.
\end{proof}

\subsection{The telescoping estimate}

\begin{theo}[Telescoping estimate at the top order]\label{Theo:telescoping}
    Assume \ref{J2}. Then, there exists a constant $C_T=C_T(k,\delta_J,c_J)>0$ with the following property. Let $\e>0$, let $\xi\in\Sd$, let $A\subset\R$ be open and let $v\in W^{k,2}\big((A)^{k\e\gamma}\big)$. Then
    \begin{equation}\label{interp:telescoping}
        \e^{2k-1}\int_A\abs{v^{(k)}}^2dt\leq C_T\bigg(\mathcal E^\xi_\e\big(v;(A)^{k\e\gamma}\big)+\frac1\e\int_A\abs{\Delta_\e^kv}^2dt\bigg).
    \end{equation}
    One may take $C_T=(k+1)\max\{k\,c_J\delta_J^{-2},\,\delta_J^{-2k}\}$.
\end{theo}
\begin{proof}
    Throughout the proof we write $I:=(A)^{k\e\gamma}$, so that $v\in W^{k,2}(I)$, and we use that $(A)^{i\e\gamma}\subset(A)^{k\e\gamma}=I$ for $0\le i\le k$.

    \emph{Step $1$ (the telescoping identity).} For any operator $M$ one has the algebraic identity
    \[\mathrm{Id}-M^{\,k}=\sum_{i=0}^{k-1}M^{\,i}\big(\mathrm{Id}-M\big) ,\]
    since the right-hand side is a telescoping sum, $\sum_{i=0}^{k-1}(M^{\,i}-M^{\,i+1})$. Applying it to $M=M_\e$ and evaluating at $g:=v^{(k)}$, we obtain, on $A$,
    \begin{equation}\label{interp:telescoping-identity}
        v^{(k)}=\sum_{i=0}^{k-1}M_\e^{\,i}\big(\mathrm{Id}-M_\e\big)v^{(k)}+M_\e^{\,k}v^{(k)} .
    \end{equation}
    All the terms are well defined on $A$: the $i$-th summand involves the values of $v^{(k)}$ on $(A)^{(i+1)\e\gamma}\subset I$, and the last one involves those on $(A)^{k\e\gamma}=I$.

    \emph{Step $2$ (splitting).} The elementary inequality $\big(\sum_{i=0}^ka_i\big)^2\le(k+1)\sum_{i=0}^ka_i^2$ applied to \eqref{interp:telescoping-identity} and integrated over $A$ gives
    \begin{equation}\label{interp:telescoping-split0}
        \int_A\labs{v^{(k)}}^2dt\leq(k+1)\sum_{i=0}^{k-1}\int_A\Big|M^{\,i}_\e\big(\mathrm{Id}-M_\e\big)v^{(k)}\Big|^2dt
        +(k+1)\int_A\Big|M^{\,k}_\e v^{(k)}\Big|^2dt .
    \end{equation}
    We treat the two groups separately.

    \emph{Step $3$ (estimate of the averaged term).} By Lemma~\ref{Lemma:M}\ref{M3}, applied on the open set $I$ and using that $v\in W^{k,2}(I)\subset W^{k,1}_{\rm loc}(I)$,
    \[M^{\,k}_\e v^{(k)}=\frac{\Delta^k_\e v}{\big(\e(\beta-\alpha)\big)^{k}}\qquad\text{almost everywhere on }(I)_{k\e\gamma}\supset A ,\]
    so that, using $\beta-\alpha\ge\delta$,
    \begin{equation}\label{interp:telescoping-avg}
        \int_A\Big|M^{\,k}_\e v^{(k)}\Big|^2dt=\frac1{\big(\e(\beta-\alpha)\big)^{2k}}\int_A\labs{\Delta^k_\e v}^2dt
        \leq\frac1{\delta^{2k}\e^{2k}}\int_A\labs{\Delta^k_\e v}^2dt .
    \end{equation}

    \emph{Step $4$ (estimate of the defect terms).} Fix $0\le i\le k-1$ and set $w:=(\mathrm{Id}-M_\e)v^{(k)}$, which is defined on $(I)_{\e\gamma}$. Applying Lemma~\ref{Lemma:M}\ref{M1} $i$ times, each application enlarging the set by $\e\gamma$,
    \[\int_A\labs{M^{\,i}_\e w}^2dt\leq\int_{(A)^{i\e\gamma}}\labs w^2dt\leq\int_{(A)^{(k-1)\e\gamma}}\labs w^2dt ,\]
    the last inequality because $i\le k-1$ and the integrand is non-negative. We now apply Lemma~\ref{Lemma:M}\ref{M4} with $g=v^{(k)}\in\elle2(I)$: for almost every $t\in(A)^{(k-1)\e\gamma}$,
    \[\labs{w(t)}^2\leq\frac{c_J}{\delta^2}\int_{\labs{t-\tau}\le\e\gamma}J^\xi_\e(t-\tau)\labs{v^{(k)}(t)-v^{(k)}(\tau)}^2d\tau .\]
    If $t\in(A)^{(k-1)\e\gamma}$ and $\labs{t-\tau}\le\e\gamma$ then both $t$ and $\tau$ belong to $(A)^{k\e\gamma}=I$; hence, integrating in $t$ and using Fubini's theorem,
    \[
    \int_{(A)^{(k-1)\e\gamma}}\labs w^2dt
    \leq\frac{c_J}{\delta^2}\int_{I}\int_{I}J^\xi_\e(t-\tau)\labs{v^{(k)}(t)-v^{(k)}(\tau)}^2d\tau\,dt
    =\frac{c_J}{\delta^2}\,\e^{-(2k-1)}\,\mathcal E^\xi_\e\big(v;I\big) ,
    \]
    the last equality being the definition \eqref{interp:energies1d} of $\mathcal E^\xi_\e$. Summing over the $k$ values of $i$,
    \begin{equation}\label{interp:telescoping-defect}
        \sum_{i=0}^{k-1}\int_A\Big|M^{\,i}_\e\big(\mathrm{Id}-M_\e\big)v^{(k)}\Big|^2dt
        \leq\frac{k\,c_J}{\delta^2}\,\e^{-(2k-1)}\,\mathcal E^\xi_\e\big(v;(A)^{k\e\gamma}\big) .
    \end{equation}

    \emph{Conclusion.} Inserting \eqref{interp:telescoping-avg} and \eqref{interp:telescoping-defect} into \eqref{interp:telescoping-split0} and multiplying by $\e^{2k-1}$,
    \[
    \e^{2k-1}\int_A\labs{v^{(k)}}^2dt
    \leq(k+1)\frac{k\,c_J}{\delta^2}\,\mathcal E^\xi_\e\big(v;(A)^{k\e\gamma}\big)
    +\frac{k+1}{\delta^{2k}}\cdot\frac1\e\int_A\labs{\Delta^k_\e v}^2dt ,
    \]
    which is \eqref{interp:telescoping} with $C_T=(k+1)\max\{k\,c_J\delta^{-2},\delta^{-2k}\}$.
\end{proof}

\subsection{The bottom estimate and the transition cost}

For $m\ge0$, $\e>0$ and $A\subset\R$ open we set
\begin{equation}\label{interp:Q0m}
    Q_{0,m}(A):=\frac1\e\int_A\labs{\Delta_\e^mv(t)}^2dt ,
\end{equation}
which for $m=k$ is exactly the second term on the right-hand side of \eqref{interp:telescoping}. It contains no derivative of $v$, and it will be estimated in terms of the potential.

We first recall the elementary pointwise consequence of assumption \ref{HP2:W quadratic}, which will be used repeatedly:
\begin{equation}\label{interp:crude-pointwise}
    (z-1)^2\leq\frac{2}{\alpha_W}W(z)+8,
    \qquad
    (z+1)^2\leq\frac{2}{\alpha_W}W(z)+8,
    \qquad
    z^2\leq\frac{2}{\alpha_W}W(z)+8 
\end{equation}
 for every $z\in\R$. 

\begin{lemma}[A first bottom estimate]\label{Lemma:Bcrude}
    Assume \ref{HP2:W quadratic}, let $m\ge1$, let $A\subset\R$ be open and let $v\in\elle2\big((A)^{m\e\gamma}\big)$. Then
    \[
    Q_{0,m}(A)\leq\frac{2\cdot4^m}{\alpha_W}\cdot\frac1\e\int_{(A)^{m\e\gamma}}W(v)\,dt+\frac{8\cdot 4^m}{\e}\,\abs{(A)^{m\e\gamma}} .
    \]
\end{lemma}
\begin{proof}
    \emph{Step $1$ ($\Delta^m_\e=0$ on constants).} For every constant $c$ and every $m\ge1$ we have, by \eqref{interp:Delta-explicit},
    \[
    \Delta^m_\e c=c\sum_{i=0}^m(-1)^i\binom mi=c\,(1-1)^m=0 .
    \] By linearity, $\Delta^m_\e v=\Delta^m_\e w$, where $w:=v-c$ and $c$ is \emph{any} constant.
    In Step 4 we shall take $c=1$ in order to exploit assumption \ref{HP2:W quadratic} through \eqref{interp:crude-pointwise}. 

    \emph{Step $2$ (the finite difference in terms of $w$).} By \eqref{interp:Delta-explicit} and the Cauchy--Schwarz inequality applied to the sum $\sum_i\binom mi^{1/2}\cdot\binom mi^{1/2}\labs{w(t-\e h_{m,i})}$,
    \[
    \abs{\Delta^m_\e v(t)}^2=\bigg|\sum_{i=0}^m(-1)^i\binom mi w\big(t-\e h_{m,i}\big)\bigg|^2
    \leq\bigg(\sum_{i=0}^m\binom mi\bigg)\bigg(\sum_{i=0}^m\binom mi\labs{w\big(t-\e h_{m,i}\big)}^2\bigg) ;
    \]
    that is, $\labs{\Delta^m_\e v(t)}^2\le2^m\sum_{i=0}^m\binom mi\labs{w(t-\e h_{m,i})}^2$.

    \emph{Step $3$ (integration).} Fix $i\in\{0,\dots,m\}$. By \eqref{interp:Delta-explicit} we have $\labs{h_{m,i}}\le m\gamma$, hence $\labs{\e h_{m,i}}\le m\e\gamma$; consequently, if $t\in A$ then $t-\e h_{m,i}\in(A)^{m\e\gamma}$. The change of variables $u=t-\e h_{m,i}$, which is a translation and therefore preserves the Lebesgue measure, gives
    \[
    \int_A\labs{w\big(t-\e h_{m,i}\big)}^2dt=\int_{A-\e h_{m,i}}\labs{w(u)}^2du\leq\int_{(A)^{m\e\gamma}}\labs w^2du ,
    \]
    the inequality because $A-\e h_{m,i}\subset(A)^{m\e\gamma}$ and the integrand is non-negative. Integrating the bound of Step 2 over $A$, summing the $m+1$ resulting terms, and using $\sum_{i=0}^m\binom mi=2^m$ once more, we obtain
    \[\int_A\abs{\Delta^m_\e v}^2dt\leq2^m\sum_{i=0}^m\binom mi\int_{(A)^{m\e\gamma}}\labs w^2\,du=4^m\int_{(A)^{m\e\gamma}}(v-1)^2dt .\]

    \emph{Step $4$ (estimate by the potential).} By the first inequality in \eqref{interp:crude-pointwise},
    $$\int_{(A)^{m\e\gamma}}(v-1)^2dt\le\frac2{\alpha_W}\int_{(A)^{m\e\gamma}}W(v)\,dt+8\labs{(A)^{m\e\gamma}}.$$ Dividing by $\e$ gives the assertion.
\end{proof}

The following lemma plays the role of \cite[Lemma 3.4]{DalFonLeo16}.

\begin{lemma}[Transition cost]\label{Lemma:L3}
    Assume \ref{J2}, \ref{HP1:W wells}, and \ref{HP2:W quadratic}, and set $R:=(k+2)\gamma_J+1$. There exists $c_{L3}=c_{L3}(k,J,W)>0$ with the following property. Let $\e>0$, $\sigma<\tau$, and $v\in W^{k,2}\big((\sigma-R\e,\tau+R\e)\big)$ be such that
    \[
    \labs{v(\sigma)}\le\tfrac12,\quad \labs{v(\tau)}\le\tfrac12,\quad\labs{v(\tau)-v(\sigma)}\ge\tfrac12,\quad \labs v\le\tfrac12\ \text{on }(\sigma,\tau).
    \]
    Then $F^\xi_\e\big(v;(\sigma-R\e,\tau+R\e)\big)\ge c_{L3}$.
\end{lemma}

Note that the statement covers both complete transitions $\mp\frac12\to\pm\frac12$ and \emph{half} transitions $0\to\pm\frac12$; the latter are what the counting argument of Lemma~\ref{Lemma:Bfine} uses.

\begin{proof}
    By \eqref{interp:scaling} we may assume $\e=1$. Write $I_R:=(\sigma-R,\tau+R)$, $F:=F^\xi_1(v;I_R)$ and $\ell:=\tau-\sigma$. We produce two lower bounds for $F$, one from the potential and one from the derivative, both depending on $\ell$. We then combine them and analyse the dependence on $\ell$.

    \emph{The potential bound.} On $(\sigma,\tau)$ we have $\labs v\le\frac12$, hence $W(v)\ge\alpha_W(\labs v-1)^2\ge\alpha_W/4$ by \ref{HP2:W quadratic}, so that
    \begin{equation}\label{interp:L3-potential}
        F\ \geq\ \int_\sigma^\tau W(v)\,dt\ \geq\ \frac{\alpha_W}{4}\,\ell .
    \end{equation}
    In particular,the conclusion holds with the constant $\alpha_W/4$ whenever $\ell\ge1$, and from now on we assume $\ell<1$.

    \emph{The derivative bound.} Choose an interval $I_1$ of length $1$ with $(\sigma,\tau)\subset I_1\subset I_R$; this is possible since $\ell<1$ and $R\ge1+k\gamma$. We argue in four steps.

    {(a)} Applying Theorem~\ref{Theo:telescoping} at $\e=1$ with $A=I_1$ (this is possible because $(I_1)^{k\gamma}\subset I_R$) together with Lemma~\ref{Lemma:Bcrude} at $m=k$, and observing that $\labs{(I_1)^{k\gamma}}=1+2k\gamma$ is a constant, we obtain
    \[\norma{v^{(k)}}{\elle2(I_1)}^2\leq C_5\big[F+1\big],\qquad C_5=C_5(k,J,W).\]

    {(b)} By the third inequality in \eqref{interp:crude-pointwise}, $\norma{v}{\elle2(I_1)}^2\le\frac{2}{\alpha_W}\int_{I_1}W(v)\,dt+8\le\frac 2{\alpha_W}F+8$.

    {(c)} On the unit interval $I_1$, the norms $\norma{\cdot}{W^{k,2}(I_1)}$ and $\norma\cdot{\elle2(I_1)}+\norma{\cdot^{(k)}}{\elle2(I_1)}$ are equivalent, with a constant depending only on $k$; hence
    $\norma{v'}{\elle2(I_1)}^2\le C(k)\big(\norma v{\elle2(I_1)}^2+\norma{v^{(k)}}{\elle2(I_1)}^2\big)\le C_4\big[F+1\big]$, with $C_4=C_4(k,J,W)$.

    {(d)} By H\"older's inequality,
    \[\tfrac12\le\labs{v(\tau)-v(\sigma)}=\bigg|\int_\sigma^\tau v'\,dt\bigg|\le\ell^{1/2}\norma{v'}{\elle2(\sigma,\tau)}\le\ell^{1/2}C_4^{1/2}\big[F+1\big]^{1/2} ,\]
    that is
    \begin{equation}\label{interp:L3-derivative}
        F+1\ \geq\ \frac1{4\,C_4\,\ell} .
    \end{equation}

    \emph{Conclusion.} Recall that $\ell<1$. If $\ell\le\frac1{8C_4}$, then \eqref{interp:L3-derivative} gives  $F\ge1$. If instead $\frac1{8C_4}<\ell<1$, then \eqref{interp:L3-potential} gives $F\ge\frac{\alpha_W}{32C_4}$. Recalling that $F\ge\frac{\alpha_W}4$ when $\ell\ge1$, the conclusion follows in all cases with
    \[c_{L3}:=\min\Big\{1,\ \frac{\alpha_W}{4},\ \frac{\alpha_W}{32\,C_4}\Big\} . \qedhere\]
\end{proof}

\begin{lemma}[Fine bottom estimate]\label{Lemma:Bfine}
    Assume \ref{J2} and \ref{HP1:W wells} and \ref{HP2:W quadratic}, and let $1\le m\le k$. Set $c^\sharp:=(2k+2)\gamma_J+2$. There is $C^\sharp=C^\sharp(k,J,W)$ such that for every $\e>0$ and every open $A\subset\R$ with $v\in W^{k,2}\big((A)^{c^\sharp\e}\big)$,
    \[
    Q_{0,m}(A)\leq C^\sharp\,F^\xi_\e\big(v;(A)^{c^\sharp\e}\big).
    \]
\end{lemma}
\begin{proof}
    Set $r:=m\e\gamma$ and split $A=U\cup V\cup Z$ according to the signs of $v$ at the $m+1$ sample points of $\Delta_\e^m$ at $t$:
    \[
    \begin{gathered}
    V:=\{t\in A: v\ge0\text{ at all sample points}\},\qquad
    U:=\{t\in A: v\le0\text{ at all sample points}\},\\
    Z:=A\setminus(U\cup V).
    \end{gathered}
    \]

    \emph{On $V$ and $U$.} For $V$, since $\Delta_\e^mv=\Delta_\e^m(v-1)$, the binomial Cauchy--Schwarz inequality of Step 2 of the proof of Lemma~\ref{Lemma:Bcrude} gives
    \[
    \abs{\Delta_\e^mv(t)}^2\leq2^m\sum_{i=0}^m\binom mi\,\big(v-1\big)^2\big(t-\e h_{m,i}\big) ,
    \]
    and at each sample point $v\ge0$, so that there $(v-1)^2=(\labs v-1)^2\le W(v)/\alpha_W$ by \ref{HP2:W quadratic}. Integrating as in Step 3 of the proof of Lemma~\ref{Lemma:Bcrude},
    \[
    \frac1\e\int_V\abs{\Delta_\e^mv}^2dt\leq\frac{4^m}{\alpha_W}\cdot\frac1\e\int_{(A)^r}W(v)\,dt .
    \] The set $U$ is treated symmetrically, with $v+1$ in place of $v-1$. We note that here the global bound \ref{HP2:W quadratic} suffices and no refinement of $W$ near the wells of the type \cite[(2.8)--(2.9)]{DalFonLeo16} is needed. .

    \emph{On $Z$.} If $t\in Z$, there are sample points where $v>0$ and sample points where $v<0$; since $v\in C^0$, then there is a zero $z(t)\in[t-r,t+r]$ of $v$. The pointwise bound \eqref{interp:crude-pointwise} gives
    \[
    \frac1\e\int_Z\abs{\Delta_\e^mv}^2dt
    \leq\frac{2\cdot4^m}{\alpha_W}\cdot\frac1\e\int_{(A)^r}W(v)\,dt
    +\frac{8\cdot4^m}{\e}\labs Z ,
    \]
    so that it remains to prove the measure bound
    \begin{equation}\label{interp:Zbound}
        \labs Z\leq C_Z\,\e\,F^\xi_\e\big(v;(A)^{c^\sharp\e}\big),\qquad C_Z=C_Z(k,J,W).
    \end{equation}
    Let $\{t_i\}_{i\in\mathcal I}$ be a maximal $2r$-separated subset of $Z$. By maximality $Z\subset\bigcup_i[t_i-2r,t_i+2r]$, so that $\labs Z\le 4r\,\#\mathcal I$; the windows $[t_i-r,t_i+r]$ are pairwise disjoint, and each of them contains a zero $z_i$ of $v$. We distinguish two cases.
    \begin{assumption}
        \item If $\labs v\le\frac12$ on $[z_i-\e,z_i+\e]$, then $W(v)\ge\alpha_W/4$ there by \ref{HP2:W quadratic}, so that $\frac1\e\int_{[z_i-\e,z_i+\e]}W(v)\,dt\ge\alpha_W/2$.
        \item Otherwise, there is $w_i$ with $\labs{w_i-z_i}\le\e$ and $\labs{v(w_i)}>\frac12$; taking the first exit from $\{\labs v\le\frac12\}$ starting at $z_i$, we find $w_i'$ between $z_i$ and $w_i$ with $\labs{v(w_i')}=\frac12$ and $\labs v\le\frac12$ in between. Then $(\sigma,\tau):=(z_i\wedge w_i',z_i\vee w_i')$ satisfies the hypotheses of Lemma~\ref{Lemma:L3} and $\tau-\sigma\le\e$, so $F^\xi_\e(v;(\sigma-R\e,\tau+R\e))\ge c_{L3}$.
    \end{assumption}
    In both cases, the interval $K_i:=[t_i-r-(R+1)\e,\ t_i+r+(R+1)\e]$ carries an energy at least $c_0:=\min\{\alpha_W/2,c_{L3}\}$. We claim that the overlapping multiplicity of the family $\{K_i\}_{i\in\mathcal I}$ is bounded by a constant depending only on $k$ and $\gamma_J$. Indeed, fix $x\in\R$; if $x\in K_i$, then $\labs{t_i-x}\le r+(R+1)\e$, so that all such centres $t_i$ lie in an interval of length $2\big(r+(R+1)\e\big)$, and since their distance is at least $2r$, their number is at most
    \[
    1+\frac{2\big(r+(R+1)\e\big)}{2r}=2+\frac{(R+1)\e}{r}\leq 2+\frac{R+1}{\gamma_J}=:N_0 ,
    \]
    where we used $r=m\e\gamma_J\ge\e\gamma_J$. Note that $N_0$ depends only on $k$ and $\gamma_J$, and in particular not on $m$, $\e$, nor on $A$, and the enlargement of the windows may produce only a bounded number of overlaps. Since $F^\xi_\e(v;\cdot)$ is superadditive on families of intervals up to the multiplicity of the overlap (for the seminorm part, one restricts both integration variables to $K_i$, and the resulting sum undercounts $\mathcal E^\xi_\e$ at most $N_0$ times), we obtain $\#\mathcal I\le\frac{N_0}{c_0}F^\xi_\e(v;(A)^{c^\sharp\e})$ and therefore \eqref{interp:Zbound}, with $C_Z:=\frac{4k\gamma_JN_0}{c_0}$, because $\labs Z\le4r\,\#\mathcal I$ and $r=m\e\gamma_J\le k\e\gamma_J$. Finally, $K_i\subset(A)^{r+(R+1)\e}\subset(A)^{c^\sharp\e}$, so that all the energies above are computed on $(A)^{c^\sharp\e}$.

    \emph{Sum of the contributions.} The three sets $U$, $V$, and $Z$ cover $A$ (and $Z$ is disjoint from $U\cup V$, while $U$ and $V$ may overlap), so that, adding the bound obtained on $V$, the same bound on $U$, and the bound obtained on $Z$,
    \begin{eqnarray*}
     Q_{0,m}(A)&\le&\frac1\e\int_U\abs{\Delta^m_\e v}^2dt+\frac1\e\int_V\abs{\Delta^m_\e v}^2dt+\frac1\e\int_Z\abs{\Delta^m_\e v}^2dt\\
    &\leq&\frac{4\cdot4^m}{\alpha_W}\cdot\frac1\e\int_{(A)^{r}}W(v)\,dt+\frac{8\cdot 4^m}{\e}\labs Z . 
    \end{eqnarray*}
    The first term is bounded by $\frac{4\cdot4^m}{\alpha_W}F^\xi_\e\big(v;(A)^{c^\sharp\e}\big)$, because $(A)^r\subset(A)^{c^\sharp\e}$ and the potential is one of the two non-negative terms of $F^\xi_\e$; the second is bounded by $8\cdot4^mC_ZF^\xi_\e\big(v;(A)^{c^\sharp\e}\big)$ by \eqref{interp:Zbound}. This proves the lemma with
    \[
    C^\sharp:=4^{m}\Big(\frac{4}{\alpha_W}+8\,C_Z\Big)\leq 4^{k}\Big(\frac{4}{\alpha_W}+8\,C_Z\Big) . \qedhere
    \]
\end{proof}

\subsection{The one-dimensional interpolation inequality}

\begin{theo}[Interpolation in dimension one]\label{Theo:interp1d}
    Assume \ref{J2}, \ref{HP1:W wells}, and \ref{HP2:W quadratic}, and set $c_k:=(2k+2)\gamma_J+3$. There is $C_A=C_A(k,J,W)$ such that for every $\e>0$, every $\xi\in\Sd$, every open $A\subset\R$, every $v\in W^{k,2}\big((A)^{c_k\e}\big)$, and every $\ell\in\{1,\dots,k\}$,
    \begin{equation}\label{interp:1d}
        \e^{2\ell-1}\int_A\big|v^{(\ell)}(t)\big|^2dt\leq C_A\,F^\xi_\e\big(v;(A)^{c_k\e}\big).
    \end{equation}
    All constants depend on $J$ only through $(\gamma_J,\delta_J,c_J)$; hence, they are \emph{uniform in $\xi$}, and on $W$ only through $\alpha_W$. 
\end{theo}

\begin{proof}
    \emph{Step $1$ (the top order $\ell=k$).} Combining Theorem~\ref{Theo:telescoping} on $A$ with Lemma~\ref{Lemma:Bfine} at $m=k$,
    \[
    \e^{2k-1}\int_A\big|v^{(k)}\big|^2dt\leq C_T\Big(\mathcal E^\xi_\e\big(v;(A)^{k\e\gamma}\big)+Q_{0,k}(A)\Big)
    \leq C_T(1+C^\sharp)F^\xi_\e\big(v;(A)^{c^\sharp\e}\big).
    \]

    \emph{Step $2$ (the intermediate orders $1\le\ell<k$).} By \eqref{interp:scaling} we may assume $\e=1$. We tile $\R$ by the half-open unit windows $I_i:=[i,i+1)$, $i\in\Z$, and set $\mathcal I:=\{i:I_i\cap A\ne\emptyset\}$, so that the $I_i$, $i\in\mathcal I$, are pairwise disjoint and $\bigcup_{i\in\mathcal I}I_i\subset (A)^1$. For $i\in\mathcal I$ we choose a \emph{well} $\varsigma_i\in\{-1,1\}$: $\varsigma_i:=1$ if $v\ge0$ on $I_i$, $\varsigma_i:=-1$ if $v\le0$ on $I_i$; otherwise, we set $\varsigma_i:=1$ and call $i$ \emph{bad}, $i\in\mathcal Z$.

    Since $\varsigma_i$ is a constant, $(v-\varsigma_i)^{(j)}=v^{(j)}$ for $j\ge1$, so the equivalence of $\norma\cdot{W^{k,2}(I_i)}$ with $\norma\cdot{\elle2(I_i)}+\norma{\cdot^{(k)}}{\elle2(I_i)}$ on the unit interval gives, for $1\le\ell\le k$,
    \begin{equation}\label{interp:GNwindow}
        \int_{I_i}\big|v^{(\ell)}\big|^2dt\leq C(k)\bigg(\int_{I_i}\labs{v-\varsigma_i}^2dt+\int_{I_i}\big|v^{(k)}\big|^2dt\bigg).
    \end{equation}
    If $i\notin\mathcal Z$, then $v$ has the sign $\varsigma_i$ on $I_i$, so that $(v-\varsigma_i)^2=(\labs v-1)^2\le W(v)/\alpha_W$ by \ref{HP2:W quadratic}; if $i\in\mathcal Z$, we use instead \eqref{interp:crude-pointwise}, which gives $\int_{I_i}\labs{v-\varsigma_i}^2dt\le\frac C{\alpha_W}\int_{I_i}W(v)\,dt+C$.

    It remains to count the bad windows. If $i\in\mathcal Z$, then $v$ vanishes at some $z_i\in\overline{I_i}$, and the dichotomy in the proof of Lemma~\ref{Lemma:Bfine} applies verbatim at $\e=1$: either $\labs v\le\frac12$ on $[z_i-1,z_i+1]$, and then $\int_{[z_i-1,z_i+1]}W(v)\,dt\ge\alpha_W/2$, or a half transition occurs, and Lemma~\ref{Lemma:L3} yields an energy $\ge c_{L3}$ on an interval of length $\le2R+2$ containing $z_i$. In both cases, $K_i:=[i-R-1,i+R+2]$ carries an energy of at least $c_0=\min\{\alpha_W/2,c_{L3}\}$, and the $K_i$ have integer separated centres and bounded length; hence, overlapping multiplicity at most $2R+4$. By superadditivity,
    \begin{equation}\label{interp:badcount}
        \#\mathcal Z\leq\frac{2R+4}{c_0}F^\xi_1\big(v;(A)^{R+2}\big).
    \end{equation}
    Summing \eqref{interp:GNwindow} over $i\in\mathcal I$ and using the fact that the $I_i$ are disjoint,
    \[
    \int_A\big|v^{(\ell)}\big|^2dt\leq\sum_{i\in\mathcal I}\int_{I_i}\big|v^{(\ell)}\big|^2dt
    \leq C(k)\bigg(\frac C{\alpha_W}\int_{(A)^1}W(v)\,dt+C\,\#\mathcal Z+\int_{(A)^1}\big|v^{(k)}\big|^2dt\bigg).
    \]
    The first term is bounded by $CF^\xi_1(v;(A)^1)$, the second is estimated by \eqref{interp:badcount}, and the third by Step~1 applied on $(A)^1$. All the energies involved are computed inside $(A)^{c_k}$: Step 1 on $(A)^1$ involves $(A)^{1+k\gamma_J}$ through Theorem~\ref{Theo:telescoping} and $(A)^{1+c^\sharp}$ through Lemma~\ref{Lemma:Bfine}, and the intervals $K_i$ are contained in $(A)^{R+2}$; since $\max\{1+k\gamma_J,1+c^\sharp,R+2\}=1+c^\sharp=c_k$, this proves \eqref{interp:1d} at $\e=1$, and rescaling by \eqref{interp:scaling} we conclude.
\end{proof}

\subsection{From one dimension to higher dimension: the spherical tensor norm}

The following elementary result is the extension to an arbitrary order $k$ of the identity $\int_{\Sd}\labs{a\cdot\xi}^2d\H(\xi)=\omega_d\labs a^2$, which is used for $k=1$ in \cite[Lemma 4.3]{DalFonLeo16}. It is what allows the $d$-dimensional statement to be recovered from the one-dimensional one by slicing in every direction and integrating over the sphere.

\begin{theo}[Definition of a norm on symmetric $k$-tensors by integrating over the sphere]\label{Theo:tensornorm}
    Let $\operatorname{Sym}^k(\R^d)$ be the space of symmetric $k$-tensors on $\R^d$ and set, for $T\in\operatorname{Sym}^k(\R^d)$,
    \[N(T):=\Big(\int_{\Sd}\labs{T[\xi^{\otimes k}]}^2d\H(\xi)\Big)^{1/2}.\]
    Then $N$ is a norm on $\operatorname{Sym}^k(\R^d)$, so there are constants $0<c_{d,k}\le C_{d,k}\le\H(\Sd)$ such that
    \[c_{d,k}\labs T^2\leq N(T)^2\leq C_{d,k}\labs T^2\qquad\text{for every }T\in\operatorname{Sym}^k(\R^d),\]
    where $\labs\cdot$ denotes the Hilbert--Schmidt norm.
\end{theo}
\begin{proof}
    For $T\in\operatorname{Sym}^k(\R^d)$, let $q_T(\xi):=T[\xi^{\otimes k}]$ be a homogeneous polynomial of degree $k$ on $\R^d$; then $N(T)=\norma{q_T}{\elle2(\Sd)}$. The map $T\mapsto q_T$ is linear, and it is injective on $\operatorname{Sym}^k(\R^d)$: if $q_T$ vanishes on $\Sd$, then it vanishes on $\R^d$ by $k$-homogeneity, and the polarisation identity
    \[
    T[w_1,\dots,w_k]=\frac1{2^kk!}\sum_{\varsigma\in\{-1,1\}^k}\varsigma_1\cdots\varsigma_k\;q_T\big(\varsigma_1w_1+\dots+\varsigma_kw_k\big)
    \]
    then gives $T=0$. Hence, $N^2$ is a positive definite quadratic form on $\operatorname{Sym}^k(\R^d)$, and $N$ is a norm. Since $\operatorname{Sym}^k(\R^d)$ is finite dimensional, $N$ and $\labs\cdot$ are equivalent, which gives the two constants; the upper bound may be taken to be $\H(\Sd)$ because $\labs{T[\xi^{\otimes k}]}\le\labs T\labs{\xi^{\otimes k}}=\labs T$ for $\labs\xi=1$ by the Cauchy--Schwarz inequality for the Hilbert--Schmidt scalar product.
\end{proof}

\begin{remark}\label{Rmk:symmetry}
    On non-symmetric tensors $N$ is only a seminorm: for $k=2$ the tensor $T=e_1\otimes e_2-e_2\otimes e_1$ is non-zero and satisfies $T[\xi\otimes\xi]=0$ for every $\xi$. 
\end{remark}

\begin{cor}\label{Cor:tensornorm}
    Let $U\subset\R^d$ be open, and let $u\in W^{\ell,2}(U)$. Then, for almost every $x\in U$,
    \[c_{d,\ell}\abs{\Der\ell u(x)}^2\leq\int_{\Sd}\abs{\partial^{(\ell)}_\xi u(x)}^2d\H(\xi),\qquad \partial^{(\ell)}_\xi u:=\Der\ell u\,[\xi^{\otimes\ell}].\]
\end{cor}

\begin{theo}[Interpolation estimate]\label{Theo:interpolation}
    Let $d\ge2$, $k\ge1$, and assume \ref{J2}, \ref{HP1:W wells}, and \ref{HP2:W quadratic}. There is $C=C(d,k,J,W)$ such that for every $\e>0$, every open $A$ with $(A)^{c_k\e}\subset\Omega$, every $u\in W^{k,2}_{\rm loc}(\Omega)$ with $F_\e(u;\Omega)<+\infty$, and every $\ell\in\{1,\dots,k\}$,
    \begin{equation}\label{interp:d}
        \e^{2\ell-1}\int_A\big|\Der\ell u(x)\big|^2dx\leq C\,F_\e\big(u;(A)^{c_k\e}\big),
    \end{equation}
    with $c_k$ as in Theorem~{\rm\ref{Theo:interp1d}}.
\end{theo}
\begin{proof}
    Assume first that $u\in W^{k,2}\big((A)^{c_k\e}\big)$, so that, by \eqref{slicing:derivatives}, for every $\xi\in\Sd$ and $\H$-almost every $y\in\Pi_\xi$, the section $u_{y,\xi}$ belongs to $W^{k,2}$ of the corresponding section of $(A)^{c_k\e}$. With fixed $\ell$, Corollary~\ref{Cor:tensornorm} and Fubini's theorem give
    \[
    \e^{2\ell-1}\int_A\abs{\Der\ell u}^2dx\leq\frac1{c_{d,\ell}}\int_{\Sd}\int_{\Pi_\xi}\e^{2\ell-1}\int_{A_{y,\xi}}\abs{(u_{y,\xi})^{(\ell)}(t)}^2dt\,d\H(y)\,d\H(\xi),
    \]
    where $(u_{y,\xi})^{(j)}(t)=\partial^{(j)}_\xi u(y+t\xi)$ for almost every $t$ on almost every section, because $u\in W^{k,2}_{\rm loc}(\Omega)$ (Step 1 of the proof of Lemma~\ref{Lemma:Slicing}). We now apply Theorem~\ref{Theo:interp1d} on each section, with $A$ replaced by $A_{y,\xi}$ and the energy computed on $I:=\big((A)^{c_k\e}\big)_{y,\xi}\supset (A_{y,\xi})^{c_k\e}$, which is allowed because $F^\xi_\e(v;\cdot)$ is non-decreasing with respect to inclusion. By Fubini's theorem, we have
    \[\int_{\Sd}\int_{\Pi_\xi}\frac1\e\int_{I} W(u_{y,\xi})\,dt\,d\H(y)\,d\H(\xi)=\H(\Sd)\,\frac1\e\int_{(A)^{c_k\e}} W(u)\,dx.\]
 Similarly, for the seminorm by the change of variables \eqref{slicing:BP}, which holds for every kernel: applied to $G(x,x'):=\rchi_{(A)^{c_k\e}}(x)\rchi_{(A)^{c_k\e}}(x')J_\e(x-x')\labs{\Der ku(x)-\Der ku(x')}^2$, together with $J_\e((\tau-t)\xi)\labs{\tau-t}^{d-1}=J^\xi_\e(\tau-t)$, the bound $\labs{T[\xi^{\otimes k}]-T'[\xi^{\otimes k}]}\le\labs{T-T'}$, and the identity \eqref{slicing:chainrule}, it gives
    \[\int_{\Sd}\int_{\Pi_\xi}\mathcal E^\xi_\e(u_{y,\xi};I)\,d\H(y)\,d\H(\xi)\le2\,\mathcal J_\e\big(u;(A)^{c_k\e}\big)\]
    (cf.~\cite[Proposition 2.2]{DalFonLeo16}). This gives \eqref{interp:d}, with $C=C_A\max\{\H(\Sd),2\}/\min_\ell c_{d,\ell}$.

    In the general case $u\in W^{k,2}_{\rm loc}(\Omega)$, for $n\in\N$ let $A_n:=\{x\in A:\operatorname{dist}(x,\partial A)>1/n,\ \labs x<n\}$. The sets $A_n$ are open and increase to $A$, and $(A_n)^{c_k\e}$ is bounded with closure contained in $(A)^{c_k\e}\subset\Omega$; hence $u\in W^{k,2}\big((A_n)^{c_k\e}\big)$, and the first part of the proof gives \eqref{interp:d} with $A_n$ in place of $A$ on the left-hand side and $F_\e\big(u;(A_n)^{c_k\e}\big)\le F_\e\big(u;(A)^{c_k\e}\big)$ on the right-hand side. Letting $n\to+\infty$, the monotone-convergence theorem concludes the proof.
\end{proof}

\begin{remark}[Hypotheses of the interpolation estimate]\label{Rmk:no-hyp}\label{Rmk:necessity}
    Theorem~\ref{Theo:interpolation} requires neither an extension of $u$ outside $\Omega$, and hence no extension-domain hypothesis, nor an upper bound of the form $W(z)\le\gamma_W(\labs z-1)^2$; both would be needed if the estimate were proved by extending $u$ outside $\Omega$. Its right-hand side carries no additive constant. The price is that the estimate is interior: the right-hand side is computed on the enlarged set $(A)^{c_k\e}$. This has no consequence in all the applications below, where $A$ is at a distance much larger than $\e$ from $\partial\Omega$. An upper quadratic bound for $W$ near $\pm1$ enters this paper only in Corollary~\ref{Cor:endpoints}, through the one-dimensional results of \cite{Solci-higherorder}.

    The lower quadratic bound \ref{HP2:W quadratic}, on the other hand, is necessary. Suppose that an interpolation estimate of the form \eqref{interp:d} holds at $\ell=k$, $\e=1$, in the weak form
    $\int_{(0,1)^d}\labs{\Der ku}^2dx\le C\big(\int_{A'}W(u)dx+\mathcal J_1(u;A')+1\big)$
    for all $u\in C^\infty(\R^d)$, where $A'\supset(0,1)^d$ is bounded and $\mathcal J_1$ is the seminorm term of \eqref{interp:energies} for an arbitrary kernel. Testing with $u_\lambda(x):=\lambda x_1^k/k!$, for which $\Der ku_\lambda\equiv\lambda\,e_1^{\otimes k}$ is constant and hence $\mathcal J_1(u_\lambda)=0$ for every kernel, one gets $\lambda^2\le C\big(\int_{A'}W(u_\lambda)\,dx+1\big)$ for every $\lambda>0$. If $W(z)=o(z^2)$ as $\labs z\to\infty$, splitting $A'$ into $\{\labs{u_\lambda}\le M\}$ and its complement gives $\int_{A'}W(u_\lambda)\,dx\le C_M\labs{A'}+\eta C(A',k)\lambda^2$ with $\eta$ arbitrarily small, a contradiction for $\lambda$ large.
\end{remark}

\section{A general modification theorem}\label{Sec:modification}

In this section, we prove a general version of a theorem used in \cite{DalFonLeo16}. The purpose of this result is to show that it is possible to modify a converging sequence with equi-bounded energy in such a way that the new sequence still has the same limit $u$, is equal to a mollification of $u$ close to $\{\labs u=1\}$, and its energy is increased by a small quantity.

We introduce some additional notation following that in the paper \cite{DalFonLeo16}, from which we will take or modify some results.

If $E$ and $F$ are subsets of $\Omega$ and $u\in H^{k+s}(\Omega)$, then we use the notation
\begin{equation}\label{HksAB}
    [u]^2_{k+s}(E,F)=\int_E\int_F \frac{|\nabla ^{(k)}u(x)- \nabla ^{(k)}u(y)|^2}{\anor{x-y}^{d+2s}}dx\,dy.
\end{equation}
We also write $[u]^2_{k+s}(E):=[u]^2_{k+s}(E,E)$. Note that $[u]^2_{k+s}(E,F)=[u]^2_{k+s}(F,E)$, and recall that if $E$ and $F$ are disjoint,
\begin{equation}\label{Split:Gagliardo:union}
    [u]^2_{k+s}(E\cup F)=
    [u]^2_{k+s}(E)+[u]^2_{k+s}(F)+2[u]^2_{k+s}(E,F).
\end{equation}
Given $\nu \in \Sd$, let
$$
w^\nu(x):=\left\{\begin{aligned}
1 & \text { if } x \cdot \nu>0 \\
-1 & \text { if } x \cdot \nu<0.
\end{aligned}\right.
$$
When $\nu=e_d$, the superscript $\nu$ is omitted. Let $\theta \in C_c^{\infty}\left(\R^d\right)$ be a non-negative function such that $\operatorname{supp} \theta \subset B_1(0), \int_{\R^d} \theta(x) d x=1$, and for every $\sigma>0$, define the mollifier
\begin{equation}\label{def:convkernel}
    \theta_\sigma(x):=\frac{1}{\sigma^d} \theta\left(\frac{x}{\sigma}\right), \quad x \in \R^d .
\end{equation}
Note that $\operatorname{supp} \theta_\sigma \subset B_\sigma(0)$; there exists a constant $C_\theta>1$, independent of $\sigma$, such that
\begin{equation}\label{Convolution:uniform}    \sup _{\R^d}\Big|\Der{\ell}\left(w^\nu * \theta_\sigma\right)\Big| \leq \frac{C_\theta}{\sigma^\ell}
\end{equation}
for all $\ell\in\mathbb N$ with $\ell\ge 1$,
\begin{equation}
    \sup _{\R^d}\left|\left(w^\nu * \theta_\sigma\right)-w^\nu\right| \leq 1,
\end{equation}
and
\begin{equation}
    \left(w^\nu * \theta_\sigma\right)(x)=1 \quad \text { if } x \cdot \nu>\sigma, \quad\left(w^\nu * \theta_\sigma\right)(x)=-1 \quad \text { if } x \cdot \nu<-\sigma,
\end{equation}
so that
\begin{equation}\label{Convolution:zerograd}
    \Der{\ell}\left(w^\nu * \theta_\sigma\right)(x)=0  \text { if }|x \cdot \nu|>\sigma,
\end{equation}
for all $\ell\in\mathbb N$ with $\ell\ge 1$.

Let $P$ be a bounded polyhedron of dimension $d-1$ containing $0$, and let $\nu \in \Sd$ be a normal to $P$. For every $\rho>0$, we set
\begin{equation}\label{def:prism}
P_\rho:=\{x+t \nu: x \in P, t \in(-\rho / 2, \rho / 2)\}.
\end{equation}
We are now ready to state the modification result. Note that the statement is very similar to that of \cite[Theorem 5.1]{DalFonLeo16}. The difference lies in the fact that our energy $F_\e$ depends on the $H^{k+s}$ seminorm instead of an anisotropic version of the $H^{1+s}$ seminorm.

\begin{theo}[Modification]\label{Theo:Modification} Let $W$ satisfy \ref{HP1:W wells} and \ref{HP2:W quadratic}--\ref{HP2:W decreasing}. Let $P$ be a bounded polyhedron of dimension $d-1$ containing $0$ with normal $\nu$. Let $\rho>0$ and assume that there is a sequence $\{u_\e\}_\e\subset H^{k+s}(P_\rho)$ such that $\sup_\e F_\e(u_\e;P_\rho)=M<+\infty$ and $u_\e\to w^\nu$ in $\elle2(P_\rho)$. Then there exists a constant $\delta_{P_\rho}>0$ depending only on $P_\rho$ such that for every $0<\delta<\delta_{P_\rho}$ there exists a sequence $\left\{v_\e\right\} $ in $ H_{\mathrm{loc}}^{k+s}\left(P_\rho\right) \cap L^2\left(P_\rho\right)$ such that $v_\e \rightarrow w^\nu$ in $L^2\left(P_\rho\right)$, $v_\e=u_\e$ in $\left(P_\rho\right)_{\delta}$, $v_\e=w^\nu * \theta_{\e}$ on $P_\rho \setminus\left(P_\rho\right)_{\delta/2}$, and
$$
\limsup _{\e\to0^+} {F}_{\e}\left(v_\e; P_\rho\right) \leq \limsup _{\e\to0^+} {F}_{\e}\left(u_\e; P_\rho\right)+\kappa_1 \delta,
$$
where $\kappa_1>0$ is a constant independent of $\e$ and $\delta$ (it depends on $P_\rho$ only through the constant $C_{P_\rho}$ of \eqref{proof:modtheo:Stripes difference} below, which is controlled by $\mathcal H^{d-2}(\partial P)$, and on $k$, $s$, $\anor\cdot$, $W$, and $\theta$).
\end{theo}

The proof of Theorem~\ref{Theo:Modification} requires multiple steps. We start by recalling two technical lemmata: the first one is a version of \cite[Lemma 5.3]{DalFonLeo16} with the corrected moment $\Mts$, while the second one is a simple adaptation of \cite[Lemma 5.4]{DalFonLeo16}.  The proof of Theorem~\ref{Theo:Modification} is after the lemmas..

\begin{lemma}\label{Lemma:ab}
    Let $\e>0$ and $y\in \R^d$. Let $A$ be a measurable subset of $\R^d$, and let $g:A\to\R$ be a measurable function such that there exist $a,b\in\R$.
    \begin{equation}
        0\leq g(x)\leq (a\labs{x-y})^2 \wedge b^2 \quad \text{for all }x\in A.
    \end{equation}
 Then,
    \begin{equation}
        \int_A \e^{2s}\frac{g(x)}{\anor{x-y}^{d+2s}}dx\leq \Mts((\e a) \vee b)^2
    \end{equation}
    with
    \begin{equation}
        \Mts=\int_{\R^d} \frac{1\wedge \labs x^2}{\anor x^{d+2s}}dx\ <+\infty\quad\text{for every }s\in(0,1).\label{def:Mts}
    \end{equation}
\end{lemma}

\begin{proof}
 it suffices to apply the change of variables $x-y=\e w$, together with $(\e a\labs w)^2\wedge b^2\le((\e a)\vee b)^2(1\wedge\labs w^2)$.
\end{proof}

\begin{lemma}\label{Lemma:energy-distant-sets}
    Let $\e,\delta>0$, $A$, and $B$ be open sets in $\mathbb{R}^d$, with $\operatorname{dist}(A, B) \geq \delta$, and let $u \in H^{k}(A \cup B)$. Then
$$
\int_A\int_B\frac{\labs{\nabla^{(k)}u(x)-\nabla^{(k)}u(y)}^2}{\anor{x-y}^{d+2s}}dxdy \leq \e^{-2s} \omega_1\left(\frac{\e}{\delta}\right) \int_{A \cup B}|\nabla^{(k)} u(x)|^2 d x,
$$
where
\begin{equation}\label{def:omega1}
    \omega_1(t):=2 \int_{\mathbb{R}^d \backslash B_{1 / t}(0)} \frac{1}{\anor{x}^{d+2s}} dx
\end{equation}
is such that $\omega_1(t)\to 0$ as $t\to 0^+$.
\end{lemma}

\begin{proof}
    By $\labs{a-b}^2\le2\labs a^2+2\labs b^2$ and Fubini's theorem,
    \begin{equation}\label{proof:distant:split}
        \begin{aligned}
            \int_A\int_B\frac{\labs{\Der ku(x)-\Der ku(y)}^2}{\anor{x-y}^{d+2s}}\,dx\,dy
            &\leq 2\int_A\bigg(\int_B\frac{dx}{\anor{x-y}^{d+2s}}\bigg)\abs{\Der ku(y)}^2dy\\
            &\quad+2\int_B\bigg(\int_A\frac{dy}{\anor{x-y}^{d+2s}}\bigg)\abs{\Der ku(x)}^2dx .
        \end{aligned}
    \end{equation}
    Since $\operatorname{dist}(A,B)\ge\delta$, if $y\in A$ then $B\subset\R^d\setminus B_\delta(y)$, and symmetrically, if $x\in B$ then $A\subset\R^d\setminus B_\delta(x)$. Both inner integrals in \eqref{proof:distant:split} are therefore bounded by the same quantity, which we compute by the change of variables $z=\e w$:
    \begin{equation}\label{proof:distant:tail}
        \int_{\R^d\setminus B_\delta(0)}\frac{dz}{\anor z^{d+2s}}
        =\e^{-2s}\int_{\R^d\setminus B_{\delta/\e}(0)}\frac{dw}{\anor w^{d+2s}}
        =\frac12\,\e^{-2s}\,\omega_1\Big(\frac\e\delta\Big) .
    \end{equation}
    Substituting \eqref{proof:distant:tail} into \eqref{proof:distant:split}, and using that $A$ and $B$ are disjoint, we obtain
    \[
    \int_A\int_B\frac{\labs{\Der ku(x)-\Der ku(y)}^2}{\anor{x-y}^{d+2s}}\,dx\,dy
    \leq\e^{-2s}\omega_1\Big(\frac\e\delta\Big)\bigg(\int_A\abs{\Der ku}^2dx+\int_B\abs{\Der ku}^2dx\bigg) ,
    \]
    which is the desired inequality. Finally, $\omega_1(t)\to0$ as $t\to0^+$ by dominated convergence, since $\int_{\R^d\setminus B_1(0)}\anor x^{-(d+2s)}dx<+\infty$ by \ref{J1}.
\end{proof}

\begin{proof}[Proof of Theorem \rm\ref{Theo:Modification}]
    Fix $\delta\in(0,\delta_{P_\rho})$, where $\delta_{P_\rho}\le\min\{\rho/4,1\}$ is chosen below (see \eqref{proof:modtheo:Stripes difference}), and define $\tilde u_\e=w^\nu * \theta_{\e}$. Recall that, by  \eqref{Convolution:uniform}, there exists a constant $C_{\theta}>0$ such that
    \begin{equation}\label{proof:modtheo:convolution}
        \e^\ell\norma{\Der{\ell}\tilde u_\e}{\elle\infty}\leq C_{\theta}\qquad\text{for every }\ell\in\{1,\dots,k+1\}.
    \end{equation}
    Following \cite{DalFonLeo16}, we will define the functions $v_\e$ by smooth interpolation between $u_\e$ and $\tilde u_\e$ obtained using a convex combination with parameter some smooth function $\varphi_\e$.
    We divide the proof into several steps. Throughout, $\e$ is assumed to be so small that $\e<\frac\delta4$ and $c_k\e<\frac\delta4$, where $c_k$ is the constant of Theorem~\ref{Theo:interpolation}; we also set
    \[
    D_\delta:=(P_\rho)_{\delta/4}=\{x\in P_\rho: \operatorname{dist}(x,\partial P_\rho)>\delta/4\},
    \]
    so that $(D_\delta)^{c_k\e}\subset P_\rho$ and Theorem~\ref{Theo:interpolation} give, for every $\ell\in\{1,\dots,k\}$,
    \begin{equation}\label{proof:modtheo:interp-D}
        \e^{2\ell-1}\int_{D_\delta}\abs{\Der\ell u_\e}^2dx\leq C_{\rm int}\,F_\e(u_\e;P_\rho)\leq C_{\rm int}M ,
    \end{equation}
    with $C_{\rm int}=C_{\rm int}(d,k,s,\anor\cdot,W)$. The interpolation estimate is interior, and \eqref{proof:modtheo:interp-D} is the only form in which it will be used: all the sets on which derivatives of $u_\e$ of order $\ell<k$ will be integrated below are contained in $D_\delta$.

    \smallskip
    {\em Step $1$.}{
\em Construction of the cut-off functions $\varphi_\e$ and definition of $v_\e$ as
    \begin{equation}
        v_\e=\varphi_\e u_\e+(1-\varphi_\e )\tilde u_\e.
    \end{equation}}

    We define the value $\eta_\e$ in the following way
\begin{equation}\label{proof:modtheo:eta}
        \begin{split}
            \eta_\e &=
            \sum_{\ell=0}^{k-1}\e^{2\ell}
            \int_{D_\delta}|\nabla^{(\ell)}u_\e(x)-\nabla^{(\ell)}\tilde u_\e(x)|^2\,dx \\
            &\quad+
            \sum_{\ell=0}^{k-1} \e^{2\ell+2s}\int_{D_\delta}\int_{D_\delta \setminus B_\e(y)}
            \frac{\labs {\nabla^{(\ell)}u_\e(x)-\nabla^{(\ell)}\tilde u_\e(x)}^2}{\anor{x-y}^{d+2s}}\,dx\,dy,
        \end{split}
    \end{equation}
and prove that, for fixed $\delta$, $\eta_\e$ tends to zero as $\e\to0^+$ .
    To that end, we note that, since $u_\e$ and $\tilde u_\e$ have the same limit as $\e\to0^+$, we have
    \[\lim_{\e\to 0^+}\int_{P_\rho} \labs{u_\e(x)-\tilde u_\e(x)}^2\,dx= 0 .\]
    For $\ell\in\{1,\dots, k-1\}$, by \eqref{proof:modtheo:interp-D} we know that
    \[\e^{2\ell}\norma{\nabla^{(\ell)}u_\e}{\elle2(D_\delta)}^2
    =
    \e\,\e^{2\ell-1}\norma{\nabla^{(\ell)}u_\e}{\elle2(D_\delta)}^2
    \leq
    C_{\rm int}M\e ,\]
    while by \eqref{proof:modtheo:convolution} and \eqref{Convolution:zerograd} we have
    \[
    \e^{2\ell}|\nabla^{(\ell)}\tilde u_\e|^2\leq C_{\theta}^2\rchi_{P_{2\e}}, \qquad\text{so that}\qquad \e^{2\ell}\int_{P_\rho}|\nabla^{(\ell)}\tilde u_\e|^2dx\le C_\theta^2\,\mathcal L^d(P_{2\e})\to0 ,
    \]
    which proves that the first sum of \eqref{proof:modtheo:eta} tends to zero.
    For the second sum of \eqref{proof:modtheo:eta}, we proceed in the following way, writing
    \begin{equation}
        \begin{split}
            \e^{2\ell+2s}\int_{D_\delta}&\int_{D_\delta \setminus B_\e(y)}
            \frac{\labs {\nabla^{(\ell)}u_\e(x)-\nabla^{(\ell)}\tilde u_\e(x)}^2}{\anor{x-y}^{d+2s}}\,dx\,dy\\
            &=
            \int_{D_\delta}\bigg(\int_{D_\delta \setminus B_\e(x)}
            \frac{\e^{2s}}{\anor{x-y}^{d+2s}}\,dy\bigg)
            \e^{2\ell}|\nabla^{(\ell)}u_\e(x)-\nabla^{(\ell)}\tilde u_\e(x)|^2dx\\
            &\leq
            C\int_{D_\delta}\e^{2\ell}| {\nabla^{(\ell)}u_\e(x)-\nabla^{(\ell)}\tilde u_\e(x)}|^2dx,
        \end{split}
    \end{equation}
    with $C:=\displaystyle\int_{\R^d\setminus B_1(0)}\frac{dz}{\anor{z}^{d+2s}}\le\Mts<+\infty$, which is finite by \ref{J1} and obtained from the inner integral by the two changes of variables $z=y-x$ and $z=\e w$, since
    \[\int_{\R^d\setminus B_\e(x)}\frac{\e^{2s}}{\anor{x-y}^{d+2s}}\,dy=\e^{2s}\int_{\R^d\setminus B_\e(0)}\frac{dz}{\anor z^{d+2s}}=\int_{\R^d\setminus B_1(0)}\frac{dw}{\anor w^{d+2s}}\]
    for every $x$. By the first part, this term tends to $0$ as well, completing the proof that $\eta_\e\to0$.

\smallskip
    For every open set $A\subset D_\delta$, recalling the notation \eqref{HksAB}, we define the value $\mathcal{G}_\e(A)$ as
    \begin{equation}\label{proof:modtheo:defG}
    \begin{split}
        \mathcal{G}_\e(A)
        =&\ 
        \e^{2(k+s)-1}\semin{u_\e}{k+s}^2(A,P_\rho)+\frac1\e\int_A W(u_\e)dx+\sum_{\ell=1}^k \e^{2\ell-1}\int_A \abs{\nabla^{(\ell)}u_\e}^2\,dx
        \\&+
            \sum_{\ell=0}^{k-1}\e^{2\ell-1}
            \int_{A}\abs {\nabla^{(\ell)}u_\e(x)-\nabla^{(\ell)}\tilde u_\e(x)}^2\,dx \\
            &+
            \sum_{\ell=0}^{k-1} \e^{2\ell+2s-1}\int_{A}\int_{D_\delta \setminus B_\e(y)}
            \frac{\abs {\nabla^{(\ell)}u_\e(x)-\nabla^{(\ell)}\tilde u_\e(x)}^2}{\anor{x-y}^{d+2s}}\,dx\,dy.
    \end{split}
    \end{equation}
    Note that $A\mapsto\mathcal G_\e(A)$ is additive on disjoint open subsets of $D_\delta$.

    Now, we define $m_\e\in\N$ as the unique integer such that
    $\e^\frac12+\eta_\e^\frac12< \e m_\e\leq \e^\frac12+\eta_\e^\frac12+\e$.
    Note that, for $\e$ small enough, $m_\e$ satisfies the following properties
    \begin{equation}\label{proof:modtheo:m_eps}
        \frac1{m_\e}\leq\e^\frac12,\quad
        m_\e\leq2\frac{\e^\frac12+\eta_\e^\frac12}{\e},\quad 
        \frac{\eta_\e}{m_\e\e}\leq \e^\frac12+\eta_\e^\frac12,\quad
        m_\e\e\leq2\big(\e^\frac12+\eta_\e^\frac12\big).
    \end{equation}

    Consider the set
    \begin{equation}
        S=\Big\{x\in P_\rho \,:\, \frac\delta2<\operatorname{dist}(x,\partial P_\rho)\leq\delta\Big\}\subset D_\delta,
    \end{equation}
    and divide it in $m_\e$ stripes $S^i_\e$, for $i\in\{1, \ldots, m_\e\}$, as follows:
    \begin{equation}
        S^i_\e=
        \Big\{x\in P_\rho \,:\, \frac\delta2+\frac{(i-1)\delta}{2m_\e}
        <\operatorname{dist}(x,\partial P_\rho)\leq
        \frac\delta2+\frac{i\delta}{2m_\e}\Big\}.
    \end{equation}
    By the additivity of $\mathcal G_\e$, the bound $F_\e(u_\e;P_\rho)\le M$, \eqref{proof:modtheo:interp-D} and the definition of $\eta_\e$,
    \begin{equation}
        \sum_{i=1}^{m_\e} \mathcal{G}_\e(S^i_\e)=\mathcal{G}_\e(S)\leq (2+kC_{\rm int})M+\frac{\eta_\e}{\e},
    \end{equation}
    which implies that there exists $i_\e\in\{1,\dots, m_\e\}$ such that, letting $S_\e$ denote $S_\e^{i_\e}$ and $K:=(2+kC_{\rm int})M+1$, by \eqref{proof:modtheo:m_eps} we have
    \begin{equation}\label{proof:modtheo:G_on_stripe}
        \mathcal{G}_\e(S_\e)\leq \frac{K-1}{m_\e}+\frac{\eta_\e}{m_\e\e}\leq K\e^{\frac12}+\eta_\e^{\frac12}\leq K ,
    \end{equation}
    with the last inequality valid for $\e$ small. Since all the terms of $\mathcal G_\e$ are non-negative, \eqref{proof:modtheo:G_on_stripe} bounds each of them separately by $K\e^{1/2}+\eta_\e^{1/2}$; this is how it will be used.

    Now we define the parts of $P_\rho$ \say{within} and \say{outside} $S_\e$:
    \[A_\e=\Big\{x\in P_\rho \,:\, \operatorname{dist}(x,\partial P_\rho)>
        \frac\delta2+\frac{i_\e\delta}{2m_\e}\Big\}, \qquad B_\e=\Big\{x\in P_\rho \,:\,
        \operatorname{dist}(x,\partial P_\rho)<\frac\delta2+\frac{(i_\e-1)\delta}{2m_\e}\Big\},\]
    and the set
    \[A_\e^*=\Big\{x\in P_\rho \,:\, \operatorname{dist}(x,\partial P_\rho)>
        \frac\delta2+{\frac{i_\e\delta}{2m_\e}-\frac{\delta}{4m_\e}}\Big\}.\]
    Note that $A_\e\supset(P_\rho)_\delta$ and $B_\e\supset P_\rho\setminus(P_\rho)_{\delta/2}$.

    With this notation, we define our cut-off function $\varphi_\e$ as
    \begin{equation}
        \varphi_\e(x)=\int_{A_\e^*}\theta_{\frac{\delta}{4m_\e}}(x-y)dy
    \end{equation}
    where $\theta_{\frac{\delta}{4m_\e}}$ is the mollifier defined in \eqref{def:convkernel}. Since $\operatorname{dist}(\cdot,\partial P_\rho)$ is $1$-Lipschitz, $\varphi_\e\in C^\infty(\R^d)$ and, by \eqref{proof:modtheo:m_eps}, setting
    \[
    \vartheta_\e:=\e^{\frac12}+\eta_\e^{\frac12},
    \]
    for $\e$ small, so that $\vartheta_\e\le1$ since $\vartheta_\e\to 0$ as $\e\to 0$, we have 
    \begin{equation}\label{proof:modtheo:phi-derivatives}
        \norma{\Der j\varphi_\e}{\elle\infty}\leq C_\theta\Big(\frac{4m_\e}{\delta}\Big)^{j}\leq C_\theta\Big(\frac{8}{\delta\e}\Big)^{j}\vartheta_\e^{\,j}\leq C_\theta\Big(\frac{8}{\delta\e}\Big)^{j}\qquad(1\le j\le k+1),
    \end{equation}
    where $C_\theta$ also bounds $\norma{\Der j\theta}{\elle1}$ for $j\le k+1$. The factor $\vartheta_\e^{\,j}$, which tends to zero, is what makes the terms involving the derivatives of $\varphi_\e$ of order $j\ge1$ negligible in the estimates below; note that \eqref{proof:modtheo:G_on_stripe} may be rewritten as $\mathcal G_\e(S_\e)\le K\vartheta_\e$.
    Note that
    \begin{equation}\label{proof:modtheo:phi01}
        0\leq \varphi_\e\leq 1,\qquad\varphi_\e=0\quad\text{in }B_\e,\qquad\text{and }\quad\varphi_\e=1\quad\text{in }A_\e.
    \end{equation}
    In particular, 
    \begin{equation}\label{proof:modtheo:what is v where}
        v_\e(x)= \tilde u_\e(x)\hbox{ if }x\in B_\e\quad  \hbox{ and }\quad v_\e(x)=u_\e (x)\hbox{ if } x\in A_\e.
    \end{equation}    

    \smallskip
   {\em Step $2$.} {\em  Rearrangement of the terms appearing in $[v_\e]^2_{H^{k+s}}$.}

\smallskip
    Note that, by the generalised Leibniz rule applied to $v_\e=\varphi_\e u_\e+(1-\varphi_\e)\tilde u_\e$, with $a_{\ell,k}$ as the corresponding combinatorial coefficients (the tensor product being symmetrised),
    \[
    \begin{split}
            \nabla^{(k)}v_\e&= \varphi_\e \nabla^{(k)}u_\e + (1-\varphi_\e)\nabla^{(k)}\tilde u_\e+\sum_{\ell=0}^{k-1}a_{\ell,k}\Der{k-\ell}\varphi_\e\otimes \Der{\ell}(u_\e-\tilde u_\e)
    \end{split}
    \]
    which implies that
    \[
    \begin{split}
        \Der{k}v_\e(x)-\Der{k}v_\e(y)
        =&\ 
        \varphi_\e(x) \nabla^{(k)}u_\e(x)-
        \varphi_\e(y) \nabla^{(k)}u_\e(y)\\
        &+ 
        (1-\varphi_\e(x))\nabla^{(k)}\tilde u_\e(x)-
        (1-\varphi_\e(y))\nabla^{(k)}\tilde u_\e(y)\\
        &+
        \sum_{\ell=0}^{k-1}a_{\ell,k}\Der{k-\ell}\varphi_\e(x)\otimes \Der{\ell}(u_\e(x)-\tilde u_\e(x))\\
        &-
        \sum_{\ell=0}^{k-1}a_{\ell,k}\Der{k-\ell}\varphi_\e(y)\otimes \Der{\ell}(u_\e(y)-\tilde u_\e(y)).
    \end{split}
    \]
    This leads to
    \[
    \begin{split}
        \Der{k}v_\e(x)-\Der{k}v_\e(y)
        &=
        \varphi_\e(x) \big(\nabla^{(k)}u_\e(x)-\nabla^{(k)}u_\e(y)\big)\\
        &\quad+
        (1-\varphi_\e(x))\big(\nabla^{(k)}\tilde u_\e(x)-\nabla^{(k)}\tilde u_\e(y)\big)
        \\
        &\quad+
        (\varphi_\e(x)-\varphi_\e(y)) \big(\nabla^{(k)}u_\e(y)-\nabla^{(k)}\tilde u_\e(y)\big)
        \\
        &\quad+ 
        \sum_{\ell=0}^{k-1}a_{\ell,k}\Der{k-\ell}\varphi_\e(x)\otimes \Der{\ell}(u_\e(x)-\tilde u_\e(x))\\
        &\quad-
        \sum_{\ell=0}^{k-1}a_{\ell,k}\Der{k-\ell}\varphi_\e(y)\otimes \Der{\ell}(u_\e(y)-\tilde u_\e(y)).
    \end{split}
    \]
    Using Young's inequality and the convexity of the norm squared, we obtain that, for $\lambda>0$, which can be taken arbitrarily small, and some constant $c_k>0$, we have
    \begin{equation}\label{proof:modtheo:diffder}
    \begin{split}
        \big|\Der{k}v_\e(x)-\Der{k}v_\e(y)\big|^2
        &\leq (1+\lambda)
        \varphi_\e(x) \abs{\nabla^{(k)}u_\e(x)-\nabla^{(k)}u_\e(y)}^2\\
        &\quad+(1+\lambda)
        [1-\varphi_\e(x)]\abs{\nabla^{(k)}\tilde u_\e(x)-\nabla^{(k)}\tilde u_\e(y)}^2\\
    &\quad+c_k\Big(1+\frac1\lambda\Big)
        \labs{\varphi_\e(x)-\varphi_\e(y)}^2\abs{\nabla^{(k)}u_\e(y)-\nabla^{(k)}\tilde u_\e(y)}^2
        \\
    &\quad+c_k\Big(1+\frac1\lambda\Big)
        \sum_{\ell=0}^{k-1}
        \big|\Der{k-\ell}\varphi_\e(x)\otimes \Der{\ell}(u_\e(x)-\tilde u_\e(x))
        \\& \hskip 3.5cm-\Der{k-\ell}\varphi_\e(y)\otimes \Der{\ell}(u_\e(y)-\tilde u_\e(y))\big|^2.
    \end{split}
    \end{equation}

\smallskip
{\em Step $3$.} {\em Estimate of the Gagliardo seminorm of $v_\e$}.

\smallskip
\noindent We apply \eqref{Split:Gagliardo:union} twice to decompose the Gagliardo seminorm of $v_\e$ in the following way:
    \begin{equation}
    \begin{split}
    \semin{v_\e}{k+s}^2(P_\rho)=&\,
    \semin{v_\e}{k+s}^2(A_\e\cup B_\e)+
    \semin{v_\e}{k+s}^2(S_\e)+
    2\semin{v_\e}{k+s}^2(S_\e,A_\e\cup B_\e)\\
    =&\,
    \semin{v_\e}{k+s}^2(A_\e)+
    \semin{v_\e}{k+s}^2(S_\e)+
    \semin{v_\e}{k+s}^2(B_\e)\\
    &\quad
    +2\semin{v_\e}{k+s}^2(S_\e,A_\e\cup B_\e)
    +2\semin{v_\e}{k+s}^2(A_\e,B_\e).
    \end{split}
    \end{equation}
    Thus, by \eqref{proof:modtheo:what is v where}, we get
    \begin{equation}\label{proof:modtheo:seminorm-V}
    \begin{split}
    \semin{v_\e}{k+s}^2(P_\rho)=&\,
    \semin{u_\e}{k+s}^2(A_\e)+
    \semin{v_\e}{k+s}^2(S_\e)+
    \semin{\tilde u_\e}{k+s}^2(B_\e)\\
    &\quad +2
    \semin{v_\e}{k+s}^2(S_\e,A_\e\cup B_\e)+2\semin{v_\e}{k+s}^2(A_\e,B_\e).
    \end{split}
    \end{equation}

\noindent Observe that, by  \eqref{proof:modtheo:phi01} and \eqref{proof:modtheo:diffder} (applied with $y\in A$ and $x\in B$, which is legitimate since $[\cdot]^2_{k+s}(A,B)=[\cdot]^2_{k+s}(B,A)$), for every pair of open sets $A,B\subset P_\rho$,
    \begin{equation}\label{proof:modtheo:splitenergy}
        \begin{split}
            \semin{v_\e}{k+s}^2(A,B)
        &\leq (1+\lambda) \semin{u_\e}{k+s}^2(A,B\cap (A_\e\cup S_\e))\\
        &+(1+\lambda)\semin{\tilde u_\e}{k+s}^2(A,B\cap (B_\e\cup S_\e))\\
        &+c_k
        \Big(1+\frac1\lambda\Big)\int_A
        \bigg(\int_B
        \frac{\labs{\varphi_\e(x)-\varphi_\e(y)}^2}{\anor{x-y}^{d+2s}}dx\bigg)
        \abs{\nabla^{(k)}u_\e(y)-\nabla^{(k)}\tilde u_\e(y)}^2dy
        \\
        &+c_k\Big(1+\frac1\lambda\Big)
        \sum_{\ell=0}^{k-1} R_{\ell,k}(A,B),
        \end{split}
    \end{equation}
    with
    \[\begin{split}
    &R_{\ell,k}(A,B)=\\
        &\int_A\int_B
        \frac{
        \big|\Der{k-\ell}\varphi_\e(x)\otimes \Der{\ell}(u_\e(x)-\tilde u_\e(x))
        -\Der{k-\ell}\varphi_\e(y)\otimes \Der{\ell}(u_\e(y)-\tilde u_\e(y))\big|^2}{\anor{x-y}^{d+2s}}dxdy.
    \end{split}
    \]
    We will show that every term in \eqref{proof:modtheo:seminorm-V} can be bounded from above (after a suitable rescaling) by a contribution from $u_\e$ plus a small error. These estimates are carried out in several steps.

   1) By \eqref{proof:modtheo:splitenergy}, we estimate the contribution $\semin{v_\e}{k+s}^2(S_\e)$ as follows:
    \begin{equation}\label{proof:modtheo:v energy in S}
        \begin{split}
            \semin{v_\e}{k+s}^2(S_\e)
        &\leq (1+\lambda) \semin{u_\e}{k+s}^2(S_\e)+(1+\lambda)\semin{\tilde u_\e}{k+s}^2(S_\e)\\
        &\quad +c_k
        \Big(1+\frac1\lambda\Big)\int_{S_\e}
        \bigg(\int_{S_\e}
        \frac{\labs{\varphi_\e(x)-\varphi_\e(y)}^2}{\anor{x-y}^{d+2s}}dx\bigg)
        \abs{\nabla^{(k)}u_\e(y)-\nabla^{(k)}\tilde u_\e(y)}^2dy
        \\
        &\quad +c_k\Big(1+\frac1\lambda\Big)
        \sum_{\ell=0}^{k-1} R_{\ell,k}({S_\e},{S_\e}).
        \end{split}
    \end{equation}

 2)
    Now, since
    $\semin{\tilde u_\e}{k+s}^2(S_\e,S_\e\cup B_\e)+
            \semin{\tilde u_\e}{k+s}^2(B_\e)\leq 
        \semin{\tilde u_\e}{k+s}^2(S_\e\cup B_\e)$,
    we estimate $\semin{\tilde u_\e}{k+s}^2(S_\e\cup B_\e)$. By \eqref{Split:Gagliardo:union}, we have
    \[
    \begin{split}
    \semin{\tilde u_\e}{k+s}^2(S_\e\cup B_\e)&=
    \semin{\tilde u_\e}{k+s}^2((S_\e\cup B_\e)\cap P_{2\e})+
    2\semin{\tilde u_\e}{k+s}^2((S_\e\cup B_\e)\cap P_{2\e},(S_\e\cup B_\e)\setminus P_{2\e})\\&\quad+
    \semin{\tilde u_\e}{k+s}^2((S_\e\cup B_\e)\setminus P_{2\e}).
    \end{split}
    \]
    Note that 
    \(\semin{\tilde u_\e}{k+s}^2((S_\e\cup B_\e)\setminus P_{2\e})=0\) by \eqref{Convolution:zerograd}, so we only need to estimate
    \[
    \begin{split}
    \semin{\tilde u_\e}{k+s}^2(S_\e\cup B_\e)&=
    \semin{\tilde u_\e}{k+s}^2((S_\e\cup B_\e)\cap P_{2\e})+
    2\semin{\tilde u_\e}{k+s}^2((S_\e\cup B_\e)\cap P_{2\e},(S_\e\cup B_\e)\setminus P_{2\e})\\&\leq
    2\semin{\tilde u_\e}{k+s}^2(S_\e\cup B_\e)\cap P_{2\e},P_\rho).
    \end{split}
    \]
    To this end, observe that the function
    \[
    g(x)=|\Der k \tilde u_\e(x)-\Der k \tilde u_\e(y)|^2
    \]
    satisfies the assumptions of Lemma~\ref{Lemma:ab} with $a= \frac{C_\theta}{\e^{k+1}}$ and $b=\frac{2C_\theta}{\e^{k}}$, leading to
    \[
    \int_{P_\rho}\frac{\labs{\Der k \tilde u_\e(x)-\Der k \tilde u_\e(y)}^2}{\anor{x-y}^{d+2s}}dx\leq 4\e^{-2s}\frac{C_\theta^2\Mts}{\e^{2k}}=4C_\theta^2\Mts\e^{-2s-2k}.
    \]
    Hence,
    \[
    \begin{split}
    \semin{\tilde u_\e}{k+s}^2(S_\e\cup B_\e)&\leq 2\int_{(S_\e\cup B_\e)\cap P_{2\e}}\int_{P_\rho}\frac{\labs{\Der k \tilde u_\e(x)-\Der k \tilde u_\e(y)}^2}{\anor{x-y}^{d+2s}}dx\,dy
    \\&
    \leq 8C_\theta^2\Mts\e^{-2s-2k}\mathcal{L}^d((S_\e\cup B_\e)\cap P_{2\e}).
    \end{split}
    \]
    Note that there exist two constants $C_{P_\rho}>0$ and $\delta_{P_\rho}\in(0,\min\{\rho/4,1\}]$, depending only on $P_\rho$, such that for every $0\le\delta_1<\delta_2\le\delta_{P_\rho}$ and every $\e\in(0,\delta_{P_\rho})$, we have
    \begin{equation}\label{proof:modtheo:Stripes difference}
    \mathcal{L}^d\big(({(P_\rho)}_{\delta_1}\setminus{(P_\rho)}_{\delta_2})\cap P_{2\e}\big)\leq C_{P_\rho}\e(\delta_2-\delta_1),
    \end{equation}
    where $(P_\rho)_0:=P_\rho$: indeed, since $\delta_2\le\rho/4$ and $\e<\rho/4$, the set on the left-hand side is contained in the ``collar'' $\{x+t\nu: x\in P,\ \operatorname{dist}(x,\partial P)\in(\delta_1,\delta_2],\ \labs t<\e\}$, whose measure is bounded by $2\e$ times the $\H$-measure of a collar of width $\delta_2-\delta_1$ around the relative boundary of the polyhedron $P$, and the latter is bounded by $C\mathcal H^{d-2}(\partial P)(\delta_2-\delta_1)$ for $\delta_2$ small, with $C$ depending on the geometry of $P$. Since $S_\e\cup B_\e\subset P_\rho\setminus(P_\rho)_{\delta}$, \eqref{proof:modtheo:Stripes difference} with $\delta_1=0$, $\delta_2=\delta$ gives
    \[\mathcal{L}^d((S_\e\cup B_\e)\cap P_{2\e})
    \leq C_{P_\rho}\e\delta .
    \]
    In conclusion, we have
    \begin{equation}\label{proof:modtheo:energy u tilde small}
        \begin{split}
            \semin{\tilde u_\e}{k+s}^2(S_\e,S_\e\cup B_\e)+
            \semin{\tilde u_\e}{k+s}^2(B_\e)&\leq
        \semin{\tilde u_\e}{k+s}^2(S_\e\cup B_\e)\\
            &\leq 8C_\theta^2\Mts C_{P_\rho}\e^{-2s-2k+1}\delta.
        \end{split}
    \end{equation}

3) Now we estimate 
    \[
    \int_{S_\e}
    \bigg(\int_{P_\rho}
    \frac{\labs{\varphi_\e(x)-\varphi_\e(y)}^2}{\anor{x-y}^{d+2s}}dx\bigg)
    \abs{\nabla^{(k)}u_\e(y)-\nabla^{(k)}\tilde u_\e(y)}^2dy.
    \]  
    Note that, by \eqref{proof:modtheo:phi-derivatives} with $j=1$ and $0\le\varphi_\e\le1$, the function $
        g(x)=\labs{ \varphi_\e(x)- \varphi_\e(y)}^2$
    satisfies the assumptions of Lemma~\ref{Lemma:ab} with
    $a=\frac{8C_\theta}{\delta\e}$ and $b=1\leq \frac{8C_\theta}{\delta}$.
    Thus, we have
    \begin{equation}
        \begin{split}
            \int_{S_\e}
            \bigg(
            & \int_{P_\rho}
            \frac{\labs{\varphi_\e(x)-\varphi_\e(y)}^2}{\anor{x-y}^{d+2s}}dx\bigg)
            \abs{\nabla^{(k)}u_\e(y)-\nabla^{(k)}\tilde u_\e(y)}^2dy\\
            &
            \leq\int_{S_\e}
            \frac{2^6 C_\theta^2\Mts}{\delta^2}\e^{-2s}
            \abs{\nabla^{(k)}u_\e(y)-\nabla^{(k)}\tilde u_\e(y)}^2dy\\
            &
            \leq
            \frac{2^7 C_\theta^2\Mts}{\delta^2} \e^{-2s}\bigg(
            \int_{S_\e}\abs{\nabla^{(k)}u_\e(y)}^2dy
            +
            \int_{S_\e}\abs{\nabla^{(k)}\tilde u_\e(y)}^2dy
            \bigg),
        \end{split}
    \end{equation}
    which, using \eqref{proof:modtheo:G_on_stripe}, \eqref{Convolution:zerograd} and \eqref{Convolution:uniform}, leads to
    \begin{equation}
        \begin{split}
        \int_{S_\e}
            \bigg(
            & \int_{P_\rho}
            \frac{\labs{\varphi_\e(x)-\varphi_\e(y)}^2}{\anor{x-y}^{d+2s}}dx\bigg)
            \abs{\nabla^{(k)}u_\e(y)-\nabla^{(k)}\tilde u_\e(y)}^2dy\\
            &\leq
            \frac{2^7 C_\theta^2\Mts}{\delta^2}\e^{-2s}\bigg(
            \e^{-2k+1}\Big(K\e^\frac12+\eta_\e^\frac12\Big)
            +
            \mathcal{L}^d(S_\e\cap P_{2\e}) \frac{C_\theta^2}{\e^{2k}}
            \bigg).
        \end{split}
    \end{equation}
    Using the fact that, by \eqref{proof:modtheo:Stripes difference} and \eqref{proof:modtheo:m_eps},
    \begin{equation}\label{proof:modtheo:Se cap Pe}
    \mathcal{L}^d(S_\e\cap P_{2\e})\leq C_{P_\rho}\e\,\frac{\delta}{2m_\e}\leq C_{P_\rho}\delta\e^\frac32,
    \end{equation}
    we conclude that
    \begin{equation}\label{proof:modtheo:k grad with y}
        \begin{split}
        \int_{S_\e}
            \bigg(
            & \int_{P_\rho}
            \frac{\labs{\varphi_\e(x)-\varphi_\e(y)}^2}{\anor{x-y}^{d+2s}}dx\bigg)
            \abs{\nabla^{(k)}u_\e(y)-\nabla^{(k)}\tilde u_\e(y)}^2dy\\
            &\leq
            \frac{2^7 C_\theta^2\Mts}{\delta^2}\e^{-(2k+2s-1)}\Big(\Big(K\e^\frac12+\eta_\e^\frac12\Big)
            +
             C_\theta^2C_{P_\rho}\delta\e^\frac12
            \Big).
        \end{split}
    \end{equation}

4)    We now estimate the term $R_{\ell,k}({S_\e},{S_\e})$ for every $\ell\in\{0\dots k-1\}$.

\smallskip
    \noindent We start by noting that we can bound the numerator from above in the following way:
    \begin{equation*}
        \begin{split}
            \big|\Der{k-\ell}\varphi_\e(x)&\otimes \big(\Der{\ell}u_\e(x)-\Der{\ell}\tilde u_\e(x)\big)-\Der{k-\ell}\varphi_\e(y)\otimes \big(\Der{\ell}u_\e(y)-\Der{\ell}\tilde u_\e(y)\big)\big|^2\\
            &=\big|\big(\Der{k-\ell}\varphi_\e(x)-\Der{k-\ell}\varphi_\e(y)\big)\otimes \big(\Der{\ell}u_\e(x)-\Der{\ell}\tilde u_\e(x)\big)\\
        &\quad+\Der{k-\ell}\varphi_\e(y)\otimes \big(\Der{\ell}u_\e(x)-\Der{\ell}\tilde u_\e(x)-\Der{\ell}u_\e(y)+\Der{\ell}\tilde u_\e(y)\big)\big|^2\\
        &\leq 2\big|\Der{k-\ell}\varphi_\e(x)-\Der{k-\ell}\varphi_\e(y)\big|^2\big|\Der{\ell}u_\e(x)-\Der{\ell}\tilde u_\e(x)\big|^2\\
        &\quad+2\big|\Der{k-\ell}\varphi_\e(y)\big|^2 \big|\Der{\ell}u_\e(x)-\Der{\ell}\tilde u_\e(x)-\Der{\ell}u_\e(y)+\Der{\ell}\tilde u_\e(y)\big|^2.
        \end{split}
    \end{equation*}
After integration, we get
\begin{equation}\label{proof:modtheo:restSS1}
\begin{split}
    &R_{\ell,k}({S_\e},{S_\e})\\
&\leq\int_{S_\e}\bigg(\int_{S_\e}\frac{\abs{\Der{k-\ell}\varphi_\e(x)-\Der{k-\ell}\varphi_\e(y)}^2}{\anor{x-y}^{d+2s}}dy\bigg)\abs{\Der{\ell}u_\e(x)-\Der{\ell}\tilde u_\e(x)}^2dx\\
    &\quad+\int_{S_\e}\int_{S_\e}
        \frac{
            \abs{\Der{\ell}u_\e(x)-\Der{\ell}\tilde u_\e(x)-\Der{\ell}u_\e(y)+\Der{\ell}\tilde u_\e(y)}^2
        }{\anor{x-y}^{d+2s}}\,dx\,\big|\Der{k-\ell}\varphi_\e(y)\big|^2dy.
\end{split}
\end{equation}

    To treat the first term on the right-hand side of \eqref{proof:modtheo:restSS1}, we point out that for every $\ell\in\{0,\dots, k-1\}$, by \eqref{proof:modtheo:phi-derivatives} with $j=k-\ell$ and $j=k-\ell+1$, the function
        $g(x)=|\Der {k-\ell} \varphi_\e(x)-\Der {k-\ell} \varphi_\e(y)|^2$
    satisfies the assumptions of Lemma~\ref{Lemma:ab} with
    \begin{equation}\label{proof:modtheo:AB k-l}
    \begin{gathered}
        a=C_{\theta}\Big(\frac{8}{\delta\e}\Big)^{k-\ell+1}\vartheta_\e^{\,k-\ell+1},\qquad
        b=2C_{\theta}\Big(\frac{8}{\delta\e}\Big)^{k-\ell}\vartheta_\e^{\,k-\ell},\\
        \big((\e a)\vee b\big)^2\le 4C_\theta^2\Big(\frac8\delta\Big)^{2(k-\ell+1)}\e^{-2(k-\ell)}\vartheta_\e^{\,2(k-\ell)} ,
    \end{gathered}
    \end{equation}
    where we used $\delta\le1$ and $\vartheta_\e\le1$. Hence, Lemma~\ref{Lemma:ab} implies that for every $y\in\R^d$,
    \begin{equation}\label{proof:modtheo:restSS1.1}
        \int_{P_\rho} \frac{\abs{\Der {k-\ell} \varphi_\e(x)-\Der {k-\ell} \varphi_\e(y)}^2}{\anor{x-y}^{d+2s}}dx\leq 4C_\theta^2\Mts\Big(\frac8\delta\Big)^{2(k-\ell+1)}\vartheta_\e^{\,2(k-\ell)}\e^{-2(k-\ell)-2s}.
    \end{equation}
    On the other hand, by \eqref{proof:modtheo:defG} and \eqref{proof:modtheo:G_on_stripe}, we have
    \begin{equation}\label{proof:modtheo:restSS1.2}
        \int_{S_\e}\big|\Der \ell u_\e(x)-\Der \ell \tilde u_\e(x)\big|^2dx\leq K\vartheta_\e\,\e^{1-2\ell}.
    \end{equation}
    Combining \eqref{proof:modtheo:restSS1.1} and \eqref{proof:modtheo:restSS1.2}, we get
    \begin{equation}\label{proof:modtheo:restSS1.3}
        \begin{split}
            &\int_{S_\e}\left(\int_{S_\e}\frac{\labs{\Der{k-\ell}\varphi_\e(x)-\Der{k-\ell}\varphi_\e(y)}^2}{\anor{x-y}^{d+2s}}dy\right)\abs{\Der{\ell}u_\e(x)-\Der{\ell}\tilde u_\e(x)}^2dx\\
            &\leq 4C_\theta^2\Mts K\Big(\frac8\delta\Big)^{2(k-\ell+1)}\vartheta_\e^{\,2(k-\ell)+1}\e^{-(2k+2s-1)},
        \end{split}
    \end{equation}
    the exponent being $-2(k-\ell)-2s+1-2\ell=-(2k+2s-1)$.
    Now we focus on the second term on the right-hand side of \eqref{proof:modtheo:restSS1}. We split the inner integration domain $S_\e$ into $S_\e\setminus B_\e(y)$ and $S_\e\cap B_\e(y)$, and we enlarge the former to $D_\delta\setminus B_\e(y)$ (recall that $S_\e\subset D_\delta$). By \eqref{proof:modtheo:phi-derivatives} with $j=k-\ell$, Young's inequality in the first term, and the change of variables $x=y+z$ in the second term, we get
    \begin{equation}\label{proof:modtheo:restSS2.1}
\begin{aligned}&\int_{S_\e}\bigg(\int_{S_\e}
        \frac{
            \labs{\Der{\ell}u_\e(x)-\Der{\ell}\tilde u_\e(x)-\Der{\ell}u_\e(y)+\Der{\ell}\tilde u_\e(y)}^2
        }{\anor{x-y}^{d+2s}}\,dx\bigg)
        |\Der{k-\ell}\varphi_\e(y)|^2dy\\
        &\leq 
        2C_{\theta}^2 \Big(\frac{8}{\delta\e}\Big)^{2(k-\ell)}\vartheta_\e^{\,2(k-\ell)}\int_{S_\e}\Big(\int_{D_\delta\setminus B_\e(y)}
        \frac{
            \labs{\Der{\ell}u_\e(x)-\Der{\ell}\tilde u_\e(x)}^2
        }{\anor{x-y}^{d+2s}}\,dx\Big)dy\\
        &\qquad+ 
        2C_{\theta}^2 \Big(\frac{8}{\delta\e}\Big)^{2(k-\ell)}\vartheta_\e^{\,2(k-\ell)}\int_{S_\e}\Big(\int_{\R^d\setminus B_\e(y)}
        \frac{1            
        }{\anor{x-y}^{d+2s}}\,dx\Big)\abs{\Der{\ell}u_\e(y)-\Der{\ell}\tilde u_\e(y)}^2dy\\
       & \qquad
            +C_{\theta}^2 \Big(\frac{8}{\delta\e}\Big)^{2(k-\ell)}\vartheta_\e^{\,2(k-\ell)}\times\\
        &\hskip1cm\times\int_{B_\e(0)}\frac{1
        }{\anor{z}^{d+2s}}
\bigg(\int_{S_\e}\abs{\Der{\ell}u_\e(y+z)-\Der{\ell}\tilde u_\e(y+z)-\Der{\ell}u_\e(y)+\Der{\ell}\tilde u_\e(y)}^2\,dy\bigg)dz
        \\&=: I_\e+I\!I_\e+I\!I\!I_\e .
        \end{aligned}
    \end{equation}
    Using (the integral version of) the mean-value theorem for the function
    \[f(y)=\Der{\ell}u_\e(y)-\Der{\ell}\tilde u_\e(y),\]
    the fact that $\abs{z}\leq \e$ and $\e\leq\frac\delta4$ (so that $y+tz\in D_\delta=(P_\rho)_{\frac\delta4}$ for $y\in S_\e$ and $t\in[0,1]$), we have
    \[\begin{split}
&\int_{S_\e}\abs{\Der{\ell}u_\e(y+z)-\Der{\ell}\tilde u_\e(y+z)-\Der{\ell}u_\e(y)+\Der{\ell}\tilde u_\e(y)}^2\,dy\\
    &\hskip3cm\leq\abs z^2\int_{D_\delta}\abs{\Der{\ell +1}u_\e(y)-\Der{\ell +1}\tilde u_\e(y)}^2\,dy.
    \end{split}\]
    Indeed, $f(y+z)-f(y)=\int_0^1\nabla f(y+tz)[z]\,dt$ gives $\abs{f(y+z)-f(y)}^2\le\abs z^2\int_0^1\abs{\nabla f(y+tz)}^2dt$, and one integrates in $y$ and applies Fubini's theorem. This implies
    \begin{equation}
    \begin{aligned}
    &\int_{B_\e(0)}\frac{1
            }{\anor{z}^{d+2s}}\Big(\int_{S_\e}
            \big|\Der{\ell}u_\e(y+z)-\Der{\ell}\tilde u_\e(y+z)-\Der{\ell}u_\e(y)+\Der{\ell}\tilde u_\e(y)\big|^2\,dy\Big)dz
            \\&
            \leq\e^{2-2s}\bigg(\int_{B_1(0)}\frac{\abs{w}^2}{\anor{w}^{d+2s}}\,dw\bigg)
            \bigg(\int_{D_\delta}\abs{\Der{\ell +1}u_\e(y)-\Der{\ell +1}\tilde u_\e(y)}^2\,dy\bigg)
            \\&
            \leq 2\e^{2-2s}\Mts\bigg(\int_{D_\delta}\abs{\Der{\ell +1}u_\e(y)}^2\,dy+
            \int_{D_\delta}\abs{\Der{\ell +1}\tilde u_\e(y)}^2\,dy\bigg)
\\
            &\leq 2\e^{2-2s}\Mts
            \Big(C_{\rm int}M\e^{-2\ell-1}+
            \mathcal L^d(P_\rho\cap P_{2\e})  \frac{C_\theta^2}{\e^{2\ell+2}}\Big)
            \;\le\;2\Mts\big(C_{\rm int}M+C'_{P_\rho}C_\theta^2\big)\,\e^{1-2\ell-2s},
        \end{aligned}
       \end{equation}
    where in the last two steps, we have used \eqref{proof:modtheo:interp-D} (with $\ell+1\le k$), \eqref{Convolution:uniform}, \eqref{Convolution:zerograd}, and $\mathcal L^d(P_\rho\cap P_{2\e})\le2\e\H(P)=:C'_{P_\rho}\e$. In the first inequality, we substituted $z=\e w$, which produces the factor $\e^{d}\cdot\e^{-(d+2s)}\cdot\e^{2}=\e^{2-2s}$, the last $\e^2$ coming from the displacement factor $|z|^2$; and we used $\int_{B_1(0)}\abs w^2\anor w^{-(d+2s)}dw\le\Mts$, which holds because $|w|^2=1\wedge|w|^2$ on $B_1(0)$. This allows us to estimate $I\!I\!I_\e$ in \eqref{proof:modtheo:restSS2.1} as follows:
    \begin{equation}\label{proof:modtheo:restSS2.2}
            I\!I\!I_\e\leq 2C_{\theta}^2 \Mts \Big(\frac8\delta\Big)^{2(k-\ell)}\big(C_{\rm int}M+
            C'_{P_\rho}C_\theta^2\big)\,\vartheta_\e^{\,2(k-\ell)}\,\e^{-(2k+2s-1)},
    \end{equation}
    the exponent being $-2(k-\ell)+(1-2\ell-2s)=-(2k+2s-1)$. Note that the factor $\vartheta_\e^{\,2(k-\ell)}$ is kept: the effective power of $I\!I\!I_\e$ is $\e^{-(2k+2s-1)}$, and it is only after multiplication by the global prefactor $\e^{2(k+s)-1}$ that the relevant quantity appears, namely
    \[
    \e^{2(k+s)-1}I\!I\!I_\e\ \leq\ C(k,\delta,\rho,\theta,M)\,\vartheta_\e^{\,2(k-\ell)},
    \]
    which tends to $0$ as $\e\to0$ because $\ell\le k-1$, so that $k-\ell\ge1$, and because $\vartheta_\e\to0^+$.

    As for the $I_\e$ and $I\!I_\e$ in \eqref{proof:modtheo:restSS2.1}, we proceed as follows. By \eqref{proof:modtheo:defG} and \eqref{proof:modtheo:G_on_stripe} (the fifth group of terms of $\mathcal G_\e$, in which the inner integration variable ranges in $D_\delta\setminus B_\e(y)$), we have
    \begin{equation}\label{proof:modtheo:restSS2.3}
        \begin{aligned}
        I_\e&=2C_{\theta}^2 \Big(\frac{8}{\delta\e}\Big)^{2(k-\ell)}\vartheta_\e^{\,2(k-\ell)}\int_{S_\e}\bigg(\int_{D_\delta\setminus B_\e(y)}
        \frac{
            \labs{\Der{\ell}u_\e(x)-\Der{\ell}\tilde u_\e(x)}^2
        }{\anor{x-y}^{d+2s}}\,dx\bigg)dy\\
        &\leq 2C_{\theta}^2 \Big(\frac{8}{\delta\e}\Big)^{2(k-\ell)}\vartheta_\e^{\,2(k-\ell)} K\vartheta_\e\,\e^{1-2\ell-2s}
        = 
        2C_{\theta}^2 K\Big(\frac{8}{\delta}\Big)^{2(k-\ell)}\vartheta_\e^{\,2(k-\ell)+1}\e^{-(2k+2s-1)},
        \end{aligned}
    \end{equation}
    and, by the change of variables $x-y=\e w$ and \eqref{proof:modtheo:restSS1.2},
    \begin{equation}\label{proof:modtheo:restSS2.4}
        \begin{aligned}
            I\!I_\e&=
                 2C_{\theta}^2 \Big(\frac{8}{\delta\e}\Big)^{2(k-\ell)}\vartheta_\e^{\,2(k-\ell)}\int_{S_\e}\bigg(\int_{\R^d\setminus B_\e(y)}
        \frac{1            
        }{\anor{x-y}^{d+2s}}\,dx\bigg)\abs{\Der{\ell}u_\e(y)-\Der{\ell}\tilde u_\e(y)}^2dy
            \\
        &\leq
        2C_{\theta}^2 \Big(\frac{8}{\delta\e}\Big)^{2(k-\ell)}\vartheta_\e^{\,2(k-\ell)}
        \e^{-2s}\Mts\int_{S_\e}\abs{\Der{\ell}u_\e(y)-\Der{\ell}\tilde u_\e(y)}^2dy\\
        &\leq
        2C_{\theta}^2 \Big(\frac{8}{\delta\e}\Big)^{2(k-\ell)}\vartheta_\e^{\,2(k-\ell)}
        \e^{-2s}\Mts K\vartheta_\e\,\e^{1-2\ell}\ =\ 
        2C_{\theta}^2 \Mts K\Big(\frac{8}{\delta}\Big)^{2(k-\ell)}
        \vartheta_\e^{\,2(k-\ell)+1}\e^{-(2k+2s-1)} .
        \end{aligned}
    \end{equation}
    Putting together \eqref{proof:modtheo:restSS1}, \eqref{proof:modtheo:restSS1.3}, \eqref{proof:modtheo:restSS2.2}, \eqref{proof:modtheo:restSS2.3} and \eqref{proof:modtheo:restSS2.4}, and recalling that $\vartheta_\e\to0$, we get
    \begin{equation}\label{proof:modtheo:restSS is small}\lim_{\e\to 0^+}
        \e^{2(k+s)-1}R_{\ell,k}(S_\e,S_\e)= 0\qquad\text{for every }\ell\in\{0,\dots,k-1\}.
    \end{equation}

    Hence, by \eqref{proof:modtheo:v energy in S}, \eqref{proof:modtheo:energy u tilde small}, \eqref{proof:modtheo:k grad with y} and \eqref{proof:modtheo:restSS is small}, we have
    \begin{equation}\label{proof:modtheo:bigblock1}
        \begin{split}
            \e^{2(k+s)-1}\semin{v_\e}{k+s}^2(S_\e)&\leq (1+\lambda) \e^{2(k+s)-1}\semin{u_\e}{k+s}^2(S_\e)\\
        &\quad+(1+\lambda)8C_\theta^2\Mts C_{P_\rho}\delta+\sigma_\e^{(1)},
        \end{split}
    \end{equation}
    where $\sigma_\e^{(1)}$ tends to $0$ as $\e\to0$ (for fixed $\delta$ and $\lambda$). 

\smallskip
5) Now, we consider the term $\semin{v_\e}{k+s}^2(S_\e,A_\e\cup B_\e)$ in \eqref{proof:modtheo:seminorm-V}. 

As before, we apply \eqref{proof:modtheo:splitenergy} to get (recall \eqref{proof:modtheo:what is v where})
    \begin{equation}\label{proof:modtheo:seminorm v : S AuB}
        \begin{split}
            \semin{&v_\e}{k+s}^2(S_\e,A_\e\cup B_\e)
        \leq (1+\lambda) \semin{u_\e}{k+s}^2(S_\e,A_\e)+(1+\lambda)\semin{\tilde u_\e}{k+s}^2(S_\e,B_\e)\\
        &\quad+c_k
        \Big(1+\frac1\lambda\Big)\int_{S_\e}
        \bigg(\int_{A_\e\cup B_\e}
        \frac{\abs{\varphi_\e(x)-\varphi_\e(y)}^2}{\anor{x-y}^{d+2s}}dx\bigg)
        \abs{\nabla^{(k)}u_\e(y)-\nabla^{(k)}\tilde u_\e(y)}^2dy
        \\
        &\quad+c_k\Big(1+\frac1\lambda\Big)
        \sum_{\ell=0}^{k-1} R_{\ell,k}(S_\e,A_\e\cup B_\e).
        \end{split}
    \end{equation}
    By \eqref{proof:modtheo:defG} and \eqref{proof:modtheo:G_on_stripe} (first group of terms of $\mathcal G_\e$), we have
    \begin{equation}\label{proof:modtheo:cross-u-small}
        \e^{2(k+s)-1}\semin{u_\e}{k+s}^2(S_\e,A_\e)\leq\e^{2(k+s)-1}\semin{u_\e}{k+s}^2(S_\e,P_\rho)\leq K\vartheta_\e .
    \end{equation}
    The second and third term of \eqref{proof:modtheo:seminorm v : S AuB} can be estimated by applying \eqref{proof:modtheo:energy u tilde small} and \eqref{proof:modtheo:k grad with y}. 
    For the fourth term, note that $\varphi_\e$ is constant ($0$ or $1$) on each of the open sets $B_\e$ and $A_\e$, so that $\Der{j}\varphi_\e=0$ in $A_\e\cup B_\e$ for every $j\ge1$, and in particular $\Der{k-\ell}\varphi_\e=0$ there for every $\ell\in\{0,\dots, k-1\}$. This implies that
    \begin{equation}
    \begin{aligned}
    &R_{\ell,k}(S_\e,A_\e\cup B_\e)=\int_{S_\e}\int_{A_\e\cup B_\e}
        \frac{\labs{\Der{k-\ell}\varphi_\e(y)}^2\labs{\Der{\ell}u_\e(y)-\Der{\ell}\tilde u_\e(y)}^2}{\anor{x-y}^{d+2s}}dxdy\\
        &=\int_{S_\e}\int_{A_\e\cup B_\e}
        \frac{\labs{\Der{k-\ell}\varphi_\e(y)-\Der{k-\ell}\varphi_\e(x)}^2
        \labs{\Der{\ell}u_\e(y)-\Der{\ell}\tilde u_\e(y)}^2}{\anor{x-y}^{d+2s}}dxdy\\
        &\leq\int_{S_\e}\int_{(A_\e\cup B_\e)\cap B_\e(y)}
        \frac{\labs{\Der{k-\ell}\varphi_\e(y)-\Der{k-\ell}\varphi_\e(x)}^2\labs{\Der{\ell}u_\e(y)-\Der{\ell}\tilde u_\e(y)}^2}{\anor{x-y}^{d+2s}}dxdy\\
        &\quad+\int_{S_\e}\int_{(A_\e\cup B_\e)\setminus B_\e(y)}
        \frac{\labs{\Der{k-\ell}\varphi_\e(y)}^2\labs{\Der{\ell}u_\e(y)-\Der{\ell}\tilde u_\e(y)}^2}{\anor{x-y}^{d+2s}}dxdy.
    \end{aligned}
    \end{equation}
    Now we apply \eqref{proof:modtheo:phi-derivatives} with $j=k-\ell+1$ in the first term (together with the mean value theorem, $\labs{\Der{k-\ell}\varphi_\e(y)-\Der{k-\ell}\varphi_\e(x)}\le\norma{\Der{k-\ell+1}\varphi_\e}{\elle\infty}\labs{x-y}$) and with $j=k-\ell$ in the second term to get
    \begin{equation}
    \begin{aligned}
   & R_{\ell,k}(S_\e,A_\e\cup B_\e)\\
        &\leq
        C_{\theta}^2 \Big(\frac{8}{\delta\e}\Big)^{2(k-\ell+1)}\vartheta_\e^{\,2(k-\ell+1)}
        \int_{S_\e}\int_{B_\e(y)}
        \frac{\labs{x-y}^2\labs{\Der{\ell}u_\e(y)-\Der{\ell}\tilde u_\e(y)}^2}{\anor{x-y}^{d+2s}}dxdy\\
        &\quad+C_{\theta}^2 \Big(\frac{8}{\delta\e}\Big)^{2(k-\ell)}\vartheta_\e^{\,2(k-\ell)}\int_{S_\e}\int_{\R^d\setminus B_\e(y)}
        \frac{\labs{\Der{\ell}u_\e(y)-\Der{\ell}\tilde u_\e(y)}^2}{\anor{x-y}^{d+2s}}dxdy.
    \end{aligned}
    \end{equation}
    This, after the change of variables $x=y+\e z$ in both inner integrals, which gives
    \[\int_{B_\e(y)}\frac{\labs{x-y}^2}{\anor{x-y}^{d+2s}}dx=\e^{2-2s}\int_{B_1(0)}\frac{\labs z^2}{\anor z^{d+2s}}dz\le\e^{2-2s}\Mts,\quad \int_{\R^d\setminus B_\e(y)}\frac{dx}{\anor{x-y}^{d+2s}}\le\e^{-2s}\Mts,\]
    and by \eqref{proof:modtheo:restSS1.2}, leads to
    \begin{equation}\label{proof:modtheo:rest S AuB small}
    \begin{aligned}
    R_{\ell,k}(S_\e,A_\e\cup B_\e)
        &\leq
        C_{\theta}^2 \Big(\frac{8}{\delta\e}\Big)^{2(k-\ell+1)}\vartheta_\e^{\,2(k-\ell+1)}\e^{2-2s}\Mts
        \int_{S_\e}\labs{\Der{\ell}u_\e(y)-\Der{\ell}\tilde u_\e(y)}^2dy\\
        &\quad+C_{\theta}^2 \Big(\frac{8}{\delta\e}\Big)^{2(k-\ell)}\vartheta_\e^{\,2(k-\ell)}\e^{-2s}\Mts\int_{S_\e}
        \labs{\Der{\ell}u_\e(y)-\Der{\ell}\tilde u_\e(y)}^2 dy\\
        &\leq 2C_{\theta}^2 \Mts K\Big(\frac{8}{\delta}\Big)^{2(k-\ell+1)}\vartheta_\e^{\,2(k-\ell)+1}\e^{-2(k-\ell)-2s}\e^{1-2\ell}\\
        &= 2C_{\theta}^2 \Mts K\Big(\frac{8}{\delta}\Big)^{2(k-\ell+1)}\vartheta_\e^{\,2(k-\ell)+1}\e^{-(2k+2s-1)},
    \end{aligned}
    \end{equation}
    where we used $\delta\le1$ and $\vartheta_\e\le1$.

Therefore, by \eqref{proof:modtheo:seminorm v : S AuB}, \eqref{proof:modtheo:cross-u-small}, \eqref{proof:modtheo:energy u tilde small}, \eqref{proof:modtheo:k grad with y} and \eqref{proof:modtheo:rest S AuB small}, we get

\begin{equation}\label{proof:modtheo:bigblock2}
    \e^{2k+2s-1}\semin{v_\e}{k+s}^2(S_\e,A_\e\cup B_\e)\leq (1+\lambda) 8C_\theta^2\Mts C_{P_\rho}\delta +\sigma_\e^{(2)},
\end{equation}
  where $\sigma_\e^{(2)}$ tends to $0$ as $\e\to0$. 

\smallskip
6) We now estimate the term
$\semin{v_\e}{k+s}^2(A_\e, B_\e)$.

\noindent Recall, by \eqref{proof:modtheo:what is v where} that $v_\e=u_\e$ in $A_\e$ and $v_\e=\tilde u_\e$ in $B_\e$. Moreover, $\operatorname{dist}(A_\e,B_\e)=\frac{\delta}{2m_\e}$. This allows us to employ Lemma~\ref{Lemma:energy-distant-sets}, which, together with $A_\e\subset D_\delta$, \eqref{proof:modtheo:interp-D}, \eqref{Convolution:uniform}, \eqref{Convolution:zerograd} and $\mathcal L^d(P_\rho\cap P_{2\e})\le C'_{P_\rho}\e$, leads to
\begin{equation}
    \begin{split}
        \semin{v_\e}{k+s}^2(A_\e, B_\e) &\leq
        \e^{-2s}\omega_1\Big(\frac{2m_\e\e}{\delta}\Big) \int_{A_\e \cup B_\e}|\nabla^{(k)} v_\e(x)|^2 d x\\    
        &\leq \e^{-2s}\omega_1\Big(\frac{2m_\e\e}{\delta}\Big)\Big(\int_{A_\e}\labs{\Der{k}u_\e(x)}^2dx+\int_{B_\e}\labs{\Der{k}\tilde u_\e(x)}^2dx\Big)\\
        & \leq \e^{-2s} \omega_1\Big(\frac{4\vartheta_\e}{\delta}\Big)\left(C_{\rm int}M+C'_{P_\rho}C_{\theta}^2\right)\e^{-2k+1},
    \end{split}
\end{equation}
where we used $2m_\e\e\le4\vartheta_\e$ (see \eqref{proof:modtheo:m_eps}) and the monotonicity of $\omega_1$. Since $\omega_1(t)\to0$ as $t\to0^+$, this proves
\begin{equation}\label{proof:modtheo:bigblock3}
    \lim_{\e\to 0^+}\e^{2k+2s-1}\semin{v_\e}{k+s}^2(A_\e, B_\e)=0.
\end{equation}
Combining \eqref{proof:modtheo:seminorm-V}, \eqref{proof:modtheo:energy u tilde small}, \eqref{proof:modtheo:bigblock1}, \eqref{proof:modtheo:bigblock2} and \eqref{proof:modtheo:bigblock3}, and using $\semin{u_\e}{k+s}^2(A_\e)+\semin{u_\e}{k+s}^2(S_\e)\le\semin{u_\e}{k+s}^2(P_\rho)$, we get
\begin{equation}\label{proof:modtheo:total seminorm v P rho}
\begin{split}
    \e^{2k+2s-1}\semin{v_\e}{k+s}^2(P_\rho)&
        \leq (1+\lambda)\e^{2k+2s-1}\semin{u_\e}{k+s}^2(P_\rho)
        \\&\quad + (1+\lambda) 32 C_\theta^2\Mts C_{P_\rho}\delta+\sigma_\e^{(3)},
\end{split}
\end{equation}
where $\sigma^{(3)}_\e$ tends to $0$ as $\e\to0^+$; the constant $32$ accounts for the term $\semin{\tilde u_\e}{k+s}^2(B_\e)$ in \eqref{proof:modtheo:seminorm-V}, for \eqref{proof:modtheo:bigblock1} and for twice \eqref{proof:modtheo:bigblock2}, each of which is bounded through \eqref{proof:modtheo:energy u tilde small}.

\smallskip

{\em Step $4$.} {\em Control on the double-well energy of $v_\e$.}
We consider the double-well term
\[
\frac1\e\int_{P_\rho} W(v_\e) \,dx.
\]
This part of the proof is the same as the one in \cite{DalFonLeo16}; it is here that the monotonicity assumptions \ref{HP2:W increasing}--\ref{HP2:W decreasing} are used. Recall that $\tilde u_\e=w^\nu=\pm1$ on $\{\pm x\cdot\nu>\e\}$, that is, outside $\overline{P_{2\e}}$.
Fix $x \in S_\e$ with $x \cdot \nu>\e$, so that $\tilde{u}_\e(x)=1$ and $v_\e(x)$ lies between $u_\e(x)$ and $1$. By assumptions {\rm\ref{HP2:W increasing}} and {\rm\ref{HP2:W decreasing}}, we have $W\left(v_\e(x)\right) \leq W\left(u_\e(x)\right)$ if $u_\e(x) \geq 1-t_0$. Let $s_0<-1$ be such that
\begin{equation}\label{proof:modtheo:maxW}
    W\left(s_0\right)=\max _{[-1,1]} W=: M_W ;
\end{equation}
such a point exists by \ref{HP1:W wells} and \ref{HP2:W quadratic}, since $W$ is continuous, $W(-1)=0$ and $W(z)\to+\infty$ as $z\to-\infty$.
If $u_\e(x) \leq s_0$, then either $u_\e(x) \leq v_\e(x) \leq-1$ or $-1 \leq v_\e(x) \leq 1$. In both cases we get $W\left(v_\e(x)\right) \leq W\left(u_\e(x)\right)$, either by assumption {\rm\ref{HP2:W decreasing}} or by \eqref{proof:modtheo:maxW}. If $s_0<u_\e(x)<$ $1-t_0$, then $s_0<v_\e(x)<1$ and we have
$$
W\left(v_\e(x)\right) \leq W\left(s_0\right)=M_W
$$
by assumption {\rm\ref{HP2:W decreasing}} and by \eqref{proof:modtheo:maxW}. We conclude that
$$
W\left(v_\e(x)\right) \leq W\left(u_\e(x)\right)+M_W\,\rchi_{\{\labs{u_\e-1}>t_0\}}(x) \qquad\text{for all } x \in S_\e\text{ such that }x \cdot \nu>\e.
$$ 
By integration and Chebyshev's inequality, we obtain
$$
\begin{aligned}
& \frac{1}{\e} \int_{S_\e \cap\left\{x \cdot \nu>\e\right\}} W\left(v_\e(x)\right) d x \leq \frac{1}{\e} \int_{S_\e \cap\left\{x \cdot \nu>\e\right\}} W\left(u_\e(x)\right) d x \\
& \quad\quad\quad+\frac{M_W}{\e} \mathcal{L}^d\left(S_\e \cap\left\{\left|u_\e-1\right|>t_0\right\} \cap\left\{x \cdot \nu>\e\right\}\right) \\
& \quad \leq \frac{1}{\e} \int_{S_\e \cap\left\{x \cdot \nu>\e\right\}} W\left(u_\e(x)\right) d x+\frac{M_W}{\e t_0^2} \int_{S_\e \cap\left\{x \cdot \nu>\e\right\}}\left(u_\e(x)-1\right)^2 d x .
\end{aligned}
$$
Analogously, on $\{x\cdot\nu<-\e\}$, where $\tilde u_\e=-1$,
\begin{align*}
\frac{1}{\e} \int_{S_\e \cap\left\{x \cdot \nu<-\e\right\}} W\left(v_\e(x)\right) d x \leq & \frac{1}{\e} \int_{S_\e \cap\left\{x \cdot \nu<-\e\right\}} W\left(u_\e(x)\right) d x
\\&
+\frac{M_W}{\e t_0^2} \int_{S_\e \cap\left\{x \cdot \nu<-\e\right\}}\left(u_\e(x)+1\right)^2 d x .
\end{align*}
By adding these two inequalities and recalling that $\tilde{u}_\e=w^\nu$ on $P_\rho \setminus \overline{P_{2\e}}$, we conclude that
\begin{equation}\label{proof:modtheo:W outside Pe}
    \begin{aligned}
\frac{1}{\e} \int_{S_\e \setminus \overline{P_{2\e}}} W\left(v_\e(x)\right) d x \leq & \frac{1}{\e} \int_{S_\e \setminus \overline{P_{2\e}}} W\left(u_\e(x)\right) d x \\
& +\frac{M_W}{t_0^2} \frac{1}{\e} \int_{S_\e \setminus \overline{P_{2\e}}}\left(u_\e(x)-\tilde{u}_\e(x)\right)^2 d x .
\end{aligned}
\end{equation}
On the other hand, since $v_\e(x)$ lies between $u_\e(x)$ and $\tilde u_\e(x)\in[-1,1]$, the same case analysis gives $W\left(v_\e(x)\right) \leq W\left(u_\e(x)\right)+M_W$ for every $x \in P_\rho$; integrating over $S_\e \cap P_{2\e}$ and using \eqref{proof:modtheo:Se cap Pe}, we obtain
\begin{equation}\label{proof:modtheo:W in Pe}
    \begin{aligned}
& \frac{1}{\e} \int_{S_\e \cap P_{2\e}} W\left(v_\e(x)\right) d x \leq \frac{1}{\e} \int_{S_\e \cap P_{2\e}} W\left(u_\e(x)\right) d x+\frac{M_W}{\e} \mathcal{L}^d\left(S_\e \cap P_{2\e}\right) \\
& \hskip3.4cm \leq \frac{1}{\e} \int_{S_\e \cap P_{2\e}} W\left(u_\e(x)\right) d x+C_{P_\rho} M_W \delta \e^\frac12 .
\end{aligned}
\end{equation}
Adding up \eqref{proof:modtheo:W outside Pe} and \eqref{proof:modtheo:W in Pe} leads to
$$
\begin{aligned}
\frac{1}{\e} \int_{S_\e} W\left(v_\e(x)\right) d x \leq \frac{1}{\e} \int_{S_\e} W\left(u_\e(x)\right) d x+\frac{M_W}{t_0^2} \frac{1}{\e} \int_{S_\e}\left(u_\e(x)-\tilde{u}_\e(x)\right)^2 d x+C_{P_\rho} M_W \delta \e^\frac12;
\end{aligned}
$$
hence, by \eqref{proof:modtheo:defG} and \eqref{proof:modtheo:G_on_stripe} (fourth group of terms of $\mathcal G_\e$, with $\ell=0$) we have
\begin{equation}\label{proof:modtheo:W in Se}
    \begin{aligned}
& \frac{1}{\e} \int_{S_\e} W\left(v_\e(x)\right) d x \leq \frac{1}{\e} \int_{S_\e} W\left(u_\e(x)\right) d x 
 +\frac{M_W}{t_0^2}K\vartheta_\e+C_{P_\rho} M_W \delta \e^\frac12.
\end{aligned}
\end{equation}
By \eqref{proof:modtheo:what is v where}, \eqref{proof:modtheo:Stripes difference} (with $\delta_1=0$, $\delta_2=\delta$), \eqref{proof:modtheo:maxW} and $W(\tilde u_\e)=0$ outside $\overline{P_{2\e}}$, we get
\begin{equation}\label{proof:modtheo:W in Be}
    \begin{gathered}
\frac{1}{\e} \int_{B_\e} W\left(v_\e(x)\right) d x=\frac{1}{\e} \int_{B_\e} W\left(\tilde{u}_\e(x)\right) d x \leq \frac{M_W}{\e} \mathcal{L}^d\left(B_\e \cap P_{2\e}\right) \leq C_{P_\rho} M_W \delta .
\end{gathered}
\end{equation}
From \eqref{proof:modtheo:W in Se}, \eqref{proof:modtheo:W in Be} and $v_\e=u_\e$ on $A_\e$ it follows that
\begin{equation}\label{proof:modtheo:total W P rho}
    \frac{1}{\e} \int_{P_\rho} W\left(v_\e(x)\right) d x \leq \frac{1}{\e} \int_{P_\rho} W(u_\e(x)) d x+C_{P_\rho} M_W \delta+\sigma_\e^{(4)},
\end{equation}
where $\sigma_\e^{(4)}$ tends to $0$ as $\e \rightarrow0^+$.

Now we sum up \eqref{proof:modtheo:total seminorm v P rho} and \eqref{proof:modtheo:total W P rho} to get
\begin{equation}
\begin{split}
    F_\e (v_\e;P_\rho)\leq (1+\lambda)F_\e (u_\e;P_\rho)+C_{P_\rho} M_W \delta
       +(1+\lambda) 32 C_\theta^2\Mts C_{P_\rho}\delta+\sigma_\e^{(3)}+\sigma_\e^{(4)},
\end{split}
\end{equation}
which implies
\begin{equation}
\begin{split}
    \limsup_{\e\to0^+}F_\e (v_\e;P_\rho)\leq (1+\lambda)\limsup_{\e\to0^+}F_\e (u_\e;P_\rho)+C_{P_\rho} M_W \delta
        +(1+\lambda) 32 C_\theta^2\Mts C_{P_\rho}\delta .
\end{split}
\end{equation}
Thus, letting $\lambda\to0^+$ (note that $v_\e$ does not depend on $\lambda$, which only enters the estimate \eqref{proof:modtheo:diffder}), we get
\begin{equation}
\begin{split}
    \limsup_{\e\to0^+}F_\e (v_\e;P_\rho)&\leq \limsup_{\e\to0^+}F_\e (u_\e;P_\rho)
    +(C_{P_\rho} M_W+
    32 C_\theta^2\Mts C_{P_\rho})\delta,
\end{split}
\end{equation}
which is the claim with $\kappa_1:=C_{P_\rho}(M_W+32C_\theta^2\Mts)$. Finally, $v_\e\to w^\nu$ in $\elle2(P_\rho)$ because $0\le\varphi_\e\le1$ and both $u_\e$ and $\tilde u_\e$ converge to $w^\nu$ in $\elle2(P_\rho)$; $v_\e=u_\e$ on $A_\e\supset(P_\rho)_\delta$ and $v_\e=\tilde u_\e$ on $B_\e\supset P_\rho\setminus(P_\rho)_{\delta/2}$ by \eqref{proof:modtheo:what is v where}; and $v_\e\in H^{k+s}_{\rm loc}(P_\rho)\cap\elle2(P_\rho)$ since $\varphi_\e$ is smooth and bounded with all its derivatives. This concludes the proof of Theorem~\ref{Theo:Modification}.\end{proof}

\section{The \texorpdfstring{$\Gamma$}{Gamma}-limit}\label{Sec:Gammalimit}

We now state the $\Gamma$-limit result and introduce the main objects at play. We point out that, once the modification result is established, the proof of the $\Gamma$-limit for the functionals \eqref{intro:def:functional} closely mimics the one in \cite{DalFonLeo16}, with small modifications to control the behavior of the higher-order Gagliardo seminorm. Throughout this section, $W$ satisfies \ref{HP1:W wells} and \ref{HP2:W quadratic}--\ref{HP2:W decreasing}.

Given $\nu\in\Sd$, let $\nu_1,\dots,\nu_d$ be an orthonormal basis of $\R^d$ with $\nu_d=\nu$, and for $\rho>0$ set
\begin{equation}\label{gamma:cubes}
    Q^\nu_\rho:=\big\{x\in\R^d:\labs{x\cdot\nu_i}<\tfrac\rho2,\ i\in\{1, \ldots, d\}\big\},\qquad
    \hat Q^\nu_\rho:=\R^d\setminus Q^\nu_\rho,
\end{equation}
\begin{equation}\label{gamma:slabs}
    S^\nu_\rho:=\big\{x\in\R^d:\labs{x\cdot\nu}<\tfrac\rho2\big\},\quad \hat S^\nu_\rho:=\R^d\setminus S^\nu_\rho,
    \quad
    V^\nu:=\big\{x\in\R^d:\labs{x\cdot\nu_i}<\tfrac12,\ i\in\{1, \ldots, d-1\}\big\}.
\end{equation}
Thus, $V^\nu$ is the infinite prism over the $(d-1)$-dimensional unit cube orthogonal to $\nu$ and $Q^\nu:=Q^\nu_1=V^\nu\cap S^\nu_1$. We omit the superscript $\nu$ when $\nu_1,\dots,\nu_d$ is the canonical basis and the subscript $\rho$ when $\rho=1$.

The sets $Q^\nu_\rho$ and $V^\nu$ depend on the whole basis $\mathcal B:=(\nu_1,\dots,\nu_d)$ and not only on $\nu=\nu_d$. We write $\mathcal O(\nu)$ for the set of all orthonormal bases $\mathcal B$ of $\R^d$ with $\nu_d=\nu$, and $Q^{\mathcal B}_\rho$, $V^{\mathcal B}$, $X^{\mathcal B}$, and $\mathcal F^{\mathcal B}_\e$ whenever the dependence on $\mathcal B$ has to be displayed; when the basis is understood, we keep the lighter notation $Q^\nu_\rho$, $V^\nu$, $X^\nu$, and $\mathcal F^\nu_\e$.

Let $H^{k+s}_{\nu_1,\dots,\nu_{d-1}}$ denote the set of all $v\in H^{k+s}_{\rm loc}(\R^d)$ such that $v(x+\nu_i)=v(x)$ for almost every $x\in\R^d$ and every $i\in\{1, \ldots, d-1\}$, and let
\begin{equation}\label{gamma:Xnu}
    X^\nu:=\big\{v\in H^{k+s}_{\nu_1,\dots,\nu_{d-1}}\ :\ v(x)=\pm1\ \text{ for almost every }x\in\R^d\text{ with }\pm x\cdot\nu\ge\tfrac12\big\}
\end{equation}
be the class of admissible profiles, as in \cite[(1.12)]{DalFonLeo16}. We define the \emph{anisotropic surface energy density}
\begin{equation}\label{gamma:psi}
    \psi(\nu):=\inf\Big\{\mathcal F^{\mathcal B}_\e(v)\ :\ 0<\e<1,\ \mathcal B\in\mathcal O(\nu),\ v\in X^{\mathcal B}\Big\},
\end{equation}
where
\begin{equation}\label{gamma:Fnu}
    \mathcal F^{\mathcal B}_\e(v):=\frac1\e\int_{Q^{\mathcal B}}W(v)\,dx+\e^{2(k+s)-1}\int_{V^{\mathcal B}}\int_{\R^d}\frac{\labs{\Der kv(x)-\Der kv(y)}^2}{\anor{x-y}^{d+2s}}\,dx\,dy,
\end{equation}
which is \eqref{intro:def:functional} localised as in \cite[(1.13)]{DalFonLeo16}: the potential is integrated on the unit cell $Q^{\mathcal B}$, the first slot of the seminorm on the prism $V^{\mathcal B}$, and the second on the whole of $\R^d$. This is precisely the quantity for which Lemma~\ref{Lemma:GLiminf:2} has been tailored. When $\anor\cdot$ is the Euclidean norm, $\psi$ is invariant under rotations, and we write $m^d_{k+s}:=\psi(\nu)$.

The main result of the paper is the following. Note that the function $\psi$ satisfies {\em a posteriori} the property that its one-homogeneous extension to $\mathbb R^d$ is convex (see e.g.~\cite{AmbBra}).

\begin{theo}[$\Gamma$-convergence]\label{Theo:Gammalimit}
    Let $\Omega\subset\R^d$ be a bounded open set with Lipschitz boundary, let $W$ satisfy \ref{HP1:W wells} and \ref{HP2:W quadratic}--\ref{HP2:W decreasing}, and let $\anor\cdot$ be a norm on $\R^d$. Then, as $\e\to0^+$, the functionals $F_\e$ defined in \eqref{intro:def:functional} $\Gamma$-converge in $\elleom2$ to
    \[
    F(u):=\begin{cases}
        \displaystyle\int_{S_u}\psi(\nu_u)\,d\H & \text{if }u\in\BVom,\\[4pt]
        +\infty & \text{otherwise in }\elleom2,
    \end{cases}
    \]
    with $\psi$ given by the cell formula \eqref{gamma:psi}. In the isotropic case $\psi\equiv m^d_{k+s}$ and $$F(u)=m^d_{k+s}\operatorname{Per}(\{u=1\};\Omega),$$ where $m^d_{k+s}=\kappa_{d,s}^{1/(2(k+s))}m^1_{k+s}$ by Proposition~{\rm \ref{Prop:1d-reduction}}; for a general norm, $\psi$ satisfies the bounds \eqref{gamma:1d-bounds}.
\end{theo}

The proof is given at the end of this section: compactness has been proved in Theorem~\ref{Theo:compactness}, and the two inequalities are Theorems~\ref{Theo:Gammaliminf} and~\ref{Theo:Gammalimsup} below.

\begin{remark}\label{Rmk:frames}
    The infimum over $\mathcal B\in\mathcal O(\nu)$ is taken because it is unclear, a priori, whether the definition of $\psi(\nu)$ for a fixed basis $\mathcal{B}$ (as in \cite[(1.10)--(1.13)]{DalFonLeo16}) is independent of $\mathcal B$ for a general anisotropic kernel (note that this is true, however, if the kernel is induced by the Euclidean norm). Taking this infimum simplifies the $\Gamma$-limit proof and enables the rotation argument of Proposition~\ref{Prop:psi-continuity}.
\end{remark}

\begin{remark}[Rescaling]\label{Rmk:rescaling}
    If $v\in X^{\mathcal B}$ and $\e_*,\e>0$, then $v_\e(x):=v(\e_*x/\e)$ satisfies $\Der kv_\e=(\e_*/\e)^k(\Der kv)(\e_*x/\e)$, and a change of variables gives
    \[\mathcal F^{\mathcal B}_{\e}\big(v_\e;\tfrac{\e}{\e_*}Q^{\mathcal B},\tfrac{\e}{\e_*}V^{\mathcal B}\big)=\big(\tfrac{\e}{\e_*}\big)^{d-1}\mathcal F^{\mathcal B}_{\e_*}(v),\]
    where the left-hand side denotes the functional \eqref{gamma:Fnu} with $Q^{\mathcal B}$, $V^{\mathcal B}$ replaced by their dilations. Only the scaling $J_\e(z)=\e^{-d}J(z/\e)$ and the homogeneity of $\Der k$ are used, so the identity holds for every kernel. This is what makes the recovery construction of Lemma~\ref{Lemma:limsup-face} possible, and it is also the scaling used in the blow-up argument of Theorem~\ref{Theo:Gammaliminf}.
\end{remark}

\noindent{\bf One-dimensional bounds for the cell formula.} 
For $\nu\in\Sd$ and $\zeta\in\R^d$ we set
\begin{equation}\label{gamma:kappanu}
    \kappa_\nu:=\int_{\Pi_\nu}\frac{d\H(z)}{\anor{\nu+z}^{d+2s}},\quad
    \Lambda(\zeta):=\frac12\int_{\Sd}\frac{\labs{\omega\cdot\zeta}^{2s}}{\anor\omega^{d+2s}}\,d\H(\omega),\quad
    \underline\kappa_\nu:=\inf_{\zeta'\in\Pi_\nu}\Lambda(\nu+\zeta') ,
\end{equation}
and
\begin{equation}\label{gamma:kappads}
    \kappa_{d,s}:=\int_{\R^{d-1}}\frac{d\omega}{(1+\labs\omega^2)^{\frac{d+2s}2}} ,
\end{equation}
which is finite since $d+2s>d-1$; for $d=1$, $\R^0$ is a point and $\kappa_{1,s}=1$.

The constant $\kappa_\nu$ is the transverse integral of the kernel at unit distance from $\Pi_\nu$; it is the constant that appears when the energy of a profile depending only on $x\cdot\nu$ is computed (Step~2 of the proof of Proposition~\ref{Prop:1d-reduction}). The function $\Lambda$ is, up to a factor depending only on $s$, the Fourier symbol of the kernel (Step~3 of that proof). By Lemma~\ref{Lemma:symbol}(v) below, the infimum defining $\underline\kappa_\nu$ is a minimum, and by Lemma~\ref{Lemma:symbol}(iii), $\kappa_{d,s}$ is the value of $\kappa_\nu$ for the Euclidean norm. The following lemma collects the relations between these quantities; its key point, (ii), says that the symbol evaluated at a unit vector is the transverse integral in that direction. Recall that $c_{\anor\cdot}\labs z\le\anor z\le C_{\anor\cdot}\labs z$ for every $z\in\R^d$.

\begin{lemma}[The symbol of the kernel]\label{Lemma:symbol}
    Let $\kappa_\nu$, $\Lambda$, $\underline\kappa_\nu$, and $\kappa_{d,s}$ be defined by \eqref{gamma:kappanu} and \eqref{gamma:kappads}. Then the following hold.
    \begin{enumerate}[label=(\roman*),ref=(\roman*)]
        \item[{\rm (i)}] $\Lambda$ is continuous on $\R^d$, and $\Lambda(t\zeta)=\labs t^{2s}\Lambda(\zeta)$ for every $t\in\R$ and $\zeta\in\R^d$.
        \item [{\rm (ii)}]$\kappa_\nu=\Lambda(\nu)<+\infty$ for every $\nu\in\Sd$.
        \item[{\rm (iii)}] If $\anor\cdot$ is the Euclidean norm, then $\kappa_\nu=\kappa_{d,s}$ for every $\nu\in\Sd$, $\Lambda(\zeta)=\kappa_{d,s}\labs\zeta^{2s}$ for every $\zeta\in\R^d$, and
        \[
        \kappa_{d,s}=\frac{\pi^{\frac{d-1}2}\,\Gamma(\frac12+s)}{\Gamma(\frac d2+s)} .
        \]
        \item[{\rm (iv)}] For every $\zeta\in\R^d$,
        \begin{equation}\label{gamma:Lambda-bounds}
            C_{\anor\cdot}^{-(d+2s)}\kappa_{d,s}\labs\zeta^{2s}\ \le\ \Lambda(\zeta)\ \le\ c_{\anor\cdot}^{-(d+2s)}\kappa_{d,s}\labs\zeta^{2s} .
        \end{equation}
        \item[{\rm (v)}] For every $\nu\in\Sd$, the infimum defining $\underline\kappa_\nu$ in \eqref{gamma:kappanu} is attained, and
        \[
        C_{\anor\cdot}^{-(d+2s)}\kappa_{d,s}\ \le\ \underline\kappa_\nu\ \le\ \kappa_\nu .
        \]
    \end{enumerate}
\end{lemma}

\begin{proof}
    We use three elementary changes of variables, valid for every Borel function $f\ge0$. The first is the formula of polar coordinates,
    \begin{equation}\label{gamma:polar}
        \int_{\R^d}f(h)\,dh=\int_{\Sd}\int_0^{+\infty}f(r\omega)\,r^{d-1}\,dr\,d\H(\omega) .
    \end{equation}
    The second concerns a fixed $\nu\in\Sd$: since $|z+r\nu|^2=|z|^2+r^2$ for $z\in\Pi_\nu$ and $r\in\R$, the map $(z,r)\mapsto z+r\nu$ is a linear isometry of $\Pi_\nu\times\R$ onto $\R^d$, and $\H$ restricted to the hyperplane $\Pi_\nu$ is its $(d-1)$-dimensional Lebesgue measure; hence
    \begin{equation}\label{gamma:cylinder}
        \int_{\R^d}f(h)\,dh=\int_\R\int_{\Pi_\nu}f(z+r\nu)\,d\H(z)\,dr .
    \end{equation}
    The third concerns $\Pi_\nu$ alone: for every $\lambda>0$,
    \begin{equation}\label{gamma:dilation}
        \int_{\Pi_\nu}f(\lambda z)\,d\H(z)=\lambda^{-(d-1)}\int_{\Pi_\nu}f(z)\,d\H(z),
        \quad
        \int_{\Pi_\nu}f(-z)\,d\H(z)=\int_{\Pi_\nu}f(z)\,d\H(z) .
    \end{equation}

    {(i)} Let $\zeta_n\to\zeta$ and $R:=\sup_n|\zeta_n|<+\infty$. For every $\omega\in\Sd$, the integrands $|\omega\cdot\zeta_n|^{2s}\anor\omega^{-(d+2s)}$ converge to $|\omega\cdot\zeta|^{2s}\anor\omega^{-(d+2s)}$, and, since $|\omega\cdot\zeta_n|\le R$ and $\anor\omega\ge c_{\anor\cdot}$, they are bounded by $c_{\anor\cdot}^{-(d+2s)}R^{2s}$. Since $\H(\Sd)<+\infty$, the dominated convergence theorem gives $\Lambda(\zeta_n)\to\Lambda(\zeta)$. The homogeneity follows from $|\omega\cdot t\zeta|^{2s}=\labs t^{2s}|\omega\cdot\zeta|^{2s}$. The same bound, with $R=|\zeta|$, shows that $\Lambda(\zeta)$ is finite for every $\zeta\in\R^d$.

\smallskip
   {(ii)} Fix $\nu\in\Sd$, and let
    \[
    g(t):=\min\{t^2,1\},
    \qquad
    M_s:=\int_0^{+\infty}\frac{g(t)}{t^{1+2s}}\,dt=\frac1{2-2s}+\frac1{2s}\in(0,+\infty),
    \]
    and
    \[
    A:=\int_{\R^d}\frac{g(h\cdot\nu)}{\anor h^{d+2s}}\,dh\ \in\ [0,+\infty] .
    \]
    We compute $A$ in two ways. By \eqref{gamma:polar} and $\anor{r\omega}=r\anor\omega$,
    \[
    A=\int_{\Sd}\frac{1}{\anor\omega^{d+2s}}\int_0^{+\infty}\frac{g(r\,\omega\cdot\nu)}{r^{1+2s}}\,dr\,d\H(\omega) .
    \]
    If $\omega\cdot\nu\ne0$, the substitution $t=r\labs{\omega\cdot\nu}$ and the evenness of $g$ give
    \[
    \int_0^{+\infty}\frac{g(r\,\omega\cdot\nu)}{r^{1+2s}}\,dr=\labs{\omega\cdot\nu}^{2s}M_s ;
    \]
    if $\omega\cdot\nu=0$, both sides vanish because $g(0)=0$. Hence $A=2M_s\Lambda(\nu)$, which is finite by (i).

    On the other hand, \eqref{gamma:cylinder} and $(z+r\nu)\cdot\nu=r$ give
    \[
    A=\int_\R g(r)\,T(r)\,dr,
    \qquad
    T(r):=\int_{\Pi_\nu}\frac{d\H(z)}{\anor{z+r\nu}^{d+2s}} .
    \]
    For $r\ne0$, the first identity in \eqref{gamma:dilation} with $\lambda=|r|$, together with $\anor{|r| z+r\nu}= |r|\,\anor{z+\operatorname{sgn}(r)\nu}$, gives
    \[
    T(r)=|r|^{d-1}\int_{\Pi_\nu}\frac{d\H(z)}{\anor{|r|z+r\nu}^{d+2s}}=\frac1{|r|^{1+2s}}\int_{\Pi_\nu}\frac{d\H(z)}{\anor{z+\operatorname{sgn}(r)\nu}^{d+2s}} .
    \]
    The last integral equals $\kappa_\nu$: if $r>0$ by definition, and if $r<0$ by the second identity in \eqref{gamma:dilation} and $\anor{-x}=\anor x$. Therefore
    \begin{equation}\label{gamma:transverse}
        \int_{\Pi_\nu}\frac{d\H(z)}{\anor{z+r\nu}^{d+2s}}=\frac{\kappa_\nu}{\labs r^{1+2s}}\qquad\text{for every }r\ne0 ,
    \end{equation}
    and, since $\{r=0\}$ is $\mathcal L^1$-negligible,
    \[
    A=\kappa_\nu\int_\R\frac{g(r)}{\labs r^{1+2s}}\,dr=2M_s\kappa_\nu .
    \]
    The two expressions of $A$ give $2M_s\kappa_\nu=2M_s\Lambda(\nu)<+\infty$, and, since $0<M_s<+\infty$, $\kappa_\nu=\Lambda(\nu)<+\infty$.

\smallskip
    {(iii)} Let $\anor\cdot=\labs\cdot$, and fix $\nu\in\Sd$. For $z\in\Pi_\nu$, we have $|\nu+z|^2=1+|z|^2$ (indeed $\Pi_\nu=\nu^\perp$). Identifying $\Pi_\nu$ with $\R^{d-1}$ through a linear isometry, which maps $\H$ restricted to $\Pi_\nu$ to $\mathcal L^{d-1}$, we obtain $\kappa_\nu=\kappa_{d,s}$ from \eqref{gamma:kappanu} and \eqref{gamma:kappads}. For $\zeta\ne0$, (i) and (ii) give
    \[
    \Lambda(\zeta)=|\zeta|^{2s}\,\Lambda\Big(\frac\zeta{|\zeta|}\Big)=|\zeta|^{2s}\,\kappa_{\zeta/|\zeta|}=\kappa_{d,s}|\zeta|^{2s},
    \]
    and $\Lambda(0)=0$. For the closed form, we may assume $d\ge2$, since for $d=1$ both sides equal $1$. Let $n:=d-1$ and $a:=\frac{d+2s}2$, so that $a-\frac n2=\frac12+s>0$. By polar coordinates in $\R^n$ and the substitution $\rho=\big(\frac\tau{1-\tau}\big)^{1/2}$, $\tau\in(0,1)$, for which $(1+\rho^2)^{-1}=1-\tau$ and $\rho^{n-1}d\rho=\frac12\tau^{\frac n2-1}(1-\tau)^{-\frac n2-1}d\tau$,
    \begin{align*}
        \kappa_{d,s}
        &=\mathcal H^{n-1}(\mathbb S^{n-1})\int_0^{+\infty}\frac{\rho^{n-1}}{(1+\rho^2)^a}\,d\rho
        =\frac{\mathcal H^{n-1}(\mathbb S^{n-1})}2\int_0^1\tau^{\frac n2-1}(1-\tau)^{a-\frac n2-1}\,d\tau\\
        &=\frac{\mathcal H^{n-1}(\mathbb S^{n-1})}2\,\frac{\Gamma(\frac n2)\,\Gamma(a-\frac n2)}{\Gamma(a)}
        =\frac{\pi^{\frac n2}\,\Gamma(a-\frac n2)}{\Gamma(a)} ,
    \end{align*}
    where we used Euler's Beta integral and $\mathcal H^{n-1}(\mathbb S^{n-1})=2\pi^{n/2}/\Gamma(\frac n2)$. This is the formula in the statement.

\smallskip
    {(iv)} For $\omega\in\Sd$, we have $c_{\anor\cdot}\le\anor\omega\le C_{\anor\cdot}$; hence,
    \[
    C_{\anor\cdot}^{-(d+2s)}\labs{\omega\cdot\zeta}^{2s}\ \le\ \frac{|\omega\cdot\zeta|^{2s}}{\anor\omega^{d+2s}}\ \le\ c_{\anor\cdot}^{-(d+2s)}\labs{\omega\cdot\zeta}^{2s} .
    \]
    Integrating over $\Sd$ and multiplying by $\frac12$, the outer terms become $C_{\anor\cdot}^{-(d+2s)}$ and $c_{\anor\cdot}^{-(d+2s)}$ times the function $\Lambda$ of the Euclidean norm, which equals $\kappa_{d,s}|\zeta|^{2s}$ by (iii). This is \eqref{gamma:Lambda-bounds}.

\smallskip
    {(v)} Fix $\nu\in\Sd$ and let $f(\zeta'):=\Lambda(\nu+\zeta')$ for $\zeta'\in\Pi_\nu$; $f$ is continuous by (i). Since $|\nu+\zeta'|^2=1+|\zeta'|^2$ (as $\Pi_\nu=\nu^\perp$), \eqref{gamma:Lambda-bounds} gives
    \[
    f(\zeta')\ \ge\ C_{\anor\cdot}^{-(d+2s)}\kappa_{d,s}\big(1+\labs{\zeta'}^2\big)^s\ \ge\ C_{\anor\cdot}^{-(d+2s)}\kappa_{d,s}\qquad\text{for every }\zeta'\in\Pi_\nu .
    \]
    Since $s>0$, there is $R>0$ such that $C_{\anor\cdot}^{-(d+2s)}\kappa_{d,s}(1+R^2)^s>f(0)$; then $f>f(0)$ on $\{\zeta'\in\Pi_\nu:|\zeta'|>R\}$, so that the infimum of $f$ on $\Pi_\nu$ equals its infimum on the compact set $\{\zeta'\in\Pi_\nu:|\zeta'|\le R\}$, which is attained. The lower bound for $\underline\kappa_\nu$ follows. The upper bound is obtained from $\underline\kappa_\nu\le f(0)=\Lambda(\nu)=\kappa_\nu$ by (ii).
\end{proof}

The one-dimensional counterpart of \eqref{gamma:psi} is
\begin{equation}\label{gamma:m1}
    m^1_{k+s}:=\inf\big\{G^1_\e(w)\ :\ 0<\e<1,\ w\in X^1\big\},
\end{equation}
where $X^1$ is the set of the functions $w\in H^{k+s}_{\rm loc}(\R)$ such that $w(t)=\pm1$, for almost every $t$ with $\pm t\ge\frac12$, and for $c>0$ and $\e>0$,
\begin{equation}\label{gamma:G1d}
    G^c_\e(w):=\frac1\e\int_\R W(w)\,dt+\e^{2(k+s)-1}c\int_\R\int_\R\frac{|w^{(k)}(t)-w^{(k)}(\tau)|^2}{|t-\tau|^{1+2s}}\,dt\,d\tau .
\end{equation}
Since $W(\pm1)=0$, the potential term of $G^c_\e(w)$ is computed on $(-\frac12,\frac12)$ only. The change of variables $t\mapsto\e t$ shows that $m^1_{k+s}$ is the infimum of $\int_\R W(w)\,dt+\int_\R\int_\R|w^{(k)}(t)-w^{(k)}(\tau)|^2|t-\tau|^{-1-2s}dt\,d\tau$ over the functions $w\in H^{k+s}_{\rm loc}(\R)$ such that $w(t)=\pm1$ for $\pm t\ge T$, for some $T>0$; that is, $m^1_{k+s}$ is the constant $\widetilde m_{k+s}$ of \cite[(25)]{Solci-higherorder}, with the same kernel $|t-\tau|^{-1-2s}$ and the same double integral over $\R\times\R$. By \cite[Proposition 14]{Solci-higherorder} it coincides with the surface tension $m_{k+s}$ of \cite[Theorem 1]{Solci-higherorder}, in whose definition the competitors are only required to satisfy $\lim_{t\to\pm\infty}w(t)=\pm1$; this identification is proved there under the assumptions of that paper, which include an upper quadratic bound for $W$ near $\pm1$.

\begin{prop}[One-dimensional bounds for the surface tension]\label{Prop:1d-reduction}
    For every $\nu\in\Sd$,
    \begin{equation}\label{gamma:1d-bounds}
        \underline\kappa_\nu^{\frac1{2(k+s)}}\,m^1_{k+s}\ \le\ \psi(\nu)\ \le\ \kappa_\nu^{\frac1{2(k+s)}}\,m^1_{k+s} .
    \end{equation}
    More precisely, let $\mathcal B\in\mathcal O(\nu)$, $\e>0$, $v\in X^{\mathcal B}$, and set $P:=\Pi_\nu\cap V^{\mathcal B}$ and $v_{y,\nu}(t):=v(y+t\nu)$. Then $v_{y,\nu}\in X^1$ for $\H$-almost every $y\in P$ if $\mathcal F^{\mathcal B}_\e(v)<+\infty$, and
    \begin{equation}\label{gamma:1d-slicing}
        \mathcal F^{\mathcal B}_\e(v)\ \geq\ \int_P G^{\underline\kappa_\nu}_\e\big(v_{y,\nu}\big)\,d\H(y) ;
    \end{equation}
    if $v(x)=w(x\cdot\nu)$ for some $w\in X^1$, then $\mathcal F^{\mathcal B}_\e(v)=G^{\kappa_\nu}_\e(w)$.
    Moreover, if
    \begin{equation}\label{gamma:symbol-condition}
        \Lambda(\nu+\zeta')\ \ge\ \Lambda(\nu)\qquad\text{for every }\zeta'\in\Pi_\nu ,
    \end{equation}
    then 
    \begin{equation}\label{gamma:1d-optimal}
        \psi(\nu)=\inf\big\{G^{\kappa_\nu}_\e(w)\ :\ 0<\e<1,\ w\in X^1\big\}=\kappa_\nu^{\frac1{2(k+s)}}\,m^1_{k+s} .
    \end{equation}
    In particular, if $\anor\cdot$ is the Euclidean norm, then
    \begin{equation}\label{gamma:md-m1}
        m^d_{k+s}=\kappa_{d,s}^{\frac1{2(k+s)}}\,m^1_{k+s} ,
    \end{equation}
    and if $\mathcal B\in\mathcal O(\nu)$, $\e\in(0,1)$ and $v\in X^{\mathcal B}$ satisfy $\mathcal F^{\mathcal B}_\e(v)=m^d_{k+s}$, then $v(x)=w(x\cdot\nu)$ for almost every $x\in\R^d$, for some $w\in X^1$.
\end{prop}

In words, the cell problem in the direction $\nu$ lies between two one-dimensional problems, whose kernels are multiplied by $\underline\kappa_\nu$ and $\kappa_\nu$, respectively.
The upper bound is obtained by testing with one-dimensional profiles, whose energy is computed exactly (Step~2 below).
The lower bound is obtained in Fourier variables. Every frequency $\zeta$ with $\zeta\cdot\nu=\theta\ne0$ can be written as $\theta(\nu+\zeta')$ with $\zeta'\in\Pi_\nu$, and the symbol of the kernel at $\zeta$ is, up to a factor depending only on $s$, $|\theta|^{2s}\Lambda(\nu+\zeta')$. One-dimensional profiles only involve the frequencies with $\zeta'=0$, where $\Lambda(\nu)=\kappa_\nu$; a general competitor involves all the $\zeta'\in\Pi_\nu$, and $\underline\kappa_\nu$ is the least value of $\Lambda(\nu+\zeta')$ among them.

Condition \eqref{gamma:symbol-condition} states that this least value is attained at $\zeta'=0$; then $\underline\kappa_\nu=\kappa_\nu$, and the two bounds coincide. For the Euclidean norm, $\Lambda(\nu+\zeta')=\kappa_{d,s}(1+|\zeta'|^2)^s$ is strictly larger than $\kappa_{d,s}$ for $\zeta'\ne0$; this is why every minimiser is one-dimensional.

\begin{proof}
    We write $x=\sum_{i=1}^{d-1}x_i\nu_i+x_d\nu$ and $x'=(x_1,\dots,x_{d-1})$, so that $V^{\mathcal B}$ corresponds to $(-\frac12,\frac12)^{d-1}\times\R$, $P$ to $(-\frac12,\frac12)^{d-1}$, $\H(P)=1$, and the elements of $X^{\mathcal B}$ are $1$-periodic in $x_1,\dots,x_{d-1}$.

    {\em Step $1$ (homogeneity of the one-dimensional problem).} For $c>0$ let $m^1_{k+s}(c)$ be defined as in \eqref{gamma:m1} with $G^c_\e$ in place of $G^1_\e$; we claim that
    \begin{equation}\label{gamma:1d-homogeneity}
        m^1_{k+s}(c)=c^{\frac1{2(k+s)}}\,m^1_{k+s} .
    \end{equation}
    For $w\in X^1$ and $w_*(t):=w(\e t)$ one has $w_*^{(k)}(t)=\e^kw^{(k)}(\e t)$, and a change of variables gives $G^c_\e(w)=G^c_1(w_*)$, where $w_*(t)=\pm1$ for $\pm t\ge T:=\frac1{2\e}$. As $\e$ ranges in $(0,1)$, $T$ ranges in $(\frac12,+\infty)$; since the classes $Y_T$ of the functions $u\in H^{k+s}_{\rm loc}(\R)$ with $u(t)=\pm1$ for $\pm t\ge T$ increase with $T$, we obtain $m^1_{k+s}(c)=\inf\{G^c_1(u):u\in Y\}$, where $Y:=\bigcup_{T>0}Y_T$. The class $Y$ is invariant under the dilations $u\mapsto u(\cdot/\sigma)$, $\sigma>0$, and
    \[
    G^c_1\big(u(\cdot/\sigma)\big)=\sigma\int_\R W(u)\,dt+c\,\sigma^{1-2(k+s)}\int_\R\int_\R\frac{\labs{u^{(k)}(t)-u^{(k)}(\tau)}^2}{\labs{t-\tau}^{1+2s}}\,dt\,d\tau ,
    \]
    which equals $\sigma\,G^1_1(u)$ for $\sigma:=c^{1/(2(k+s))}$. This proves \eqref{gamma:1d-homogeneity}.

    {\em Step $2$ (one-dimensional profiles).} Let $w\in X^1$ and $v(x):=w(x\cdot\nu)$. Then $\Der kv(x)=w^{(k)}(x\cdot\nu)\,\nu^{\otimes k}$ and $\labs{\nu^{\otimes k}}=1$, so that $\labs{\Der kv(x)-\Der kv(y)}=\labs{w^{(k)}(x\cdot\nu)-w^{(k)}(y\cdot\nu)}$. Writing $y=x+z+r\nu$ with $z\in\Pi_\nu$ and $r\in\R$, and integrating first in $z$ by means of \eqref{gamma:transverse}, we obtain
    \[
    \int_{\R^d}\frac{\labs{\Der kv(x)-\Der kv(y)}^2}{\anor{x-y}^{d+2s}}\,dy=\kappa_\nu\int_\R\frac{\labs{w^{(k)}(x\cdot\nu)-w^{(k)}(\tau)}^2}{\labs{x\cdot\nu-\tau}^{1+2s}}\,d\tau ,
    \]
    and an integration in $x\in V^{\mathcal B}$, together with Fubini's theorem for the potential term, gives $\mathcal F^{\mathcal B}_\e(v)=G^{\kappa_\nu}_\e(w)$. If $G^{\kappa_\nu}_\e(w)<+\infty$, the periodicity of $v$ in $x_1,\dots,x_{d-1}$ shows that the Gagliardo seminorm of $\Der kv$ on every bounded set is finite, so that $v\in X^{\mathcal B}$. Taking the infimum over $w$ and $\e$, and using \eqref{gamma:1d-homogeneity}, we obtain 
    \begin{equation}\label{gamma:1d-upper}
        \psi(\nu)\ \le\ \inf\big\{G^{\kappa_\nu}_\e(w)\ :\ 0<\e<1,\ w\in X^1\big\}=m^1_{k+s}(\kappa_\nu)\ =\ \kappa_\nu^{\frac1{2(k+s)}}\,m^1_{k+s} ,
    \end{equation}
    which is the upper bound in \eqref{gamma:1d-bounds}.

    {\em Step $3$  (Fourier representation).} Let $v\in X^{\mathcal B}$ with $\mathcal F^{\mathcal B}_\e(v)<+\infty$, and let $\phi:=\partial^{(k)}_\nu v=\Der kv[\nu^{\otimes k}]$. Since the norm is the Hilbert--Schmidt one, $\labs{T[\nu^{\otimes k}]}=\labs{\langle T,\nu^{\otimes k}\rangle}\le\labs T$, and therefore
    \begin{equation}\label{gamma:HS-drop}
        \int_{V^{\mathcal B}}\int_{\R^d}\frac{\labs{\Der kv(x)-\Der kv(y)}^2}{\anor{x-y}^{d+2s}}\,dy\,dx\ \ge\ I(\phi):=\int_{V^{\mathcal B}}\int_{\R^d}\frac{\labs{\phi(x)-\phi(y)}^2}{\anor{x-y}^{d+2s}}\,dy\,dx .
    \end{equation}
    Since $k\ge1$ and $v=\pm1$ on $\{\pm x\cdot\nu\ge\frac12\}$, $\phi$ vanishes outside the slab $S^{\mathcal B}_1$. Moreover, it is $1$-periodic in $x_1,\dots,x_{d-1}$ and $\int_{V^{\mathcal B}}\labs\phi^2dx=\int_{Q^{\mathcal B}}\labs\phi^2dx<+\infty$. We may therefore expand $\phi$ in Fourier series in $x'$ and take its Fourier transform in $x_d$: for $m\in\mathbb Z^{d-1}$ and $\theta\in\R$ we set
    \[
    \zeta_{m,\theta}:=2\pi\sum_{i=1}^{d-1}m_i\nu_i+\theta\nu\in\R^d,
    \qquad
    \widehat\phi(m,\theta):=\int_{V^{\mathcal B}}\phi(x)\,e^{-i\zeta_{m,\theta}\cdot x}\,dx ,
    \]
    so that $\zeta_{m,\theta}\cdot x=2\pi\,m\cdot x'+\theta x_d$ and Plancherel's identity read $\int_{V^{\mathcal B}}\labs\phi^2dx=\frac1{2\pi}\sum_{m}\int_\R\labs{\widehat\phi(m,\theta)}^2d\theta$. For $h\in\R^d$, the function $\phi(\cdot+h)$ is again periodic, and the change of variables $x\mapsto x-h$, together with the periodicity, shows that its coefficients are $e^{i\zeta_{m,\theta}\cdot h}\widehat\phi(m,\theta)$. Writing $y=x+h$ and using Tonelli's theorem, we obtain
    \begin{equation}\label{gamma:Fourier-d}
        I(\phi)=\int_{\R^d}\frac{1}{\anor h^{d+2s}}\int_{V^{\mathcal B}}\labs{\phi(x+h)-\phi(x)}^2dx\,dh
        =\frac1{2\pi}\sum_{m\in\mathbb Z^{d-1}}\int_\R\Phi(\zeta_{m,\theta})\,\labs{\widehat\phi(m,\theta)}^2d\theta ,
    \end{equation}
    where, by polar coordinates $h=r\omega$ and the substitution $r\mapsto r/\labs{\omega\cdot\zeta}$,
    \begin{equation}\label{gamma:symbol}
        \Phi(\zeta):=\int_{\R^d}\frac{\labs{e^{i\zeta\cdot h}-1}^2}{\anor h^{d+2s}}\,dh
        =\int_{\Sd}\frac{1}{\anor\omega^{d+2s}}\int_0^{+\infty}\frac{\labs{e^{ir\,\omega\cdot\zeta}-1}^2}{r^{1+2s}}\,dr\,d\H(\omega)=2C_s\Lambda(\zeta),
    \end{equation}
    with $C_s:=\int_0^{+\infty}\labs{e^{ir}-1}^2r^{-1-2s}dr$. Note that $0<C_s<+\infty$, since $\labs{e^{ir}-1}^2\le\min\{r^2,4\}$. The same computation in dimension one, where $\mathbb S^0=\{\pm1\}$, gives for $g\in\elle2(\R)$ and $\widehat g(\theta):=\int_\R g(t)e^{-i\theta t}dt$
    \begin{equation}\label{gamma:Fourier-1}
        \int_\R\int_\R\frac{\labs{g(t)-g(\tau)}^2}{\labs{t-\tau}^{1+2s}}\,dt\,d\tau=\frac1{2\pi}\int_\R2C_s\labs\theta^{2s}\labs{\widehat g(\theta)}^2d\theta .
    \end{equation}
    We apply \eqref{gamma:Fourier-1} to the sections $\phi_y:=\phi(y+\cdot\,\nu)$, $y\in P$, which belong to $\elle2(\R)$ for $\H$-almost every $y\in P$. Their Fourier transforms $\widetilde\phi(y,\theta)$ satisfy, by Plancherel's identity in the variable $x'$ at fixed $\theta$, $\int_P\labs{\widetilde\phi(y,\theta)}^2d\H(y)=\sum_m\labs{\widehat\phi(m,\theta)}^2$, and by integrating \eqref{gamma:Fourier-1} over $y\in P$, we obtain
    \begin{equation}\label{gamma:Fourier-slices}
        \int_P\int_\R\int_\R\frac{\labs{\phi_y(t)-\phi_y(\tau)}^2}{\labs{t-\tau}^{1+2s}}\,dt\,d\tau\,d\H(y)
        =\frac1{2\pi}\sum_{m\in\mathbb Z^{d-1}}\int_\R2C_s\labs\theta^{2s}\labs{\widehat\phi(m,\theta)}^2d\theta .
    \end{equation}

    {\em Step $4$ (comparison of the symbols and the lower bound).} For $\theta\ne0$, we have $\zeta_{m,\theta}=\theta(\nu+\zeta')$ with $\zeta':=\frac{2\pi}\theta\sum_im_i\nu_i\in\Pi_\nu$, so that by the homogeneity of $\Lambda$ (Lemma~\ref{Lemma:symbol}(i)) and the definition of $\underline\kappa_\nu$,
    \begin{equation}\label{gamma:symbol-comparison}
        \Phi(\zeta_{m,\theta})=2C_s\labs\theta^{2s}\Lambda(\nu+\zeta')\ \ge\ \underline\kappa_\nu\,2C_s\labs\theta^{2s}\qquad\text{for every }m\in\mathbb Z^{d-1}.
    \end{equation}
    
    By \eqref{gamma:HS-drop} and \eqref{gamma:Fourier-d},
    \begin{align*}
        \int_{V^{\mathcal B}}\int_{\R^d}\frac{\labs{\Der kv(x)-\Der kv(y)}^2}{\anor{x-y}^{d+2s}}\,dy\,dx
        &\ \ge\ I(\phi)
        =\frac1{2\pi}\sum_{m\in\mathbb Z^{d-1}}\int_\R\Phi(\zeta_{m,\theta})\,\labs{\widehat\phi(m,\theta)}^2d\theta .
        \intertext{Since \eqref{gamma:symbol-comparison} holds for every $\theta\ne0$, hence for $\mathcal L^1$-almost every $\theta\in\R$, we may replace each weight $\Phi(\zeta_{m,\theta})$ by its lower bound $\underline\kappa_\nu\,2C_s\labs\theta^{2s}$; the resulting sum is identified by \eqref{gamma:Fourier-slices}:}
        \frac1{2\pi}\sum_{m\in\mathbb Z^{d-1}}\int_\R\Phi(\zeta_{m,\theta})\,\labs{\widehat\phi(m,\theta)}^2d\theta
        &\ \ge\ \frac{\underline\kappa_\nu}{2\pi}\sum_{m\in\mathbb Z^{d-1}}\int_\R2C_s\labs\theta^{2s}\labs{\widehat\phi(m,\theta)}^2d\theta\\
        &\ =\ \underline\kappa_\nu\int_P\int_\R\int_\R\frac{\labs{\phi_y(t)-\phi_y(\tau)}^2}{\labs{t-\tau}^{1+2s}}\,dt\,d\tau\,d\H(y) .
    \end{align*}
    Thus
    \begin{equation}\label{gamma:sliced-lower}
        \int_{V^{\mathcal B}}\int_{\R^d}\frac{\labs{\Der kv(x)-\Der kv(y)}^2}{\anor{x-y}^{d+2s}}\,dy\,dx\ \ge\ \underline\kappa_\nu\int_P\int_\R\int_\R\frac{\labs{\phi_y(t)-\phi_y(\tau)}^2}{\labs{t-\tau}^{1+2s}}\,dt\,d\tau\,d\H(y) .
    \end{equation}
    By \eqref{slicing:chainrule} (Step~1 of the proof of Lemma~\ref{Lemma:Slicing}, applied to $v$ in the balls $B_R$, $R\in\N$), for $\H$-almost every $y\in P$ the section $v_{y,\nu}$ belongs to $H^k_{\rm loc}(\R)$ and $v^{(k)}_{y,\nu}=\phi_y$ almost everywhere; moreover, $v_{y,\nu}(t)=\pm1$ for $\pm t\ge\frac12$, and the right-hand side of \eqref{gamma:sliced-lower} is finite. Hence, $v_{y,\nu}\in X^1$ for $\H$-almost every $y\in P$. Since $\frac1\e\int_{Q^{\mathcal B}}W(v)\,dx=\int_P\frac1\e\int_\R W(v_{y,\nu})\,dt\,d\H(y)$ by Fubini's theorem and $W(\pm1)=0$, \eqref{gamma:1d-slicing} follows. If $\e<1$, then $G^{\underline\kappa_\nu}_\e(v_{y,\nu})\ge m^1_{k+s}(\underline\kappa_\nu)$ for $\H$-almost every $y\in P$; since $\H(P)=1$, \eqref{gamma:1d-homogeneity} gives
    \[
    \mathcal F^{\mathcal B}_\e(v)\ \ge\ \underline\kappa_\nu^{\frac1{2(k+s)}}\,m^1_{k+s} .
    \]
    Taking the infimum over $\e$, $\mathcal B$, and $v$ proves the lower bound in \eqref{gamma:1d-bounds}.

    {\em Step $5$ (the case of equality).} Assume \eqref{gamma:symbol-condition}. By Lemma~\ref{Lemma:symbol}(ii), the right-hand side of \eqref{gamma:symbol-condition} is $\kappa_\nu$, so that $\underline\kappa_\nu\ge\kappa_\nu$; with Lemma~\ref{Lemma:symbol}(v), $\underline\kappa_\nu=\kappa_\nu$. The two bounds in \eqref{gamma:1d-bounds} then coincide, and \eqref{gamma:1d-upper} becomes a chain of equalities, which is \eqref{gamma:1d-optimal}.

    If $\anor\cdot$ is the Euclidean norm, Lemma~\ref{Lemma:symbol}(iii) gives, for every $\nu\in\Sd$ and $\zeta'\in\Pi_\nu$,
    \[
    \Lambda(\nu+\zeta')=\kappa_{d,s}\labs{\nu+\zeta'}^{2s}=\kappa_{d,s}\big(1+\labs{\zeta'}^2\big)^s\ \ge\ \kappa_{d,s}=\Lambda(\nu) ,
    \]
    so that \eqref{gamma:symbol-condition} holds in every direction, and $\kappa_\nu=\Lambda(\nu)=\kappa_{d,s}$. Hence \eqref{gamma:1d-optimal} gives \eqref{gamma:md-m1}.

    {\em Step $6$ (minimisers in the Euclidean case).} Let $\anor\cdot$ be the Euclidean norm, and let $\mathcal B\in\mathcal O(\nu)$, $\e\in(0,1)$ and $v\in X^{\mathcal B}$ satisfy $\mathcal F^{\mathcal B}_\e(v)=m^d_{k+s}$. Note that $m^d_{k+s}<+\infty$, since $G^1_\e(w)<+\infty$ for every smooth $w\in X^1$. We use the notation of Steps~3 and~4. By \eqref{gamma:symbol} and Lemma~\ref{Lemma:symbol}(iii),
    \[
    \Phi(\zeta_{m,\theta})=2C_s\kappa_{d,s}\labs{\zeta_{m,\theta}}^{2s}=2C_s\kappa_{d,s}\big(4\pi^2\labs m^2+\theta^2\big)^s .
    \]
    The weight of the coefficient $\labs{\widehat\phi(m,\theta)}^2$ in \eqref{gamma:Fourier-d} therefore exceeds $\kappa_{d,s}$ times its weight in \eqref{gamma:Fourier-slices} by
    \[
    \Delta(m,\theta):=2C_s\kappa_{d,s}\Big(\big(4\pi^2\labs m^2+\theta^2\big)^s-\labs\theta^{2s}\Big),
    \]
    which vanishes for $m=0$ and is strictly positive for $m\ne0$ and every $\theta\in\R$. All the quantities involved are finite: $I(\phi)$ by \eqref{gamma:HS-drop}, and the left-hand side of \eqref{gamma:Fourier-slices} by Step~4. Subtracting $\kappa_{d,s}$ times \eqref{gamma:Fourier-slices} from \eqref{gamma:Fourier-d}, we obtain
    \begin{equation}\label{gamma:excess}
        I(\phi)=\kappa_{d,s}\int_P\int_\R\int_\R\frac{\labs{\phi_y(t)-\phi_y(\tau)}^2}{\labs{t-\tau}^{1+2s}}\,dt\,d\tau\,d\H(y)+E(\phi),
    \end{equation}
    where
    \[
    E(\phi):=\frac1{2\pi}\sum_{m\ne0}\int_\R\Delta(m,\theta)\,\labs{\widehat\phi(m,\theta)}^2d\theta\ \ge\ 0 .
    \]
    By Step~4, $v_{y,\nu}\in X^1$ and $v^{(k)}_{y,\nu}=\phi_y$ for $\H$-almost every $y\in P$. Hence, by \eqref{gamma:HS-drop}, \eqref{gamma:excess} and Fubini's theorem for the potential term,
    \[
    \mathcal F^{\mathcal B}_\e(v)\ \ge\ \frac1\e\int_{Q^{\mathcal B}}W(v)\,dx+\e^{2(k+s)-1}I(\phi)
    =\int_PG^{\kappa_{d,s}}_\e(v_{y,\nu})\,d\H(y)+\e^{2(k+s)-1}E(\phi) .
    \]
    Since $\e<1$ and $\H(P)=1$, Step~1 and \eqref{gamma:md-m1} give $\int_PG^{\kappa_{d,s}}_\e(v_{y,\nu})\,d\H(y)\ge m^1_{k+s}(\kappa_{d,s})=m^d_{k+s}$. Therefore
    \[
    m^d_{k+s}=\mathcal F^{\mathcal B}_\e(v)\ \ge\ m^d_{k+s}+\e^{2(k+s)-1}E(\phi),
    \]
    and $E(\phi)=0$. Since $\Delta(m,\theta)>0$ for $m\ne0$, we get $\widehat\phi(m,\theta)=0$ for every $m\ne0$ and almost every $\theta\in\R$. For almost every $\theta$, the coefficients $\widehat\phi(m,\theta)$ are the Fourier coefficients of $y\mapsto\widetilde\phi(y,\theta)$ on $P$; hence, this function is almost everywhere constant in $y$, equal to $\widehat\phi(0,\theta)$. By the injectivity of the Fourier transform on $\elle2(\R)$, there is a null set $N\subset P$ such that $\phi_y=\phi_{y'}$ almost everywhere in $\R$ for all $y,y'\in P\setminus N$.

    It remains to integrate $k$ times. For $y,y'\in P\setminus N$ outside a further null set, the function $v_{y,\nu}-v_{y',\nu}\in H^k_{\rm loc}(\R)$ has a vanishing $k$-th derivative, so that it is a polynomial of degree less than $k$; since it vanishes for $t\ge\frac12$, it vanishes identically. Fix such a $y_0$ with $v_{y_0,\nu}\in X^1$, and let $w:=v_{y_0,\nu}$. Then $v(y+t\nu)=w(t)$ for $\H$-almost every $y\in P$ and almost every $t\in\R$, that is, $v(x)=w(x\cdot\nu)$ for almost every $x\in V^{\mathcal B}$; by the periodicity of $v$ in $x_1,\dots,x_{d-1}$, the same holds for almost every $x\in\R^d$.
\end{proof}

The behaviour of $m^d_{k+s}$ as $s\to0^+$ and as $s\to1^-$ requires a normalisation, since the Gagliardo seminorm degenerates at both endpoints. Setting $\semin gs^2:=\int_{\R^d}\int_{\R^d}\labs{g(x)-g(y)}^2\labs{x-y}^{-(d+2s)}dx\,dy$, $K_{1,d}:=\frac{\H(\Sd)}{2d}$, and $K_{2,d}:=\H(\Sd)$ for $g\in C^\infty_c(\R^d)$ one has
\[
\lim_{s\to0^+}s\,\semin gs^2=K_{2,d}\norma g{\elle2(\R^d)}^2,
\qquad
\lim_{s\to1^-}(1-s)\,\semin gs^2=K_{1,d}\norma{\nabla g}{\elle2(\R^d)}^2
\]
(see \cite{MazShap02} and \cite{BBM01}, respectively). Accordingly, we multiply the seminorm by
\begin{equation}\label{gamma:Pds}
    P_d(s):=\frac{s(1-s)}{(1-s)K_{2,d}+sK_{1,d}} ,
\end{equation}
which is asymptotic to $s/K_{2,d}$ as $s\to0^+$ and to $(1-s)/K_{1,d}$ as $s\to1^-$. In dimension one, $P_1(s)=\frac{s(1-s)}{2-s}$ has the same asymptotics as the factor $\frac{s(1-s)}{2^{1-s}}$ used in \cite[(3) and Proposition 16]{Solci-higherorder}; for $d\ge2$, a multiple of $\frac{s(1-s)}{2^{1-s}}$ would not suffice, since $K_{1,d}\ne K_{2,d}/2$.

For $s\in(0,1)$, we denote by $m^d_k(s)$ the value of the cell formula \eqref{gamma:psi} when the seminorm in \eqref{gamma:Fnu} is multiplied by $P_d(s)$. Since multiplying the kernel $\labs z^{-(d+2s)}$ by a constant $\lambda>0$ amounts to replacing the Euclidean norm with the norm $\lambda^{-1/(d+2s)}\labs\cdot$, Theorem~\ref{Theo:Gammalimit} shows that $m^d_k(s)$ is the surface tension of the $\Gamma$-limit of the functionals \eqref{intro:def:functional} with the seminorm multiplied by $P_d(s)$.

\begin{cor}[The limits $s\to0^+$ and $s\to1^-$]\label{Cor:endpoints}
    Let $\anor\cdot$ be the Euclidean norm, and assume moreover that there are $\gamma_W,\eta_W>0$ such that $W(z)\le\gamma_W(\labs z-1)^2$ whenever $\labs{\labs z-1}\le\eta_W$. Then, for every $s\in(0,1)$,
    \begin{equation}\label{gamma:endpoints-formula}
        m^d_k(s)=R_d(s)^{\frac1{2(k+s)}}\Big(\frac{s(1-s)}{2^{1-s}}\Big)^{\frac1{2(k+s)}}m^1_{k+s},
        \qquad
        R_d(s):=\frac{2^{1-s}\kappa_{d,s}}{(1-s)K_{2,d}+sK_{1,d}} ,
    \end{equation}
    where $R_d$ is continuous and positive on $[0,1]$, and $R_d(0)=R_d(1)=1$. Consequently,
    \begin{equation}\label{gamma:endpoints}
        \lim_{s\to0^+}m^d_k(s)=m_k,
        \qquad
        \lim_{s\to1^-}m^d_k(s)=m_{k+1},
    \end{equation}
    where
    \[
    m_k:=\inf\Big\{\int_\R\big(W(v)+(v^{(k)})^2\big)\,dt\ :\ v\in H^k_{\rm loc}(\R),\ \lim_{t\to\pm\infty}v(t)=\pm1\Big\}\ .
    \]
    
\end{cor}
The constant $m_k$ is the surface tension of the local problem of order $k$ \cite{BDS-higherorder}.

\begin{proof}
    Multiplying the seminorm by $\lambda>0$ amounts to replacing the Euclidean norm with the norm $\lambda^{-1/(d+2s)}\labs\cdot$, for which $\Lambda(\zeta)=\lambda\kappa_{d,s}\labs\zeta^{2s}$ holds by the definition of $\Lambda$ and Lemma~\ref{Lemma:symbol}(iii); hence $\kappa_\nu=\lambda\kappa_{d,s}$ holds by Lemma~\ref{Lemma:symbol}(ii), and \eqref{gamma:symbol-condition} holds for every $\nu$, as in Step~5 of the proof of Proposition~\ref{Prop:1d-reduction}. Proposition~\ref{Prop:1d-reduction} with $\lambda=P_d(s)$ gives $m^d_k(s)=(P_d(s)\kappa_{d,s})^{1/(2(k+s))}m^1_{k+s}$, which is \eqref{gamma:endpoints-formula}. By the closed form in Lemma~\ref{Lemma:symbol}(iii), $s\mapsto\kappa_{d,s}$ is continuous and positive on $[0,1]$; moreover, since $\H(\Sd)=2\pi^{d/2}/\Gamma(\frac d2)$,
    \[
    \kappa_{d,0}=\frac{\pi^{d/2}}{\Gamma(\frac d2)}=\frac{K_{2,d}}2,
    \qquad
    \kappa_{d,1}=\frac{\pi^{\frac{d-1}2}\,\Gamma(\frac32)}{\Gamma(\frac d2+1)}=\frac{\pi^{d/2}}{2\,\Gamma(\frac d2+1)}=\frac{\H(\Sd)}{2d}=K_{1,d} ,
    \]
    so that $R_d(0)=2\kappa_{d,0}/K_{2,d}=1$ and $R_d(1)=\kappa_{d,1}/K_{1,d}=1$. By \eqref{gamma:1d-homogeneity}, $\big(\frac{s(1-s)}{2^{1-s}}\big)^{1/(2(k+s))}m^1_{k+s}$ is the infimum of $\int_\R W(w)\,dt+\frac{s(1-s)}{2^{1-s}}\int_\R\int_\R\labs{w^{(k)}(t)-w^{(k)}(\tau)}^2\labs{t-\tau}^{-1-2s}dt\,d\tau$ over the profiles $w$ that are equal to $\pm1$ outside a bounded interval. By \cite[Proposition 14]{Solci-higherorder}, applied to the potential $\frac{2^{1-s}}{s(1-s)}W$ as in \cite[(62)]{Solci-higherorder}, the infimum does not change if the competitors are only required to have limits $\pm1$ at $\pm\infty$, so that it is the constant $m_k(s)$ of \cite[(3)]{Solci-higherorder}. The potential $W$ satisfies the assumptions (H1) and (H2) of \cite{Solci-higherorder}, the first by \ref{HP2:W quadratic} and the second by the additional assumption in the statement, as well as the growth condition $W(z)\ge c_1\labs z^2-c_2$ of \cite[Section 7]{Solci-higherorder}, again by \ref{HP2:W quadratic}. Hence \cite[Proposition 16]{Solci-higherorder} gives $m_k(s)\to m_k$ as $s\to0^+$ and $m_k(s)\to m_{k+1}$ as $s\to1^-$, where $m_k$ is defined as in the statement, which is \cite[(63)]{Solci-higherorder}. Since $R_d(s)^{1/(2(k+s))}\to1$ at both endpoints, \eqref{gamma:endpoints} follows.
\end{proof}

\begin{remark}[General norms]\label{Rmk:1d-anisotropic}
    (i) By Lemma~\ref{Lemma:symbol}(iv),(v), $C_{\anor\cdot}^{-(d+2s)}\kappa_{d,s}\le\underline\kappa_\nu\le\kappa_\nu\le c_{\anor\cdot}^{-(d+2s)}\kappa_{d,s}$, so that the ratio of the two bounds in \eqref{gamma:1d-bounds} does not exceed $(C_{\anor\cdot}/c_{\anor\cdot})^{\frac{d+2s}{2(k+s)}}$, uniformly in $\nu$.

    (ii) Condition \eqref{gamma:symbol-condition} holds if $s\ge\frac12$ and $\anor\cdot$ is invariant under the reflection $R_\nu z:=z-2(z\cdot\nu)\nu$ across $\Pi_\nu$. Indeed, $\Lambda$ is then convex, since $\zeta\mapsto\labs{\omega\cdot\zeta}^{2s}$ is convex for $2s\ge1$; and $\Lambda\circ R_\nu=\Lambda$, by the substitution $\omega\mapsto R_\nu\omega$, so that $\Lambda(\nu-\zeta')=\Lambda(-\nu+\zeta')=\Lambda(R_\nu(\nu+\zeta'))=\Lambda(\nu+\zeta')$ for $\zeta'\in\Pi_\nu$, and $\Lambda(\nu)\le\frac12\Lambda(\nu+\zeta')+\frac12\Lambda(\nu-\zeta')=\Lambda(\nu+\zeta')$. For instance, if $\anor\cdot$ is an $\ell^p$ norm, $1\le p\le\infty$, and $s\ge\frac12$, then $\psi(e_i)=\kappa_{e_i}^{1/(2(k+s))}m^1_{k+s}$ for $i\in\{1, \ldots, d\}$, and one-dimensional profiles are optimal in the coordinate directions, in the sense of \eqref{gamma:1d-optimal}. For $s<\frac12$ the convexity argument is not available, and we do not know in which generality \eqref{gamma:symbol-condition} holds; when it fails, we do not know which of the two bounds in \eqref{gamma:1d-bounds} is sharp.

    (iii) The lower bound in \eqref{gamma:1d-bounds} cannot be obtained from the slicing formula \eqref{slicing:seminorm} by keeping only the slices in the direction $\nu$. Formula \eqref{slicing:seminorm} expresses the seminorm as an integral over $\xi\in\Sd$, with respect to $\H$, of the one-dimensional seminorms of the slices in the direction $\xi$, with density $\frac12\anor\xi^{-(d+2s)}$; the factor $\frac12$ accounts for the fact that $\xi$ and $-\xi$ produce the same slices. Since $\H(\{\pm\nu\})=0$, the identity carries no information on the slices in the single direction $\nu$, and the density $\anor\nu^{-(d+2s)}$ is unrelated to the best constant in \eqref{gamma:1d-slicing}. In the Euclidean case, for instance, the density is $\frac12$ in every direction, that is, $1$ after identifying $\xi$ with $-\xi$, whereas the largest constant $c$ such that \eqref{gamma:1d-slicing} holds with $c$ in place of $\underline\kappa_\nu$ for all $\mathcal B$, $\e$ and $v$ is $\kappa_{d,s}$: \eqref{gamma:1d-slicing} holds with $\underline\kappa_\nu=\kappa_{d,s}$ by Step~5 of the proof of Proposition~\ref{Prop:1d-reduction}, and it fails for every $c>\kappa_{d,s}$ when tested on $v(x)=w(x\cdot\nu)$ with $w\in X^1$ smooth, for which $\mathcal F^{\mathcal B}_\e(v)=G^{\kappa_{d,s}}_\e(w)<G^c_\e(w)$ by Step~2, the seminorm of $w^{(k)}$ being positive. The value of $\kappa_{d,s}$ depends strongly on $d$. For $d\ge2$, the map $s\mapsto\kappa_{d,s}$ is strictly decreasing on $[0,1]$: by the closed form in Lemma~\ref{Lemma:symbol}(iii), the derivative in $s$ of $\log\kappa_{d,s}$ is $(\log\Gamma)'(\frac12+s)-(\log\Gamma)'(\frac d2+s)$, which is negative because $\log\Gamma$ is strictly convex on $(0,+\infty)$ and $\frac d2>\frac12$; moreover, $\kappa_{d,0}=\frac d2\,\mathcal L^d(B_1)$ and $\kappa_{d,1}=\frac12\,\mathcal L^d(B_1)$. Hence $\kappa_{d,s}>1$ for every $s\in[0,1]$ if $2\le d\le10$, and $\kappa_{d,s}<1$ for every $s\in[0,1]$ if $d\ge18$: the density bounds the best constant neither from above nor from below. This is why the lower bound of Proposition~\ref{Prop:psi-bounds} below is derived from \eqref{gamma:1d-slicing}.
    
\end{remark}

\begin{prop}\label{Prop:psi-bounds}
    $0<\inf_{\Sd}\psi\le\sup_{\Sd}\psi<+\infty$.
\end{prop}
\begin{proof}
    \emph{Upper bound.} Fix $\mathcal B\in\mathcal O(\nu)$, fix $\e\in(0,\frac14)$ and test \eqref{gamma:psi} with $v:=w^\nu*\theta_\e$, where $w^\nu$ is the interface introduced before \eqref{def:convkernel} and $\theta_\e$ is the mollifier of \eqref{def:convkernel}. Since $\e<\frac14$ we have $v=w^\nu=\pm1$ on $\{\pm x\cdot\nu\ge\e\}$, so that $v\in X^{\mathcal B}$; moreover, $v$ depends on $x$ only through $x\cdot\nu$, and
    \begin{equation}\label{gamma:psi-test}
        \labs{\Der jv}\leq C_\theta\,\e^{-j}\ \ (j\ge1),\qquad
        \Der jv=0\ \text{ and }\ W(v)=0\ \text{ outside the slab }T_\e:=\{\labs{x\cdot\nu}<\e\} .
    \end{equation}
    Since $\mathcal L^d(Q^{\mathcal B}\cap T_\e)=\mathcal L^d(V^{\mathcal B}\cap T_\e)=2\e$, the potential term of \eqref{gamma:Fnu} is bounded by
    $\frac1\e\int_{Q^{\mathcal B}}W(v)\,dx\le\frac1\e\big(\max_{[-1,1]}W\big)\,2\e=2\max_{[-1,1]}W$.
    For the seminorm term, we use $\anor z\ge c_{\anor\cdot}\labs z$ together with the two bounds
    $\labs{\Der kv(x)-\Der kv(y)}\le C_\theta\e^{-k-1}\labs{x-y}$ and $\labs{\Der kv(x)-\Der kv(y)}\le 2C_\theta\e^{-k}$, both consequences of \eqref{gamma:psi-test}, which give
    \[
    \int_{\R^d}\frac{\labs{\Der kv(x)-\Der kv(y)}^2}{\anor{x-y}^{d+2s}}dy
    \leq \frac{C_\theta^2}{\e^{2k}}\int_{\R^d}\frac{\min\{\labs{z}^2\e^{-2},4\}}{\anor z^{d+2s}}dz
    \leq 4\,C_\theta^2\,\Mts\,\e^{-2k-2s} ,
    \]
    where we substituted $w=z/\e$ and used $\min\{\labs w^2,4\}\le4\big(1\wedge\labs w^2\big)$ together with \eqref{def:Mts}. By \eqref{gamma:psi-test}, the integrand vanishes unless $x\in T_\e$ or $y\in T_\e$. The contribution of $x\in V^{\mathcal B}\cap T_\e$ is bounded by $2\e$ times the previous quantity. For the contribution of $x\in V^{\mathcal B}\setminus T_\e$, $y\in T_\e$, we exchange the roles of $x$ and $y$ and use the $\nu_i$-periodicity of the integrand $(x,y)\mapsto\labs{\Der kv(x)-\Der kv(y)}^2\anor{x-y}^{-(d+2s)}$ in both variables: decomposing $T_\e$ into the translates $(V^{\mathcal B}\cap T_\e)+\sum_im_i\nu_i$, $m\in\Z^{d-1}$, and translating back, this contribution equals $\int_{V^{\mathcal B}\cap T_\e}\int_{\R^d\setminus T_\e}\labs{\Der kv(y)}^2\anor{x-y}^{-(d+2s)}dx\,dy$, which is again bounded by $2\e$ times the previous quantity. Hence, the seminorm term of \eqref{gamma:Fnu} is bounded by
    $\e^{2(k+s)-1}\cdot 4\e\cdot 4C_\theta^2\Mts\e^{-2k-2s}=16\,C_\theta^2\Mts$.
    Altogether, $\psi(\nu)\le\mathcal F^{\mathcal B}_\e(v)\le 2\max_{[-1,1]}W+16C_\theta^2\Mts$, a bound which does not depend on $\nu$ nor on $\mathcal B$.
    
    \emph{Lower bound.} Fix $\mathcal B\in\mathcal O(\nu)$, $\e\in(0,1)$ and $v\in X^{\mathcal B}$; we show that $\mathcal F^{\mathcal B}_\e(v)\ge\lambda_0\,c_{L3}$, with $c_{L3}$ the constant of Lemma~\ref{Lemma:L3} and $\lambda_0\in(0,1]$ defined in \eqref{gamma:lambda0} below, which is a bound independent of $\e$, of $v$, of $\nu$ and of $\mathcal B$, and therefore survives the infimum in \eqref{gamma:psi}.

    {\em Step $1$ (slicing in the direction $\nu$).} We section the prism $V^{\mathcal B}$ by the lines of direction $\nu$. Every such line meets $V^{\mathcal B}$ in the whole of $\R$ or not at all, and the lines that do meet it are parameterised by $y\in P:=\Pi_\nu\cap V^{\mathcal B}$, a $(d-1)$-dimensional unit cube, so that $\H(P)=1$.  By Proposition~\ref{Prop:1d-reduction}, inequality \eqref{gamma:1d-slicing} holds. Since $\anor\nu\ge c_{\anor\cdot}$, Lemma~\ref{Lemma:symbol}(v) gives $\underline\kappa_\nu\ge C_{\anor\cdot}^{-(d+2s)}\kappa_{d,s}\ge\lambda_0\anor\nu^{-(d+2s)}$, where
    \begin{equation}\label{gamma:lambda0}
        \lambda_0:=\min\Big\{1,\ \kappa_{d,s}\Big(\frac{c_{\anor\cdot}}{C_{\anor\cdot}}\Big)^{d+2s}\Big\} ;
    \end{equation}
    since moreover $\lambda_0\le1$, we obtain
    \begin{equation}\label{gamma:psi-lower-slice}
        \mathcal F^{\mathcal B}_\e(v) \geq \lambda_0\int_{P}\bigg(\frac1\e\int_{\R}W\big(v_{y,\nu}\big)dt
        +\frac{\e^{2(k+s)-1}}{\anor\nu^{(d+2s)}}\int_\R\int_\R\frac{\labs{v^{(k)}_{y,\nu}(t)-v^{(k)}_{y,\nu}(\tau)}^2}{\labs{t-\tau}^{1+2s}}dt\,d\tau\bigg)d\H(y) ,
    \end{equation}
    where we used that the potential term of \eqref{gamma:Fnu} is computed on the unit cell $Q^{\mathcal B}=V^{\mathcal B}\cap S^{\mathcal B}_1$, on which $v$ is not $\pm1$, while outside $S^{\mathcal B}_1$ one has $W(v)=W(\pm1)=0$, so that no potential is lost in replacing $Q^{\mathcal B}$ by the whole line.

    {\em Step $2$ (identification of the sliced energy).} By \eqref{interp:sliced-fractional} the sliced kernel of $J(z)=\anor z^{-(d+2s)}$ in the direction $\nu$ is $J^\nu(t)=\anor\nu^{-(d+2s)}\labs t^{-1-2s}$, and $\e^{2k-1}J^\nu_\e(t)=\e^{2(k+s)-1}\anor\nu^{-(d+2s)}\labs t^{-1-2s}$; comparing with \eqref{interp:energies1d}, the square bracket in \eqref{gamma:psi-lower-slice} is exactly the one-dimensional energy $F^{\nu}_\e\big(v_{y,\nu};\R\big)$ associated with that kernel. Since $c_{\anor\cdot}\le\anor\nu\le C_{\anor\cdot}$ for $\labs\nu=1$, the constants $\gamma_J,\delta_J,c_J$ of \ref{J2} for $J^\nu$ may be chosen uniformly in $\nu$, as in Example~\ref{Ex:anisotropic-fractional}, and the same is therefore true of $c_{L3}$.

    {\em Step $3$ (every section performs a transition).} Let $y\in P$. Since $v\in X^{\mathcal B}$ we have $v=1$ on $\{x\cdot\nu\ge\frac12\}$ and $v=-1$ on $\{x\cdot\nu\le-\frac12\}$, hence
    \[v_{y,\nu}(t)=-1\ \text{ for }t\le-\tfrac12,\qquad v_{y,\nu}(t)=1\ \text{ for }t\ge\tfrac12 .\]
    In particular $v_{y,\nu}$ is continuous, being in $H^{k+s}_{\rm loc}(\R)$ with $k\ge1$, and it takes both the values $-\frac12$ and $\frac12$. Let $\tau:=\min\{t:v_{y,\nu}(t)=\frac12\}$, and $\sigma:=\max\{t<\tau:v_{y,\nu}(t)=-\frac12\}$, which exist and satisfy $-\frac12\le\sigma<\tau\le\frac12$. By construction $\labs{v_{y,\nu}(\sigma)}=\labs{v_{y,\nu}(\tau)}=\frac12$, $\labs{v_{y,\nu}(\tau)-v_{y,\nu}(\sigma)}=1\ge\frac12$, and $\labs{v_{y,\nu}}\le\frac12$ on $(\sigma,\tau)$, since $v_{y,\nu}$ takes neither the value $\frac12$ before $\tau$ nor the value $-\frac12$ after $\sigma$. These are precisely the hypotheses of Lemma~\ref{Lemma:L3}, which therefore gives
    \[F^{\nu}_\e\big(v_{y,\nu};\R\big)\ \geq\ F^{\nu}_\e\big(v_{y,\nu};(\sigma-R\e,\tau+R\e)\big)\ \geq\ c_{L3} .\]

    {\em Conclusion.} Inserting the last inequality into \eqref{gamma:psi-lower-slice}, we obtain $\mathcal F^{\mathcal B}_\e(v)\ge\lambda_0c_{L3}\H(P)=\lambda_0c_{L3}$, whence $\psi(\nu)\ge\lambda_0c_{L3}>0$ uniformly in $\nu$.
\end{proof}

We now prove that $\psi$ is continuous, which is needed to conclude the proof of Theorem~\ref{Theo:Gammalimsup}. The mechanism is a comparison of the kernel with its rotations.

\begin{lemma}[Rotations of the kernel]\label{Lemma:kernel-rotation}
    For $R\in SO(d)$, set
    \[
    \eta(R):=\sup_{z\in\R^d\setminus\{0\}}\left|\frac{\anor z^{d+2s}}{\anor{Rz}^{d+2s}}-1\right| .
    \]
    Then there is a constant $C_*=C_*(d,s,\anor\cdot)$ with the following property: if $R\in SO(d)$ satisfies $\norm{R-\mathrm{Id}}\le\lambda:=c_{\anor\cdot}/(2C_{\anor\cdot})$, where $\norm\cdot$ is the operator norm induced by the Euclidean norm, then
    \[\eta(R)\le C_*\norm{R-\mathrm{Id}}\qquad\text{and}\qquad\eta(R^{-1})\le C_*\norm{R-\mathrm{Id}} .\]
\end{lemma}
\begin{proof}
    Both $z\mapsto\anor z$ and $z\mapsto\anor{Rz}$ are positively $1$-homogeneous, so the supremum may be computed on $\{\labs z=1\}$. Since $\anor\cdot$ is a norm,
    \[\big|\anor{Rz}-\anor z\big|\le\anor{Rz-z}\le C_{\anor\cdot}\labs{Rz-z}\le C_{\anor\cdot}\norm{R-\mathrm{Id}}\qquad\text{for }\labs z=1 .\]
    On $\{\labs z=1\}$ we have $c_{\anor\cdot}\le\anor z\le C_{\anor\cdot}$, and if $\norm{R-\mathrm{Id}}\le\lambda$, the previous inequality gives
    \[
    \frac{c_{\anor\cdot}}2\ \leq\ \anor{Rz}\ \leq\ C_{\anor\cdot}\qquad\text{for }\labs z=1 .
    \]
    Both $\anor z$ and $\anor{Rz}$ therefore belong to the interval $\big[\frac{c_{\anor\cdot}}2,C_{\anor\cdot}\big]$. The map $a\mapsto a^{d+2s}$ is Lipschitz continuous on that interval, with Lipschitz constant
    \[
    \max_{\frac{c_{\anor\cdot}}2\le a\le C_{\anor\cdot}}(d+2s)\,a^{d+2s-1}=(d+2s)\,C_{\anor\cdot}^{d+2s-1} .
    \]
    Hence, we obtain, for every $z$ with $\labs z=1$,
    \[
    \big|\anor z^{d+2s}-\anor{Rz}^{d+2s}\big|
    \ \leq\ (d+2s)\,C_{\anor\cdot}^{d+2s-1}\,\big|\anor z-\anor{Rz}\big|
    \ \leq\ (d+2s)\,C_{\anor\cdot}^{d+2s}\,\norm{R-\mathrm{Id}} .
    \]
    Dividing by $\anor{Rz}^{d+2s}\ge(c_{\anor\cdot}/2)^{d+2s}$ gives the first estimate, with $C_*:=2^{d+2s}(d+2s)C_{\anor\cdot}^{d+2s}c_{\anor\cdot}^{-(d+2s)}$. As for the second, $R^{-1}\in SO(d)$ and
    \[\norm{R^{-1}-\mathrm{Id}}=\norm{R^{-1}(\mathrm{Id}-R)}=\norm{\mathrm{Id}-R}=\norm{R-\mathrm{Id}} ,\]
    because $R^{-1}$ is an isometry for the Euclidean norm; hence $R^{-1}$ satisfies the same smallness assumption as $R$, and the first estimate applied to $R^{-1}$ gives $\eta(R^{-1})\le C_*\norm{R^{-1}-\mathrm{Id}}=C_*\norm{R-\mathrm{Id}}$.
\end{proof}

\begin{prop}[Continuity of the surface tension]\label{Prop:psi-continuity}
    The function $\psi$ defined in \eqref{gamma:psi} is Lipschitz continuous on $\Sd$.
\end{prop}
\begin{proof}
    Let $\nu,\nu'\in\Sd$, $\nu'\ne\pm\nu$, and let $R\in SO(d)$ be the rotation that acts as the rotation by the angle between $\nu$ and $\nu'$ in the plane they span and as the identity on the orthogonal complement of that plane, so that $R\nu=\nu'$ and $\norm{R-\mathrm{Id}}\le C_0\labs{\nu-\nu'}$ with $C_0$ absolute (indeed $\norm{R-\mathrm{Id}}=2\sin(\vartheta/2)=\labs{\nu-\nu'}$, $\vartheta$ being the angle, so that $C_0=1$). If $\nu'=-\nu$ we take any $R\in SO(d)$ with $R\nu=\nu'$; this case falls under the trivial alternative discussed next, since $\labs{\nu-\nu'}=2$.

    We may assume that
    \begin{equation}\label{gamma:psi-cont-small}
        \norm{R-\mathrm{Id}}\le\lambda:=\frac{c_{\anor\cdot}}{2C_{\anor\cdot}} ,
    \end{equation}
    which is the smallness assumption of Lemma~\ref{Lemma:kernel-rotation}. Indeed, if instead $\norm{R-\mathrm{Id}}>\lambda$, then $\labs{\nu-\nu'}\ge\norm{R-\mathrm{Id}}/C_0>\lambda/C_0$, and the desired Lipschitz bound is then trivially true, because
    \[\labs{\psi(\nu)-\psi(\nu')}\leq\sup_{\Sd}\psi\leq\frac{C_0\sup_{\Sd}\psi}{\lambda}\labs{\nu-\nu'} ,\]
    where $\sup_{\Sd}\psi<+\infty$ by Proposition~\ref{Prop:psi-bounds}. So only the case \eqref{gamma:psi-cont-small} has to be discussed, at the price of taking the larger of the two Lipschitz constants at the end.

    Fix $\e\in(0,1)$, $\mathcal B=(\nu_1,\dots,\nu_d)\in\mathcal O(\nu)$ and $v\in X^{\mathcal B}$, and set
    \[\mathcal B':=R\mathcal B=(R\nu_1,\dots,R\nu_d),\qquad v':=v\circ R^{-1} .\]

\smallskip
    {\em Step $1$. $\mathcal B'\in\mathcal O(\nu')$ and $v'\in X^{\mathcal B'}$.} The first assertion holds because $R$ is orthogonal and $R\nu_d=\nu'$. As for the second, $v'\in H^{k+s}_{\rm loc}(\R^d)$; for $i\le d-1$,
    $v'(x+R\nu_i)=v(R^{-1}x+\nu_i)=v(R^{-1}x)=v'(x)$ for almost every $x$, so $v'$ is $R\nu_i$-periodic; and $\pm x\cdot\nu'\ge\frac12$ is equivalent to $\pm R^{-1}x\cdot\nu\ge\frac12$, so that $v'(x)=v(R^{-1}x)=\pm1$ there. Note also that $Q^{\mathcal B'}=R\,Q^{\mathcal B}$ and $V^{\mathcal B'}=R\,V^{\mathcal B}$.

\smallskip
    {\em Step $2$ (the energy changes only through the kernel).} We first note how the $k$-th derivative transforms. Assume  that $v$ is smooth. Since $R^{-1}$ is linear, for every $w\in\R^d$
    \[
    \partial_w v'(x)=\lim_{h\to0}\frac{v\big(R^{-1}x+hR^{-1}w\big)-v\big(R^{-1}x\big)}{h}=\big(\partial_{R^{-1}w}v\big)\big(R^{-1}x\big) ,
    \]
    that is, differentiating $v'$ in the direction $w$ amounts to differentiating $v$ in the direction $R^{-1}w$ at the point $R^{-1}x$. Iterating this identity $k$ times, and recalling that $\Der kv[w_1,\dots,w_k]=\partial_{w_1}\cdots\partial_{w_k}v$,
    \[
    \Der kv'(x)[w_1,\dots,w_k]=\Der kv\big(R^{-1}x\big)\big[R^{-1}w_1,\dots,R^{-1}w_k\big]
    \qquad\text{for all }w_1,\dots,w_k\in\R^d ;
    \]
    evaluating at $Rx$ in place of $x$ gives
    \begin{equation}\label{gamma:rot-derivative}
        \Der kv'(Rx)[w_1,\dots,w_k]=\Der kv(x)\big[R^{-1}w_1,\dots,R^{-1}w_k\big]
        \qquad\text{for all }w_1,\dots,w_k\in\R^d ;
    \end{equation}
    that is, denoting by $R^{\otimes k}$ the action of the orthogonal group on $k$-tensors introduced in the notation,
    \begin{equation}\label{gamma:rot-derivative-tensor}
        \Der kv'(Rx)=R^{\otimes k}\,\Der kv(x) .
    \end{equation} For a general $v\in H^{k+s}_{\rm loc}(\R^d)$, identity \eqref{gamma:rot-derivative} holds for almost every $x$: it suffices to test the weak derivatives of $v'$ against $\varphi\in C^\infty_c(\R^d)$ and to perform the change of variables $x\mapsto Rx$, which turns the test function $\varphi$ into $\varphi\circ R$ and reduces the identity to the definition of the weak derivatives of $v$.

    Consequently, since the Hilbert--Schmidt norm satisfies $\labs{R^{\otimes k}T}=\labs T$ for every $k$-tensor $T$ and every $R\in O(d)$, that is, since it is orthogonally invariant,
    \[\labs{\Der kv'(Rx)-\Der kv'(Ry)}=\labs{\Der kv(x)-\Der kv(y)}\qquad\text{for almost every }x,y ,\]
    and the changes of variables $x\mapsto Rx$, $y\mapsto Ry$, which have a unit Jacobian and map $Q^{\mathcal B}$ onto $Q^{\mathcal B'}$, $V^{\mathcal B}$ onto $V^{\mathcal B'}$, and $\R^d$ onto itself, give
    \[
    \mathcal F^{\mathcal B'}_\e(v')=\frac1\e\int_{Q^{\mathcal B}}W(v)\,dx
    +\e^{2(k+s)-1}\int_{V^{\mathcal B}}\int_{\R^d}\frac{\labs{\Der kv(x)-\Der kv(y)}^2}{\anor{R(x-y)}^{d+2s}}\,dx\,dy .
    \]
    This is exactly \eqref{gamma:Fnu} with the kernel $\anor\cdot^{-(d+2s)}$ replaced by $\anor{R\,\cdot}^{-(d+2s)}$: the rotation is felt by the kernel alone.

    Only the orthogonal invariance of the Hilbert--Schmidt norm has been used in this step. For a norm on $k$-tensors that is not orthogonally invariant, one has $\labs{R^{\otimes k}T}\le(1+\zeta(R))\labs T$, with $\zeta(R)\to0$ as $R\to\mathrm{Id}$, and the argument below goes through with $1+\eta(R)$ replaced by $(1+\eta(R))(1+\zeta(R))^2$.

\smallskip
    {\em Conclusion.} Write $\mathcal F^{\mathcal B}_\e(v)=\frac1\e\int_{Q^{\mathcal B}}W(v)dx+\mathcal G^{\mathcal B}_\e(v)$, where $\mathcal G^{\mathcal B}_\e$ denotes the second, nonlocal term of \eqref{gamma:Fnu}. By Lemma~\ref{Lemma:kernel-rotation}, and \eqref{gamma:psi-cont-small}, $\anor{Rz}^{-(d+2s)}\le(1+\eta(R))\anor z^{-(d+2s)}$ for every $z\ne0$, so that the last equality in Step 2 gives
    \begin{equation}\label{gamma:psi-cont-sharp}
        \mathcal F^{\mathcal B'}_\e(v')\leq\frac1\e\int_{Q^{\mathcal B}}W(v)\,dx+\big(1+\eta(R)\big)\mathcal G^{\mathcal B}_\e(v)
        =\mathcal F^{\mathcal B}_\e(v)+\eta(R)\,\mathcal G^{\mathcal B}_\e(v) .
    \end{equation}
    The potential term is not perturbed, and the loss only affects the nonlocal term. Since $\mathcal G^{\mathcal B}_\e(v)\le\mathcal F^{\mathcal B}_\e(v)$, we deduce in particular
    \[\psi(\nu')\leq\mathcal F^{\mathcal B'}_\e(v')\leq\big(1+\eta(R)\big)\,\mathcal F^{\mathcal B}_\e(v) .\]
    Taking the infimum over $\e\in(0,1)$, $\mathcal B\in\mathcal O(\nu)$ and $v\in X^{\mathcal B}$ we obtain
    \begin{equation}\label{gamma:psi-cont-one-sided}
        \psi(\nu')\leq\big(1+\eta(R)\big)\psi(\nu) .
    \end{equation}
    The rotation $R^{-1}$ satisfies $R^{-1}\nu'=\nu$ and $\norm{R^{-1}-\mathrm{Id}}=\norm{R-\mathrm{Id}}$; hence, \eqref{gamma:psi-cont-small} as well. Exchanging the roles of $\nu$ and $\nu'$, the same argument therefore gives
    \begin{equation}\label{gamma:psi-cont-one-sided-bis}
        \psi(\nu)\leq\big(1+\eta(R^{-1})\big)\psi(\nu') .
    \end{equation}

    We now combine the two. Set $S:=\sup_{\Sd}\psi$, which is finite by Proposition~\ref{Prop:psi-bounds}. Subtracting $\psi(\nu)$ from \eqref{gamma:psi-cont-one-sided} and $\psi(\nu')$ from \eqref{gamma:psi-cont-one-sided-bis}, and using $\psi\le S$ on the right-hand sides,
    \[
    \psi(\nu')-\psi(\nu)\ \leq\ \eta(R)\,\psi(\nu)\ \leq\ \eta(R)\,S ,
    \qquad
    \psi(\nu)-\psi(\nu')\ \leq\ \eta(R^{-1})\,\psi(\nu')\ \leq\ \eta(R^{-1})\,S ,
    \]
    so that $\labs{\psi(\nu)-\psi(\nu')}\le\max\{\eta(R),\eta(R^{-1})\}\,S$. Finally, both $\eta(R)$ and $\eta(R^{-1})$ are bounded by $C_*\norm{R-\mathrm{Id}}$ by Lemma~\ref{Lemma:kernel-rotation}, and $\norm{R-\mathrm{Id}}\le C_0\labs{\nu-\nu'}$ by the choice of $R$, whence
    \[\labs{\psi(\nu)-\psi(\nu')}\ \leq\ C_*\,C_0\,S\,\labs{\nu-\nu'} . \qedhere\]
\end{proof}

\subsection{The \texorpdfstring{$\Gamma$}{Gamma}-liminf inequality}

The proof of the $\Gamma$-Liminf result relies on a blow-up procedure (see \cite{FMu,BMS}). To do so, it is necessary to show that the contribution of the long-range interactions to the Gagliardo seminorm can be controlled by an infinitesimal term. This requires a combination of Theorem \ref{Theo:Modification} and Lemma~\ref{Lemma:GLiminf:2} below.

\begin{theo}[$\Gamma$-liminf]\label{Theo:Gammaliminf}
Let $W$ satisfy \ref{HP1:W wells} and \ref{HP2:W quadratic}--\ref{HP2:W decreasing}. Let $\Omega\subset\R^d$ be open and bounded and let $\{u_\e\}_\e$ be a sequence in $\Hks$ such that $u_\e\to u$ in $\elleom2$ and
    $
    \liminf_{\e\to0^+} F_\e(u_\e;\Omega)<+\infty$.
    Then $u\in\BVom$ and
    \[
    \liminf_{\e\to0^+} F_\e(u_\e;\Omega)\geq \int_{S_u}\psi(\nu_u)\,d\H .
    \]
\end{theo}

\begin{lemma}\label{Lemma:GLiminf:1}
    Let $0<\e<\delta<\frac13$, let $C_\delta=Q_{1+\delta}\setminus Q_{1-\delta}$ and let $\tilde u_\e=w^{e_d}\ast \theta_\e$. Then
    \[\e^{2k+2s-1}\semin{\tilde u_\e}{k+s}^{2}(C_\delta)\leq \kappa_2\delta\]
    for some constant $\kappa_2$ independent of $\e$ and $\delta$.
\end{lemma}

\begin{proof}
Since every derivative of $\tilde u_\e$ vanishes for $\labs{x_d}>\e$ by \eqref{Convolution:zerograd}, and in particular on $\hat C^{2\e}_\delta$, we split the integral accordingly: 
for every $\sigma > 0$, we define $C_{\delta}^{\sigma} := C_{\delta} \cap \{|x_{d}| < \sigma\}$
and
$\hat{C}_{\delta}^{\sigma} := C_{\delta} \cap \{|x_{d}| \ge \sigma\}$. Then
\[
    C_{\delta} \times C_{\delta} \subset (C_{\delta}^{2\e} \times C_{\delta}^{2\e}) \cup (C_{\delta}^{\e} \times \hat{C}_{\delta}^{2\e}) \cup (\hat{C}_{\delta}^{2\e} \times C_{\delta}^{\e}) \cup (\hat{C}_{\delta}^{\e} \times \hat{C}_{\delta}^{\e}).
\]

\begin{figure}[H]
\centering
\begin{tikzpicture}[scale=1.5]
    \def\L{1.5}
    \def\d{0.5}
    \def\tikze{0.25}

    \coordinate (OutBL) at (-\L-\d, -\L-\d);
    \coordinate (OutTR) at (\L+\d, \L+\d);

    \coordinate (InBL) at (-\L+\d, -\L+\d);
    \coordinate (InTR) at (\L-\d, \L-\d);

    \fill[gray!15, even odd rule] 
        (OutBL) rectangle (OutTR)
        (InBL) rectangle (InTR);
    \begin{scope}
        \clip (-\L-\d-0.1, -2*\tikze) rectangle (\L+\d+0.1, 2*\tikze);
        \fill[orange!20, even odd rule] 
            (OutBL) rectangle (OutTR)
            (InBL) rectangle (InTR);
    \end{scope}

    \begin{scope}
        \clip (-\L-\d-0.1, -\tikze) rectangle (\L+\d+0.1, \tikze);
        \fill[orange!50, even odd rule] 
            (OutBL) rectangle (OutTR)
            (InBL) rectangle (InTR);
    \end{scope}

    \draw[thick] (OutBL) rectangle (OutTR);
    \draw[thick] (InBL) rectangle (InTR);
    \draw[dashed, thin, black!60] (-\L,-\L) rectangle (\L,\L);

    \draw[dashed, red, thick] (-\L-\d-0.5, 2*\tikze) -- (\L+\d+0.5, 2*\tikze) node[right] {$x_d = 2\e$};
    \draw[dashed, red, thick] (-\L-\d-0.5, \tikze) -- (\L+\d+0.5, \tikze) node[right] {$x_d = \e$};
    \draw[dashed, red, thick] (-\L-\d-0.5, -\tikze) -- (\L+\d+0.5, -\tikze) node[right] {$x_d = -\e$};    
    \draw[dashed, red, thick] (-\L-\d-0.5, -2*\tikze) -- (\L+\d+0.5, -2*\tikze) node[right] {$x_d = -2\e$};

    \node[black!70] at (0, \L+\d/2) {$\hat{C}_\delta^{2\e}$ ($\Der{\ell} \tilde{u}_\e=0$)};

    \draw[|<->|] (-\L+\d, \L+0.2) -- (-\L-\d, \L+0.2) node[midway, above] {$2\delta$};

    \node[black!50] at (-0.5, -0.5) {$Q_1$};

    \draw[->, thick] (-2.5, -2) -- (-2.5, -1.5) node[midway, left] {$e_d$};
\end{tikzpicture}
\caption{The decomposition of the shell $C_\delta$: the slabs $C^{\e}_\delta\subset C^{2\e}_\delta$ and the sets $\hat C^{2\e}_\delta\subset\hat C^{\e}_\delta$, on which all the derivatives of $\tilde u_\e$ vanish.}\label{Fig:shell}
\end{figure}
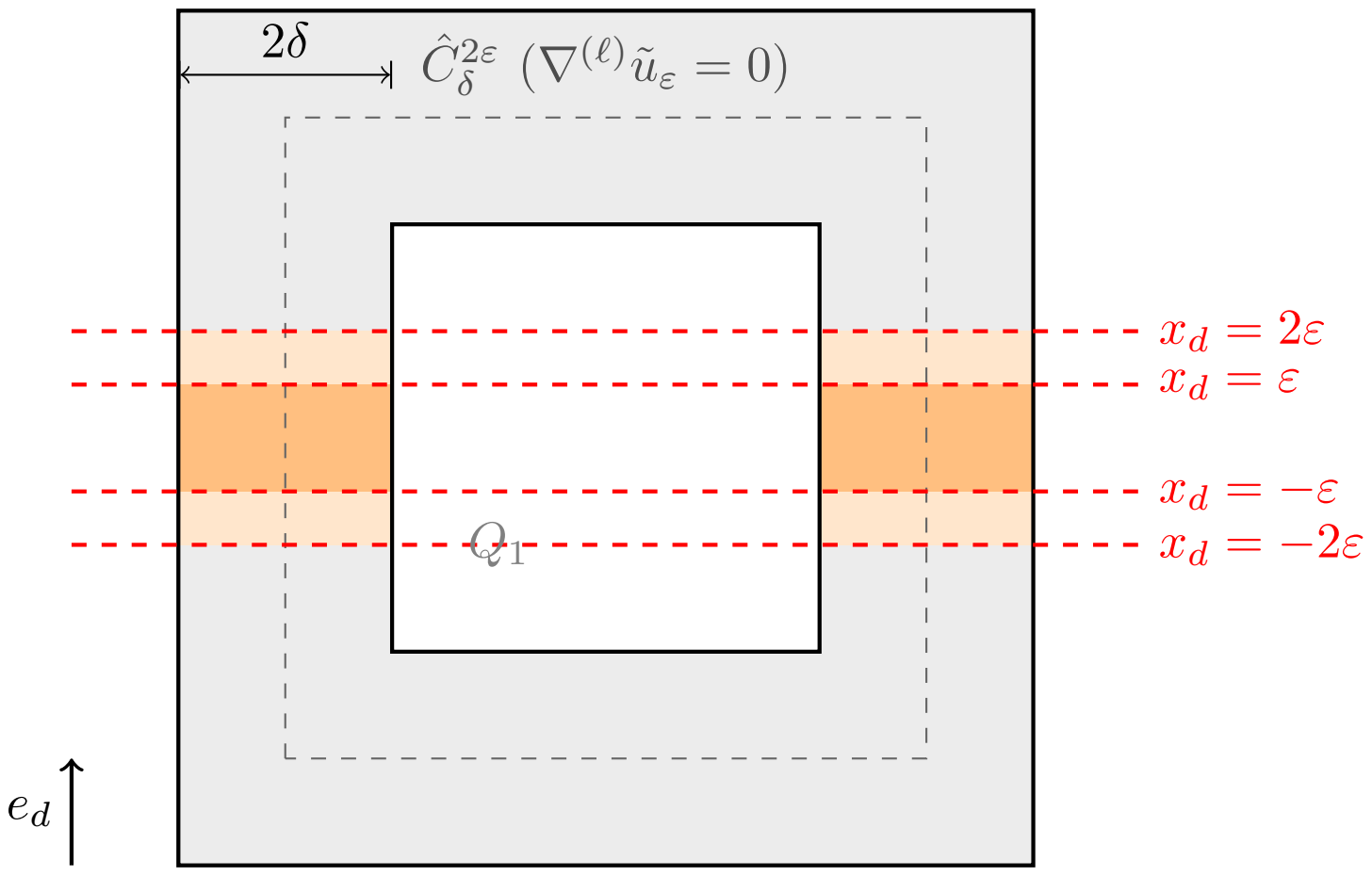

Which leads to
\begin{equation}\label{eq:lemma 1liminf:partiz}
    \semin{\tilde u_\e}{k+s}^{2}(C_\delta) \leq 
    \semin{\tilde u_\e}{k+s}^{2}(C_{\delta}^{2\e}) + 
    2\semin{\tilde u_\e}{k+s}^{2}(C_{\delta}^{\e}, \hat{C}_{\delta}^{2\e}) +
    \semin{\tilde u_\e}{k+s}^{2}(\hat{C}_{\delta}^{\e}).
\end{equation}
By \eqref{Convolution:zerograd}, we have $\Der k\tilde{u}_{\e} = 0$ on $\hat{C}_{\delta}^{\e}$ (up to a null set), which implies
\begin{equation}
    \semin{\tilde u_\e}{k+s}^{2}(\hat{C}_{\delta}^{\e}) = 0.
\end{equation}
We now estimate the first term on the right-hand side of \eqref{eq:lemma 1liminf:partiz}. 
We know that $\norma{\Der{k}\tilde u_\e}{\elle\infty}\leq {C_\theta}{\e^{-k}}$ and $
\norma{\Der{k+1}\tilde u_\e}{\elle\infty}\leq {C_\theta}{\e^{-k-1}}$ by \eqref{Convolution:uniform}.
Thus
\begin{eqnarray*}
|\Der{k} \tilde{u}_{\e}(x) - \Der{k} \tilde{u}_{\e}(y)|^{2}&\leq& \frac{C_\theta^2}{\e^{2k+2}}\labs{x-y}^2\ =\ \frac{C_\theta^2}{\e^{2k}}\Big|\frac{x-y}{\e}\Big|^2\\
|\Der{k} \tilde{u}_{\e}(x) - \Der{k} \tilde{u}_{\e}(y)|^{2}&\leq&
\frac{4C_\theta^2}{\e^{2k}}
\end{eqnarray*}
for all $x,y\in\R^d$.
 Setting $c_1:=4C_\theta^2$, it follows that
\[
    |\Der{k} \tilde{u}_{\e}(x) - \Der{k} \tilde{u}_{\e}(y)|^{2} \leq \frac{c_1}{\e^{2k}} \Big( 1 \wedge \left| \frac{x-y}{\e} \right|^{2} \Big)
\]
for every $x, y \in \R^{d}$. Thus
\begin{equation} \label{eqlemmaliminf1:2}
    \begin{aligned}
        \semin{\tilde u_\e}{k+s}^{2}(C_{\delta}^{2\e}) 
        &\leq \frac{c_1}{\e^{2k}} \int_{C_{\delta}^{2\e}} \int_{C_{\delta}^{2\e}} 
        \frac{1}{\anor{x-y}^{d+2s}} \bigg( 1 \wedge \left| \frac{x-y}{\e} \right|^{2} \bigg) \, dx \, dy \\
        &\leq\frac{c_1}{\e^{2k+2s}} \int_{C_{\delta}^{2\e}}\int_{\R^d}\frac{1\wedge\labs{z}^2}{\anor{z}^{d+2s}}\,dz\,dy\ 
        \leq\ \frac{c_1 \Mts}{\e^{2k+2s}} \mathcal{L}^{d}(C_{\delta}^{2\e})
    \end{aligned}
\end{equation}
Next, we study the second term on the right-hand side of \eqref{eq:lemma 1liminf:partiz}. Since $\Der k\tilde{u}_{\e} = 0$ on $\hat{C}_{\delta}^{2\e}$ by \eqref{Convolution:zerograd}, $\e^k \labs{\Der{k} \tilde{u}_{\e}}\leq C_\theta$ by \eqref{Convolution:uniform}, and $\labs{x-y}\ge\e$ for $x\in\hat C^{2\e}_\delta$, $y\in C^\e_\delta$, we have, with $c_2:=C_\theta^2$,
\begin{equation}\label{eqlemmaliminf1:3}
    \begin{aligned}
        \semin{\tilde{u}_{\e}}{k+s}^2( C_{\delta}^{\e}, \hat{C}_{\delta}^{2\e}) 
        &= \int_{C_{\delta}^{\e}} \bigg( \int_{\hat{C}_{\delta}^{2\e}} \frac{1}{\anor{x-y}^{d+2s}} \, dx \bigg) |\Der{k} \tilde{u}_{\e}(y)|^{2} \, dy \\
        &\leq \frac{c_2}{\e^{2k+2s}}  \mathcal{L}^{d}(C_{\delta}^{\e}) \int_{\mathbb{R}^{d} \setminus B_{1}(0)} \anor z^{-(d+2s)} \, dz \\
        &\leq \frac{c_2}{\e^{2k+2s}}\Mts  \mathcal{L}^{d}(C_{\delta}^{\e}), 
    \end{aligned}
\end{equation}
where we used again the change of variables $z = (x-y)/\e$. Now, note that
for every $\rho>0$ one has $\mathcal L^d\big(Q_\rho\cap\{\labs{x_d}<2\e\}\big)=\rho^{d-1}m(\rho)$ with $m(\rho):=\min\{4\e,\rho\}$, so that
\[
\mathcal{L}^{d}(C_{\delta}^{2\e})=(1+\delta)^{d-1}m(1+\delta)-(1-\delta)^{d-1}m(1-\delta) .
\]
Since $\rho\mapsto\rho^{-1}m(\rho)$ is non-increasing, we have $m(1-\delta)\ge\frac{1-\delta}{1+\delta}m(1+\delta)$, and therefore, by the mean-value theorem and by $m(1+\delta)\le4\e$,
\[
\mathcal{L}^{d}(C_{\delta}^{2\e})\le\frac{(1+\delta)^{d}-(1-\delta)^{d}}{1+\delta}\,m(1+\delta)\le 8d\big(\tfrac43\big)^{d-2}\e\delta=:c_d\,\e\delta ,
\]
and a fortiori $\mathcal L^d(C^{\e}_\delta)\le\mathcal L^d(C^{2\e}_\delta)\le c_d\,\e\delta$. This,
together with \eqref{eqlemmaliminf1:2} and \eqref{eqlemmaliminf1:3}, implies
\[\e^{2k+2s-1}\semin{\tilde u_\e}{k+s}^{2}(C_\delta)\leq \e^{2k+2s-1} \frac{c_1+2c_2}{\e^{2k+2s}}\Mts c_d\,\delta\e\leq \kappa_2\delta,\]
concluding  the proof.
\end{proof}

The following lemma shows that, for an admissible profile $u\in X^\nu$ which coincides with the mollified interface $w^\nu*\theta_\e$ near $\partial Q^\nu_1$, which is exactly what Theorem~\ref{Theo:Modification} provides, the interactions between the unit cell $Q^\nu_1$ and the rest of the prism $V^\nu$ are negligible; equivalently, the energy carried by the Gagliardo seminorm concentrates near the transition.

\begin{lemma}\label{Lemma:GLiminf:2}
Let $0<\e<\delta<\frac13$, let $C_\delta=Q_{1+\delta}\setminus Q_{1-\delta}$ and let $u\in X^{e_d}$ be such that $u=\tilde u_\e$ on $Q_1^{e_d}\setminus Q_{1-\delta}^{e_d}$, where $\tilde u_\e=w^{e_d}\ast \theta_\e$. Then
    \begin{eqnarray}
    \label{eq:lemma2liminf}
        &&\hskip-2cm\e^{2k+2s-1}\semin{ u}{k+s}^{2}(V^{e_d},\R^d)-\e^{2k+2s-1}\semin{ u}{k+s}^{2}(Q_1^{e_d})\\ \nonumber
        &&\leq \kappa_2\delta+ \Big(\kappa_3\omega_1\Big(\frac{2\e}\delta\Big)+\kappa_4\omega_1(\e)\Big)\e^{2k-1}\int_{Q_1^{e_d}}\labs{\Der{k}u}^2dx ,
   \end{eqnarray}
    where $\kappa_2$ is the constant appearing in Lemma~{\rm\ref{Lemma:GLiminf:1}} and $\omega_1$ is the function defined in \eqref{def:omega1}.
    Moreover, $\kappa_3$ and $\kappa_4$ only depend on $d$.
\end{lemma}

\begin{proof}
For simplicity, we omit the superscript $e_d$ in the notation for $Q^{e_d}_\rho$, $\hat{Q}_{\rho}^{e_d}$, $S_{\rho}^{e_d}$, $\hat{S}_{\rho}^{e_d}$, $V^{e_d}$, $X^{e_d}$, $w^{e_d}$, and the subscript $\rho$ when $\rho=1$. We first note where $\Der ku$ vanishes. Since $u\in X$, $u=\pm1$ on $\hat S$. On $Q\setminus Q_{1-\delta}$, we have $u=\tilde u_\e$, which depends on $x_d$ only and equals $\pm1$ for $\pm x_d>\e$, so that $\Der ku=0$ on $(Q\setminus Q_{1-\delta})\setminus\{\labs{x_d}\le\e\}$; by periodicity, the same holds on $(S\setminus Q_{1-\delta})\setminus\{\labs{x_d}\le\e\}$, since every point of $S\setminus Q_{1-\delta}$ is a $\Z^{d-1}$-translate of a point of $Q\setminus Q_{1-\delta}$ with the same $x_d$. As $\e<\delta<\frac{1-\delta}2$, we conclude that
\begin{equation}\label{eq:6.9}
    \Der ku=0\text{ a.e.~on }\hat S_{1-\delta},\qquad\text{and}\qquad \Der ku=0 \text{ a.e.~on }Q\setminus(Q\cap S_{1-\delta}) .
\end{equation}
Note that the support of $\Der ku$ in $Q$ is contained in $Q\cap S_{1-\delta}$, which is larger than $Q_{1-\delta}$: on $Q\setminus Q_{1-\delta}$ the function $\tilde u_\e$ does have a non-trivial $k$-th derivative on the thin slab $\{\labs{x_d}\le\e\}$.

We now decompose $(V\times\R^d)\setminus(Q\times Q)=\big((V\setminus Q)\times\R^d\big)\cup(Q\times\hat S)\cup\big(Q\times(S\setminus Q)\big)$. On $(V\setminus Q)\times\R^d$ we have $x\in V\setminus Q\subset\hat S$; hence, $\Der ku(x)=0$, and the integrand reduces to $\labs{\Der ku(y)}^2\anor{x-y}^{-(d+2s)}$, which by \eqref{eq:6.9} vanishes unless $y\in S_{1-\delta}$; on $Q\times\hat S$ we have $\Der ku(y)=0$, and by \eqref{eq:6.9} the integrand vanishes unless $x\in Q\cap S_{1-\delta}$. Renaming the variables, we obtain
\begin{equation} \label{eq:6.10}
\begin{aligned}
    \semin{ u}{k+s}^{2}(V,\R^d)-\semin{ u}{k+s}^{2}(Q) 
    &\le \int_{\hat{S}} \bigg( \int_{Q\cap S_{1-\delta}} \frac{1}{\anor{x-y}^{d+2s}} |\Der{k} u(x)|^{2} dx \bigg) dy \\
    &\quad +\int_{V \setminus Q} \bigg( \int_{S_{1-\delta}} \frac{1}{\anor{x-y}^{d+2s}} |\Der{k} u(x)|^{2} dx \bigg) dy \\
    &\quad + \int_{Q} \bigg( \int_{S \setminus Q} \frac{1}{\anor{x-y}^{d+2s}} |\Der{k} u(x) - \Der{k} u(y)|^{2} dx \bigg) dy .
\end{aligned}
\end{equation}
Since $Q_\rho=\{x:\labs{x\cdot\nu_i}<\rho/2\ \text{for all }i\}$ has side $\rho$, the distance between $S_{1-\delta}$ and $\hat S$ equals $\delta/2$, as does the distance between $Q_{1-\delta}$ and $\R^d\setminus Q_1$, and the distance between $Q_1\setminus Q_{1-\delta}$ and $\R^d\setminus Q_{1+\delta}$. Accordingly, Lemma~\ref{Lemma:energy-distant-sets} is applied below with $\delta/2$ in place of $\delta$, which is why the modulus $\omega_1$ is evaluated at $2\e/\delta$.

We now estimate the first term on the right-hand side of \eqref{eq:6.10}. By Lemma~\ref{Lemma:energy-distant-sets}, applied to the sets $Q\cap S_{1-\delta}$ and $\hat S$, and by \eqref{eq:6.9}, which gives $\Der{k} u=0$ in $\hat{S}$, we have
\begin{equation} \label{eq:6.11}
    \int_{\hat{S}} \bigg( \int_{Q\cap S_{1-\delta}} \frac{1}{\anor{x-y}^{d+2s}} |\Der{k} u(x)|^{2} dx \bigg) dy 
    \le \e^{-2s}\omega_{1}\left(2\frac{\e}{\delta}\right) \int_{Q} |\Der{k} u(x)|^{2} dx.
\end{equation}
To estimate the second term on the right-hand side of \eqref{eq:6.10}, we identify $\mathbb{Z}^{d}$ with $\mathbb{Z}^{d-1} \times \mathbb{Z}$ so that for $\alpha = (\alpha_{1}, \dots, \alpha_{d-1}) \in \mathbb{Z}^{d-1}$ and $\beta \in \mathbb{Z}$ we have $(\alpha, \beta) = (\alpha_{1}, \dots, \alpha_{d-1}, \beta) \in \mathbb{Z}^{d}$. Write
\[
    S \setminus Q_{3} = \bigcup_{\alpha \in \mathbb{Z}^{d-1}, |\alpha|_{\infty} \ge 2} ((\alpha, 0) + Q), \quad V = \bigcup_{\beta \in \mathbb{Z}} ((0, \beta) + Q),
\]
where $|\alpha|_{\infty} := \max \{|\alpha_{1}|, \dots, |\alpha_{d-1}|\}$ (equalities up to $\mathcal L^d$-null sets). Then
\begin{equation} \label{eq:6.12}
\begin{aligned}
    &\int_{V \setminus Q} \bigg( \int_{S_{1-\delta}} \frac{1}{\anor{x-y}^{d+2s}} |\Der{k} u(x)|^{2} dx \bigg) dy \\
    &\le \int_{V \setminus Q} \bigg( \int_{S_{1-\delta} \cap Q_{3}} \frac{1}{\anor{x-y}^{d+2s}} |\Der{k} u(x)|^{2} dx \bigg) dy \\
    &\quad + \sum_{\alpha \in \mathbb{Z}^{d-1}, |\alpha|_{\infty} \ge 2} \sum_{\beta \in \mathbb{Z}} \int_{(0, \beta) + Q} \bigg( \int_{(\alpha, 0) + Q} \frac{1}{\anor{x-y}^{d+2s}} |\Der{k} u(x)|^{2} dx \bigg) dy.
\end{aligned}
\end{equation}
Here the two indices refer to two different variables: $\alpha\in\Z^{d-1}$ indexes the cubes covering the $x$-domain $S_{1-\delta}\setminus Q_3$, whose vertical index is $0$ because $S_{1-\delta}\subset S$, while $\beta\in\Z$ indexes the cubes covering the $y$-domain $V\setminus Q$, which is a vertical stack. The index $\beta=0$ may be included at no cost, the integrand being non-negative.
By Lemma~\ref{Lemma:energy-distant-sets} (the distance between $V\setminus Q\subset\hat S$ and $S_{1-\delta}$ being $\delta/2$) and because $\Der{k} u=0$ in $V \setminus Q$, we have
\[
    \int_{V \setminus Q} \bigg( \int_{S_{1-\delta} \cap Q_{3}} \frac{1}{\anor{x-y}^{d+2s}} |\Der{k} u(x)|^{2} dx \bigg) dy 
    \le \e^{-2s} \omega_{1}\left(2\frac{\e}{\delta}\right) \int_{S_{1-\delta} \cap Q_{3}} |\Der{k} u(x)|^{2} dx.
\]
To estimate the second term on the right-hand side of \eqref{eq:6.12}, we use the change of variables $\zeta = x-y$ and observe that for $x \in (\alpha, 0) + Q$ and $y \in (0, \beta) + Q$ we have $\zeta \in (\alpha, -\beta) + Q_{2}$. Therefore, using the periodicity of $u \in X$, we obtain
\[
\begin{aligned}
    &\int_{(0, \beta) + Q} \bigg( \int_{(\alpha, 0) + Q} \frac{1}{\anor{x-y}^{d+2s}} |\Der{k} u(x)|^{2} dx \bigg) dy \\
    &\ = \int_{(\alpha, 0) + Q} |\Der{k} u(x)|^{2} \bigg( \int_{(0, \beta) + Q} \frac{1}{\anor{x-y}^{d+2s}} dy \bigg) dx \\
    &\le \int_{Q} |\Der{k} u(x)|^{2} dx \int_{(\alpha, -\beta) + Q_{2}} \frac{1}{\anor{\zeta}^{d+2s}} d\zeta.
\end{aligned}
\]
Hence,
\[
\begin{aligned}
    &\sum_{\alpha \in \mathbb{Z}^{d-1}, |\alpha|_{\infty} \ge 2} \sum_{\beta \in \mathbb{Z}}  \int_{(0, \beta) + Q} \bigg( \int_{(\alpha, 0) + Q} \frac{1}{\anor{x-y}^{d+2s}} |\Der{k} u(x)|^{2} dx \bigg) dy \\
    &\le \int_{Q} |\Der{k} u(x)|^{2} dx \sum_{\alpha \in \mathbb{Z}^{d-1}, |\alpha|_{\infty} \ge 2} \sum_{\beta \in \mathbb{Z}} \int_{(\alpha, -\beta) + Q_{2}} \frac{1}{\anor{\zeta}^{d+2s}} d\zeta \\
    &\le 2^{d} \int_{Q} |\Der{k} u(x)|^{2} dx \int_{\hat{Q}_{2}} \frac{1}{\anor{\zeta}^{d+2s}} d\zeta.
\end{aligned}
\]
In the last inequality, we used the fact that each point of $\hat{Q}_{2}$ belongs to at most $2^{d}$ cubes of the form $(\alpha, -\beta) + Q_{2}$. After the change of variables $\zeta = \e z$, we obtain (see \eqref{proof:distant:tail}, and note that $\hat Q_2\subset\R^d\setminus B_1(0)$)
\[
    \int_{\hat{Q}_{2}} \frac{1}{\anor{\zeta}^{d+2s}} d\zeta \le \e^{-2s}\int_{\mathbb{R}^{d} \setminus B_{1/\e}(0)} \anor z^{-(d+2s)} dz \le \e^{-2s}\omega_{1}(\e).
\]
Combining the last five inequalities and using the periodicity of $u$, from \eqref{eq:6.12} we obtain
\begin{equation} \label{eq:6.13}
    \int_{V \setminus Q} \bigg( \int_{S_{1-\delta}} \frac{1}{\anor{x-y}^{d+2s}} |\Der{k} u(x)|^{2} dx \bigg) dy
    \le 3^{d-1} \left( \omega_{1}\left(2\frac{\e}{\delta}\right) + 2^{d} \omega_{1}(\e) \right) \e^{-2s} \int_{Q} |\Der{k} u(x)|^{2} dx.
\end{equation}
Finally, to estimate the last term on the right-hand side of \eqref{eq:6.10}, we use the inclusion
\[
\begin{aligned}
    Q \times (S \setminus Q) &\subset (Q \times (S \setminus Q_{3})) \cup (Q_{1-\delta} \times (S \cap (Q_{3} \setminus Q_{1})) \\
    &\quad \cup ((Q_{1} \setminus Q_{1-\delta}) \times (Q_{1+\delta} \setminus Q_{1})) \cup ((Q_{1} \setminus Q_{1-\delta}) \times (S \cap (Q_{3} \setminus Q_{1+\delta})))
\end{aligned}
\]
and we write
\begin{equation} \label{eq:6.14}
\begin{aligned}
    &\int_{Q} \bigg( \int_{S \setminus Q} \frac{1}{\anor{x-y}^{d+2s}} |\Der{k} u(x) - \Der{k} u(y)|^{2} dx \bigg) dy \\
    &\le \int_{Q} \bigg( \int_{S \setminus Q_{3}} \frac{1}{\anor{x-y}^{d+2s}} |\Der{k} u(x) - \Der{k} u(y)|^{2} dx \bigg) dy \\
    &\quad + \int_{Q_{1-\delta}} \bigg( \int_{S \cap (Q_{3} \setminus Q_{1})} \frac{1}{\anor{x-y}^{d+2s}} |\Der{k} u(x) - \Der{k} u(y)|^{2} dx \bigg) dy \\
    &\quad + \int_{Q_{1} \setminus Q_{1-\delta}} \bigg( \int_{Q_{1+\delta} \setminus Q_{1}} \frac{1}{\anor{x-y}^{d+2s}} |\Der{k} u(x) - \Der{k} u(y)|^{2} dx \bigg) dy \\
    &\quad + \int_{Q_{1} \setminus Q_{1-\delta}} \bigg( \int_{S \cap (Q_{3} \setminus Q_{1+\delta})} \frac{1}{\anor{x-y}^{d+2s}} |\Der{k} u(x) - \Der{k} u(y)|^{2} dx \bigg) dy.
\end{aligned}
\end{equation}
By Lemma~\ref{Lemma:energy-distant-sets} (the two pairs of sets being at distance $\delta/2$),
\begin{equation} \label{eq:6.15}
\begin{aligned}
    &\int_{Q_{1-\delta}} \bigg( \int_{S \cap (Q_{3} \setminus Q_{1})} \dots\,dx \bigg) dy + \int_{Q_{1} \setminus Q_{1-\delta}} \bigg( \int_{S \cap (Q_{3} \setminus Q_{1+\delta})} \dots\,dx \bigg) dy \\
    &\le\ 2 \e^{-2s} \omega_{1}\bigg(2\frac{\e}{\delta}\bigg) \int_{S \cap Q_{3}} |\Der{k} u(x)|^{2} dx\  =\ 2 \cdot 3^{d-1} \e^{-2s} \omega_{1}\left(2\frac{\e}{\delta}\right) \int_{Q} |\Der{k} u(x)|^{2} dx,
\end{aligned}
\end{equation}
where in the last equality we used the periodicity of $u$. On the other hand, $u=\tilde u_\e$ on $C_\delta=Q_{1+\delta}\setminus Q_{1-\delta}$: this holds on $Q_1\setminus Q_{1-\delta}$ by assumption, on $(Q_{1+\delta}\setminus Q_1)\cap S$ by periodicity (every such point is a $\Z^{d-1}$-translate of a point of $Q_1\setminus Q_{1-\delta}$ with the same $x_d$, and $\tilde u_\e$ depends on $x_d$ only), and on $(Q_{1+\delta}\setminus Q_1)\setminus S$ because there both $u$ and $\tilde u_\e$ equal $w$. Hence, by Lemma~\ref{Lemma:GLiminf:1},
\begin{equation} \label{eq:6.16}
    \int_{Q_{1} \setminus Q_{1-\delta}} \left( \int_{Q_{1+\delta} \setminus Q_{1}} \frac{1}{\anor{x-y}^{d+2s}} |\Der{k} u(x) - \Der{k} u(y)|^{2} dx \right) dy \le \e^{-(2k+2s-1)}\kappa_{2} \delta.
\end{equation}
It remains to study the first term on the right-hand side of \eqref{eq:6.14}. We have
\begin{equation} \label{eq:6.17}
\begin{aligned}
    &\int_{Q} \left( \int_{S \setminus Q_{3}} \frac{1}{\anor{x-y}^{d+2s}} |\Der{k} u(x) - \Der{k} u(y)|^{2} dx \right) dy \\
    &\qquad \le 2 \int_{Q} \left( \int_{S \setminus Q_{3}} \frac{1}{\anor{x-y}^{d+2s}} |\Der{k} u(x)|^{2} dx \right) dy\\&\hskip1cm + 2 \int_{Q} \left( \int_{S \setminus Q_{3}} \frac{1}{\anor{x-y}^{d+2s}} dx \right) |\Der{k} u(y)|^{2} dy.
\end{aligned}
\end{equation}
The first term is estimated exactly as the second term of \eqref{eq:6.12} (with $\beta=0$ only), and the second by $\labs{x-y}\ge1$ for $x\in S\setminus Q_3$, $y\in Q$, together with \eqref{proof:distant:tail}; we obtain
\begin{equation} \label{eq:6.20}
    \int_{Q} \Big( \int_{S \setminus Q_{3}} \frac{1}{\anor{x-y}^{d+2s}} |\Der{k} u(x) - \Der{k} u(y)|^{2} dx \Big) dy 
    \le (2^{d}+1) \e^{-2s} \omega_{1}(\e) \int_{Q} |\Der{k} u(x)|^{2} dx.
\end{equation}
The conclusion follows from \eqref{eq:6.10}, \eqref{eq:6.11}, \eqref{eq:6.13}, \eqref{eq:6.14}, \eqref{eq:6.15}, \eqref{eq:6.16}, and \eqref{eq:6.20}, after multiplication by $\e^{2k+2s-1}$, with $\kappa_3:=1+3^{d-1}+2\cdot3^{d-1}$ and $\kappa_4:=3^{d-1}2^d+2^d+1$.
\end{proof}

\begin{proof}[Proof of Theorem {\rm\ref{Theo:Gammaliminf}}]
    By Theorem~\ref{Theo:compactness} we already know that $u\in\BVom$. Let $\mu_\e$ be the non-negative Radon measure on $\Omega$ defined, for every Borel set $B\subset\Omega$, by
    \begin{equation}\label{gamma:liminf:measure}
        \mu_\e(B):=\frac1\e\int_BW(u_\e(x))\,dx+\e^{2(k+s)-1}\int_B\int_\Omega\frac{\labs{\Der ku_\e(x)-\Der ku_\e(y)}^2}{\anor{x-y}^{d+2s}}\,dx\,dy,
    \end{equation}
    so that $\mu_\e(\Omega)=F_\e(u_\e;\Omega)$. Since the latter is bounded along a subsequence by hypothesis, after extracting a further subsequence (not relabelled) we may assume that the $\liminf$ in the statement is a limit and that $\mu_\e\overset*\rightharpoonup\mu$ weakly$^*$ in the space of bounded Radon measures on $\Omega$. Let $g$ be the density of the absolutely continuous part of $\mu$ with respect to $\H\llcorner S_u$. The conclusion follows at once from
    \begin{equation}\label{gamma:liminf:blowup}
        g(x_0)\geq\psi(\nu_u(x_0))\qquad\text{for }\H\text{-almost every }x_0\in S_u.
    \end{equation}

    To prove \eqref{gamma:liminf:blowup}, fix $x_0\in S_u$ such that, setting $\nu:=\nu_u(x_0)$,
    \begin{equation}\label{gamma:liminf:blowup-point}
        \lim_{\rho\to0^+}\frac1{\rho^d}\int_{Q^\nu_\rho}\labs{u(x_0+x)-w^\nu(x)}\,dx=0,
        \qquad
        g(x_0)=\lim_{\rho\to0^+}\frac{\mu(x_0+\overline{Q^\nu_\rho})}{\rho^{d-1}}<+\infty;
    \end{equation}
    both properties hold for $\H$-almost every $x_0\in S_u$ (see e.g. \cite[Section 5.9, Theorem 3]{EvansGariepy}). Since $\mu_\e\overset*\rightharpoonup\mu$, a change of variables gives
    \[
    g(x_0)=\lim_{\rho\to0^+}\frac{\mu(x_0+\overline{Q^\nu_\rho})}{\rho^{d-1}}
    \geq\limsup_{\rho\to0^+}\limsup_{\e\to0^+}\frac{F_\e(u_\e;x_0+Q^\nu_\rho)}{\rho^{d-1}}
    =\limsup_{\rho\to0^+}\limsup_{\e\to0^+}F_{\e/\rho}(v_{\e,\rho};Q^\nu_1),
    \]
    where $v_{\e,\rho}(y):=u_\e(x_0+\rho y)$; here we used the scaling computation of Remark~\ref{Rmk:rescaling}. On the other hand, since $u_\e\to u$ in $\elleom2$, the first identity in \eqref{gamma:liminf:blowup-point} gives
    $\lim_{\rho\to0^+}\lim_{\e\to0^+}\int_{Q^\nu_1}\labs{v_{\e,\rho}(x)-w^\nu(x)}dx=0$.
    Since $\e/\rho\to0$ as $\e\to0^+$ for every fixed $\rho>0$, a diagonal argument produces $\rho_\e\to0^+$ such that, setting $\eta_\e:=\e/\rho_\e$ and $v_\e:=v_{\e,\rho_\e}$, we have $\eta_\e\to0^+$, $v_\e\to w^\nu$ in $\elle1(Q^\nu_1)$ and
    \begin{equation}\label{gamma:liminf:g-lower}
        g(x_0)\geq\limsup_{\e\to0^+}F_{\eta_\e}(v_\e;Q^\nu_1).
    \end{equation}
    The convergence holds in fact in $\elle2(Q^\nu_1)$: by \eqref{gamma:liminf:g-lower} and \ref{HP2:W quadratic}, $\alpha_W\int_{Q^\nu_1}(\labs{v_\e}-1)^2dx\le\int_{Q^\nu_1}W(v_\e)dx\le\eta_\e\,(g(x_0)+1)\to0$ for $\e$ small, so that $\labs{v_\e}\to1$ in $\elle2(Q^\nu_1)$, while $v_\e\to w^\nu$ in measure; since $\labs{v_\e-w^\nu}\le\labs{\labs{v_\e}-1}+\labs{\operatorname{sgn}(v_\e)-w^\nu}$ and the last function is bounded by $2$ and tends to $0$ in measure, we get $v_\e\to w^\nu$ in $\elle2(Q^\nu_1)$.

    We may now apply the modification result. By Theorem~\ref{Theo:Modification} (applied with $P:=Q^\nu_1\cap\Pi_\nu$, the mid-section of $Q^\nu_1$ orthogonal to $\nu$, which contains $0$, and with $\rho=1$, so that $P_\rho=Q^\nu_1$) there is $\delta_\nu>0$ such that for every $0<\delta<\delta_\nu$ there exists a sequence $\{z_\e\}\subset H^{k+s}_{\rm loc}(Q^\nu_1)\cap\elle2(Q^\nu_1)$ with $z_\e\to w^\nu$ in $\elle2(Q^\nu_1)$, $z_\e=w^\nu*\theta_{\eta_\e}$ on $Q^\nu_1\setminus Q^\nu_{1-\delta}$, and
    \begin{equation}\label{gamma:liminf:modif}
        \limsup_{\e\to0^+}F_{\eta_\e}(v_\e;Q^\nu_1)\geq\limsup_{\e\to0^+}F_{\eta_\e}(z_\e;Q^\nu_1)-\kappa_1\delta.
    \end{equation}
    We extend $z_\e$ to $\R^d$ by setting $z_\e(x)=\pm1$ for $\pm x\cdot\nu\ge\frac12$ and by $\nu_i$-periodicity, $i\in\{1, \ldots, d-1\}$; this is consistent, because on $Q^\nu_1\setminus Q^\nu_{1-\delta}$ the function $z_\e$ coincides with $w^\nu*\theta_{\eta_\e}$, which equals $\pm1$ for $\pm x\cdot\nu>\eta_\e$ and only depends on $x\cdot\nu$. Hence $z_\e\in X^\nu$ and Lemma~\ref{Lemma:GLiminf:2} applies and gives
    \begin{equation}\label{gamma:liminf:lemma63}
    \begin{split}
        \limsup_{\e\to0^+}F_{\eta_\e}(z_\e;Q^\nu_1)
        \geq{}&\limsup_{\e\to0^+}\Big(\frac1{\eta_\e}\int_{Q^\nu_1}W(z_\e)dx+\eta_\e^{2(k+s)-1}\semin{z_\e}{k+s}^2(V^\nu,\R^d)\Big)\\
        &-\kappa_2\delta-\limsup_{\e\to0^+}\Big(\kappa_3\omega_1\big(\tfrac{2\eta_\e}\delta\big)+\kappa_4\omega_1(\eta_\e)\Big)\,\eta_\e^{2k-1}\int_{Q^\nu_1}\abs{\Der kz_\e}^2dx.
    \end{split}
    \end{equation}
    By the definition \eqref{gamma:psi} of $\psi$, the first term on the right-hand side is bounded from below by $\psi(\nu)$ as soon as $\eta_\e<1$ (the basis $\mathcal B$ used in the blow-up is one of the admissible ones, and $\psi(\nu)$ is an infimum over all of them).

    As for the last term, we claim that
    \begin{equation}\label{gamma:liminf:Dk-bounded}
    \eta_\e^{2k-1}\int_{Q^\nu_1}\abs{\Der kz_\e}^2dx\leq C\qquad\text{for every }\e\text{ small enough},
    \end{equation}
    with $C$ independent of $\e$. Set $M_0:=\sup_\e F_{\eta_\e}(z_\e;Q^\nu_1)$, which is finite by \eqref{gamma:liminf:g-lower} and \eqref{gamma:liminf:modif}. We apply Theorem~\ref{Theo:interpolation} with $\ell=k$, $A=Q^\nu_1$ and $\Omega$ replaced by $Q^\nu_{1+\delta}$; for $\eta_\e$ small we have $(Q^\nu_1)^{c_k\eta_\e}\subset Q^\nu_{1+\delta}$, and the theorem gives
    \[
    \eta_\e^{2k-1}\int_{Q^\nu_1}\abs{\Der kz_\e}^2dx\leq C_{\rm int}\,F_{\eta_\e}(z_\e;Q^\nu_{1+\delta}) .
    \]
    It remains to bound the energy on $Q^\nu_{1+\delta}$ by that on $Q^\nu_1$. Since $z_\e=w^\nu*\theta_{\eta_\e}$ on $C_\delta=Q^\nu_{1+\delta}\setminus Q^\nu_{1-\delta}$ (see the proof of Lemma~\ref{Lemma:GLiminf:2}), the potential term on $Q^\nu_{1+\delta}\setminus Q^\nu_1$ is bounded by $\frac{M_W}{\eta_\e}\mathcal L^d\big((Q^\nu_{1+\delta}\setminus Q^\nu_1)\cap\{\abs{x\cdot\nu}<\eta_\e\}\big)\le M_Wc_d\delta$, with $c_d$ the constant in the proof of Lemma~\ref{Lemma:GLiminf:1}. For the seminorm, by \eqref{Split:Gagliardo:union},
    \[
    \semin{z_\e}{k+s}^2(Q^\nu_{1+\delta})\le\semin{z_\e}{k+s}^2(Q^\nu_1)+\semin{z_\e}{k+s}^2(C_\delta)+2\semin{z_\e}{k+s}^2(Q^\nu_{1-\delta},Q^\nu_{1+\delta}\setminus Q^\nu_1),
    \]
    where we used $\semin{z_\e}{k+s}^2(Q^\nu_1\setminus Q^\nu_{1-\delta},Q^\nu_{1+\delta}\setminus Q^\nu_1)\le\semin{z_\e}{k+s}^2(C_\delta)$. The second term is bounded by $\eta_\e^{-(2k+2s-1)}\kappa_2\delta$ by Lemma~\ref{Lemma:GLiminf:1}, and the third by Lemma~\ref{Lemma:energy-distant-sets} (the two sets being at distance $\delta/2$, and $\Der kz_\e=0$ on $Q^\nu_{1+\delta}\setminus Q^\nu_1$ outside $\{\abs{x\cdot\nu}\le\eta_\e\}$, where it is bounded by $C_\theta\eta_\e^{-k}$):
    \[
    2\semin{z_\e}{k+s}^2(Q^\nu_{1-\delta},Q^\nu_{1+\delta}\setminus Q^\nu_1)\le2\eta_\e^{-2s}\omega_1\Big(\frac{2\eta_\e}\delta\Big)\Big(\int_{Q^\nu_1}\abs{\Der kz_\e}^2dx+C_\theta^2c_d\delta\,\eta_\e^{1-2k}\Big).
    \]
    Altogether,
    \begin{multline*}
    \eta_\e^{2k-1}\int_{Q^\nu_1}\abs{\Der kz_\e}^2dx\leq C_{\rm int}\Big(M_0+M_Wc_d\delta+\kappa_2\delta+2C_\theta^2c_d\delta\,\omega_1\big(\tfrac{2\eta_\e}\delta\big)\Big)\\
    +2C_{\rm int}\,\omega_1\Big(\frac{2\eta_\e}\delta\Big)\eta_\e^{2k-1}\int_{Q^\nu_1}\abs{\Der kz_\e}^2dx ,
    \end{multline*}
    and since $\omega_1(2\eta_\e/\delta)\to0$ as $\e\to0^+$, for $\e$ small the last term can be absorbed into the left-hand side, which proves \eqref{gamma:liminf:Dk-bounded}.

    Since $\omega_1(t)\to0$ as $t\to0^+$, by \eqref{gamma:liminf:Dk-bounded} the last term in \eqref{gamma:liminf:lemma63} vanishes in the limit, and combining \eqref{gamma:liminf:g-lower}, \eqref{gamma:liminf:modif} and \eqref{gamma:liminf:lemma63} we obtain
    $g(x_0)\geq\psi(\nu)-\kappa_1\delta-\kappa_2\delta$ for every $0<\delta<\delta_\nu$.
    Letting $\delta\to0^+$ gives \eqref{gamma:liminf:blowup} and concludes the proof.
\end{proof}

\subsection{The \texorpdfstring{$\Gamma$}{Gamma}-limsup inequality}\label{Sec:limsup}

The proof of the $\Gamma$-limsup inequality is based on the approximation of sets of finite perimeter by polyhedral sets. One first constructs an almost optimal profile on a single flat face, by rescaling an almost optimal competitor for the cell problem \eqref{gamma:psi} and tiling the face by periodicity; one then glues the constructions relative to different faces by means of Theorem~\ref{Theo:Modification}, and one finally checks that the $(d-2)$-dimensional skeleton of the polyhedron carries an infinitesimal energy.

For $u\in\BVom$ we use the standard notation for the $\Gamma$-limsup:
\begin{equation}\label{limsup:F''}
    F''(u;\Omega):=\inf\Big\{\limsup_{\e\to0^+}F_\e(u_\e;\Omega)\ :\ u_\e\to u\text{ in }\elleom2\Big\}.
\end{equation}

\begin{theo}[$\Gamma$-limsup]\label{Theo:Gammalimsup}
    Let $W$ satisfy \ref{HP1:W wells} and \ref{HP2:W quadratic}--\ref{HP2:W decreasing}, and let $\Omega\subset\R^d$ be a bounded open set with Lipschitz boundary. For every $u\in\BVom$ we have
    \begin{equation}\label{limsup:main}
        F''(u;\Omega)\leq\int_{S_u}\psi(\nu_u)\,d\H.
    \end{equation}
\end{theo}

The proof requires the following three lemmata. The first one says that the $(d-2)$-dimensional skeleton of a polyhedral interface is energetically negligible, and can be read as a higher order version of \cite[Lemma 7.2]{DalFonLeo16}.

\begin{lemma}[Junctions]\label{Lemma:limsup-junction}
    Let $u\in BV_{\rm loc}(\R^d;\{-1,1\})$ and assume that there exists a bounded polyhedral set $\Sigma$ of dimension $d-1$ such that $S_u=\Sigma$. Let $\Sigma^{d-2}$ be the union of all the $(d-2)$-dimensional faces of $\Sigma$, let $\Lambda\subset\Sigma$ be a bounded polyhedral set of dimension $d-2$ with $\Lambda\supset\Sigma^{d-2}$ (for instance, $\Lambda=\Sigma^{d-2}$, or the $(d-2)$-skeleton of a polyhedral partition of the faces of $\Sigma$), let $(\Lambda)^\delta$ be its $\delta$-enlargement, and for every $\e>0$ let $u_\e:=u*\theta_\e$, with $\theta_\e$ the mollifier \eqref{def:convkernel}. Then there exist $\delta_\Sigma>0$ and $c_\Sigma>0$, depending on $\Sigma$ and on $\Lambda$, such that for every $0<\e<\delta<\delta_\Sigma$
    \begin{equation}\label{limsup:junction:measure}
    \mathcal L^d\big(\{x\in(\Lambda)^\delta:\operatorname{dist}(x,\Sigma)<2\e\}\big)\le c_\Sigma\,\e\,\delta\,\mathcal H^{d-2}(\Lambda)
    \end{equation}
    and
    \[
    \e^{2(k+s)-1}\semin{u_\e}{k+s}^2\big((\Lambda)^\delta\big)\leq c_1\,\delta\,\mathcal H^{d-2}(\Lambda) ,
    \]
    where $c_1=c_1(\Sigma,\Lambda,k,s,\anor\cdot,\theta)>0$ is independent of $\e$ and $\delta$.
\end{lemma}
\begin{proof}
    The set in \eqref{limsup:junction:measure} is contained in the union, over the $(d-2)$-dimensional faces $\Gamma$ of $\Lambda$, of the sets $\{x:\operatorname{dist}(x,\Gamma)<\delta,\ \operatorname{dist}(x,\Sigma)<2\e\}$. For $\delta<\delta_\Sigma$ small, depending on the geometry of $\Sigma$ (the minimal distance between non-adjacent faces and the angles between adjacent faces) and of $\Lambda$ (the size of its faces), each such set is contained in the union of the set $\{x:\operatorname{dist}(x,\partial\Gamma)<\delta,\ \operatorname{dist}(x,\Sigma)<2\e\}$, where $\partial\Gamma$ is the relative boundary of $\Gamma$ (empty if $d=2$), and of a tubular neighbourhood of $\Gamma$ whose $2$-dimensional cross-section is the intersection of a disc of radius $\delta$ with the $2\e$-neighbourhood of the finitely many half-lines (or of the single line, if $\Gamma$ lies in the relative interior of a face of $\Sigma$) along which the faces of $\Sigma$ adjacent to $\Gamma$ meet the plane of the cross-section; the area of this cross-section is bounded by $C\e\delta$, with $C$ depending only on the maximal number of faces of $\Sigma$ meeting at a $(d-2)$-face, so that the tubular neighbourhood has measure at most $C\e\delta\,\mathcal H^{d-2}(\Gamma)$. The neighbourhood of $\partial\Gamma$, which is not negligible when $\delta$ is comparable to the size of $\Gamma$, has measure at most $C_\Lambda\e\delta^2$, with $C_\Lambda$ depending on $\Sigma$ and on $\Lambda$; summing over the finitely many faces $\Gamma$ of $\Lambda$ and taking $\delta_\Sigma$ so small that $C_\Lambda\delta_\Sigma$ is bounded by a multiple of $\mathcal H^{d-2}(\Lambda)$, \eqref{limsup:junction:measure} follows. This is the only point where $\delta_\Sigma$ and $c_\Sigma$ depend on $\Lambda$. The energy estimate is then obtained by repeating verbatim the proof of Lemma~\ref{Lemma:GLiminf:1}, replacing the sets $C^\sigma_\delta$ and $\hat C^\sigma_\delta$ used there by
    $\{x\in(\Lambda)^\delta:\operatorname{dist}(x,\Sigma)<\sigma\}$ and $\{x\in(\Lambda)^\delta:\operatorname{dist}(x,\Sigma)\ge\sigma\}$ respectively, and \eqref{Convolution:uniform}--\eqref{Convolution:zerograd} by the analogous properties of $u*\theta_\e$: all its derivatives of order $j\ge1$ are bounded by $C_\theta\e^{-j}$ and vanish at a distance larger than $\e$ from $\Sigma$. 
\end{proof}

\begin{lemma}[Recovery sequence on a single face]\label{Lemma:limsup-face}
    Let $P$ be a bounded polyhedron of dimension $d-1$ containing $0$, with normal $\nu$, let $\rho>0$ and let $P_\rho$ be as in \eqref{def:prism}. Then for every $\eta>0$ there exists a sequence $\{u_\e\}\subset H^{k+s}(P_\rho)$ such that $u_\e\to w^\nu$ in $\elle2(P_\rho)$ and
    \begin{equation}\label{limsup:face}
        \limsup_{\e\to0^+}\Big(\frac1\e\int_{P_\rho}W(u_\e)\,dx+\e^{2(k+s)-1}\semin{u_\e}{k+s}^2(P_\rho,\R^d)\Big)\leq\big(\psi(\nu)+\eta\big)\H(P).
    \end{equation}
\end{lemma}
\begin{proof}
    Without loss of generality $\nu=e_d$ and we omit the superscript $\nu$. By the definition \eqref{gamma:psi} of $\psi$, given $\eta>0$ there are $\e_*\in(0,1)$, a basis $\mathcal B\in\mathcal O(\nu)$, and $u_*\in X^{\mathcal B}$ with
    \begin{equation}\label{limsup:face:almostopt}
        \frac1{\e_*}\int_{Q}W(u_*)\,dx+\e_*^{2(k+s)-1}\semin{u_*}{k+s}^2(V,\R^d)\leq\psi(e_d)+\eta.
    \end{equation}
    Define $u_\e(x):=u_*\big(\tfrac{\e_*}{\e}x\big)$. Since $u_*(x)=\pm1$ for $\pm x_d\ge\frac12$, the sequence $\{u_\e\}$ converges to $w$ in $\elle2_{\rm loc}(\R^d)$. Consider the $(d-1)$-dimensional cube $Q^{(d-1)}:=Q\cap\{x_d=0\}$ and set
    \[Z_\e:=\big\{\alpha\in\Z^d:\ \alpha_d=0,\ (\alpha+Q^{(d-1)})\cap\big(\tfrac{\e_*}\e P\big)\ne\emptyset\big\},\]
    so that $\big(\tfrac{\e}{\e_*}\big)^{d-1}\#Z_\e\to\H(P)$ as $\e\to0^+$. Here $\Z^d$ is understood as the lattice generated by $\mathcal B$ and $Q^{(d-1)}$ as the corresponding cell; the counting is insensitive to the orientation of the lattice inside the hyperplane $\Pi_\nu$, which is why the infimum over $\mathcal O(\nu)$ in \eqref{gamma:psi} creates no difficulty here.
    By Remark~\ref{Rmk:rescaling}, a change of variables and the $\nu_i$-periodicity of $u_*$ give
    \[
    \frac1\e\int_{P_\rho}W(u_\e)\,dx=\Big(\frac{\e}{\e_*}\Big)^{d-1}\frac1{\e_*}\int_{\frac{\e_*}{\e}P_\rho\cap S}W(u_*)\,dx
    \leq\Big(\frac{\e}{\e_*}\Big)^{d-1}\#Z_\e\cdot\frac1{\e_*}\int_QW(u_*)\,dx,
    \]
    where $S:=\{x:\abs{x_d}<\frac12\}$ and we used that $W(u_*)=0$ outside $S$. Similarly,
    \[
    \e^{2(k+s)-1}\semin{u_\e}{k+s}^2(P_\rho,\R^d)\leq\Big(\frac{\e}{\e_*}\Big)^{d-1}\#Z_\e\cdot\e_*^{2(k+s)-1}\semin{u_*}{k+s}^2(V,\R^d).
    \]
    Combining the last three displays with \eqref{limsup:face:almostopt} gives \eqref{limsup:face}.
\end{proof}

\begin{lemma}[Recovery sequence for a polyhedral interface]\label{Lemma:limsup-poly}
    Let $u\in BV_{\rm loc}(\R^d;\{-1,1\})$, and assume that there exists a bounded polyhedral set $\Sigma$ of dimension $d-1$ such that $S_u=\Sigma$. For $\rho>0$ let $\Sigma_\rho:=\{x\in\R^d:\operatorname{dist}(x,\Sigma)<\rho/2\}$. Then for every $\sigma>0$ there exist $\rho>0$ and $\delta\in(0,\rho)$ with the following property: for every $\e>0$, there exists $v_\e\in H^{k+s}(\Sigma_\rho)$ such that $v_\e\to u$ in $\elle2(\Sigma_\rho)$, $v_\e=u$ on $\Sigma_\rho\setminus\Sigma_{\rho-\delta}$ for $\e$ small, and for every open set $U\subset\R^d$,
    \begin{equation}\label{limsup:poly:local}
    \limsup_{\e\to0^+}F_\e(v_\e;\Sigma_\rho\cap U)\leq\int_{\Sigma\cap(U)^{\sigma}}\psi(\nu_u)\,d\H+\sigma ,
    \end{equation}
    where $(U)^\sigma$ is the $\sigma$-enlargement of $U$. In particular (with $U=\R^d$) $\limsup_{\e\to0^+}F_\e(v_\e;\Sigma_\rho)\le\int_\Sigma\psi(\nu_u)\,d\H+\sigma$.
\end{lemma}
\begin{proof}
    Let $F^1,\dots,F^m$ be the $(d-1)$-dimensional faces of $\Sigma$, with normals $\nu^1,\dots,\nu^m$ oriented so that $u=w^{\nu^i}(\cdot-x)$ near every point $x$ of the relative interior of $F^i$; recall that the relative boundary of each $F^i$ is contained in $\Sigma^{d-2}$. We partition each $F^i$ into finitely many bounded convex polyhedra  $F^{i,1},\dots,F^{i,m_i}$ of dimension $d-1$, pairwise disjoint up to $\H$-null sets, with $\operatorname{diam}F^{i,j}<\sigma/4$, and we let $\Lambda\supset\Sigma^{d-2}$ be the union of the relative boundaries of all the $F^{i,j}$: a bounded polyhedral set of dimension $d-2$ contained in $\Sigma$, with $\mathcal H^{d-2}(\Lambda)\le C(\Sigma)/\sigma$. Let $\delta_\Sigma$, $c_\Sigma$, and $c_1$ be as in Lemma~\ref{Lemma:limsup-junction} for this choice of $\Lambda$; they depend on $\sigma$ through $\Lambda$, but not on the parameter $\hat\sigma$ introduced next. Fix $\eta>0$ with $\eta\H(\Sigma)<\sigma/4$ and $\hat\sigma\in(0,\min\{\sigma,\delta_\Sigma\})$, to be further reduced at the end of the proof. The remaining parameters are chosen in the following order.

    (a) \emph{The polyhedra $R^{i,j}$ and the width $\rho$.} Let $R^{i,j}:=\{y\in F^{i,j}:\operatorname{dist}(y,\partial F^{i,j})>\hat\sigma/4\}$, a bounded convex polyhedron of dimension $d-1$ contained in the relative interior of $F^{i,j}$. 
    Taking $\hat\sigma$ smaller if necessary (depending only on the geometry of $\Sigma$, and of the partition), we may choose $\rho\in(0,\hat\sigma/4)$ such that the prisms $R^{i,j}_\rho$, built as in \eqref{def:prism} on $R^{i,j}$ with normal $\nu^i$, have pairwise disjoint closures and satisfy $\operatorname{dist}(R^{i,j}_\rho,\Sigma\setminus F^{i,j})\ge\rho$; in particular $u=w^{\nu^i}(\cdot-x^{i,j})$ on $R^{i,j}_\rho$, where $x^{i,j}\in F^{i,j}$ is a fixed point.

    (b) \emph{The modification parameter $\delta$.} By Lemma~\ref{Lemma:limsup-face} (applied after a translation) there are sequences $\{u^{i,j}_\e\}\subset H^{k+s}(R^{i,j}_\rho)$ with $u^{i,j}_\e\to u$ in $\elle2(R^{i,j}_\rho)$ and
    \begin{equation}\label{limsup:poly:face}
        \limsup_{\e\to0^+}\Big(\frac1\e\int_{R^{i,j}_\rho}W(u^{i,j}_\e)\,dx+\e^{2(k+s)-1}\semin{u^{i,j}_\e}{k+s}^2(R^{i,j}_\rho,\R^d)\Big)\leq(\psi(\nu^i)+\eta)\H(R^{i,j}).
    \end{equation}
    Let $\delta_{R^{i,j}_\rho}$ be the constants given by Theorem~\ref{Theo:Modification} for the prisms $R^{i,j}_\rho$, and fix
    \[
    \delta\in\big(0,\min\{\hat\sigma,\rho/2,\min_{i,j}\delta_{R^{i,j}_\rho}\}\big).
    \]
    By Theorem~\ref{Theo:Modification} there are $\{v^{i,j}_\e\}\subset H^{k+s}_{\rm loc}(R^{i,j}_\rho)\cap\elle2(R^{i,j}_\rho)$ with $v^{i,j}_\e\to u$ in $\elle2(R^{i,j}_\rho)$, $v^{i,j}_\e=w^{\nu^i}(\cdot-x^{i,j})*\theta_\e$ on $R^{i,j}_\rho\setminus(R^{i,j}_\rho)_{\delta/2}$, and
    \begin{equation}\label{limsup:poly:modif}
        \limsup_{\e\to0^+}F_\e(v^{i,j}_\e;R^{i,j}_\rho)\leq\limsup_{\e\to0^+}F_\e(u^{i,j}_\e;R^{i,j}_\rho)+\kappa_1^{i,j}\delta\leq(\psi(\nu^i)+\eta)\H(R^{i,j})+\kappa_1^{i,j}\hat\sigma,
    \end{equation}
    where $\kappa_1^{i,j}$ depends on $R^{i,j}_\rho$ only through the constant $C_{R^{i,j}_\rho}$ of \eqref{proof:modtheo:Stripes difference}, which is bounded by a constant depending on $\Sigma$ times $\mathcal H^{d-2}(\partial R^{i,j})\le \mathcal H^{d-2}(\partial F^{i,j})$, the inequality by the convexity of $R^{i,j}\subset F^{i,j}$; hence
    \[\sum_{i,j}\kappa_1^{i,j}\le C(\Sigma,\sigma,k,s,\anor\cdot,W,\theta),\]
    a quantity independent of $\hat\sigma$. Since $v^{i,j}_\e$ coincides with a smooth function near $\partial R^{i,j}_\rho$, it belongs to $H^{k+s}(R^{i,j}_\rho)$.

    (c) \emph{The polyhedra $P^{i,j}$.} Set $P^{i,j}:=\{y\in R^{i,j}:\operatorname{dist}(y,\partial R^{i,j})\ge\delta/2\}$. Then $P^{i,j}\Subset R^{i,j}$, and every $x=y+t\nu^i\in R^{i,j}_\rho\setminus P^{i,j}_\rho$ with $\abs t<\rho/2$ satisfies $\operatorname{dist}(x,\partial R^{i,j}_\rho)\le\operatorname{dist}(y,\partial R^{i,j})<\delta/2$, so that
    \begin{equation}\label{limsup:poly:collar}
        R^{i,j}_\rho\setminus P^{i,j}_\rho\subset R^{i,j}_\rho\setminus(R^{i,j}_\rho)_{\delta/2}.
    \end{equation}
    Moreover, every point of $F^{i,j}\setminus P^{i,j}$ is at distance less than $\hat\sigma/4+\delta/2<\hat\sigma/2$ from $\partial F^{i,j}\subset\Lambda$, and every point of $\Sigma_\rho$ is at distance less than $\rho/2<\hat\sigma/8$ from $\Sigma$; hence
    \begin{equation}\label{limsup:poly:cover}
        \Sigma_\rho\setminus\bigcup_{i,j}P^{i,j}_\rho\subset(\Lambda)^{\hat\sigma}.
    \end{equation}

    (d) \emph{The recovery sequence.} Define $v_\e:=v^{i,j}_\e$ on $R^{i,j}_\rho$ and $v_\e:=u*\theta_\e$ on $A_\rho:=\Sigma_\rho\setminus\bigcup_{i,j}R^{i,j}_\rho$. For $\e<\rho$ we have $u*\theta_\e=w^{\nu^i}(\cdot-x^{i,j})*\theta_\e$ on $(R^{i,j}_\rho)^{\e}$, because $\operatorname{dist}(R^{i,j}_\rho,\Sigma\setminus F^{i,j})\ge\rho$ and $\theta_\e$ is supported in $B_\e(0)$; hence $v_\e$ coincides with $u*\theta_\e$ on a neighbourhood of $\partial R^{i,j}_\rho$ in $\Sigma_\rho$, so that $v_\e\in H^{k+s}(\Sigma_\rho)$, and by \eqref{limsup:poly:collar}
    \begin{equation}\label{limsup:poly:v-outside}
        v_\e=u*\theta_\e\qquad\text{on }\Sigma_\rho\setminus\bigcup_{i,j}P^{i,j}_\rho .
    \end{equation}
    Clearly $v_\e\to u$ in $\elle2(\Sigma_\rho)$, and $v_\e=u$ on $\Sigma_\rho\setminus\Sigma_{\rho-\delta}$ for $\e<(\rho-\delta)/2$, since there both $u*\theta_\e$ and $w^{\nu^i}(\cdot-x^{i,j})*\theta_\e$ coincide with $u$.

    (e) \emph{The energy estimate.} Let $U\subset\R^d$ be open, and let $\mathcal I_U$ be the set of the pairs $(i,j)$ such that $R^{i,j}_\rho\cap U\ne\emptyset$; for $(i,j)\in\mathcal I_U$ we have $F^{i,j}\subset(U)^{\rho/2+\sigma/4}\subset(U)^\sigma$, because $\operatorname{diam}F^{i,j}<\sigma/4$. By additivity of the potential term, by \eqref{limsup:poly:v-outside}--\eqref{limsup:poly:cover}, since $(u*\theta_\e)(x)=\pm1$ for $x\notin\Sigma_{2\e}$ and $\abs{u*\theta_\e}\le1$, and by \eqref{limsup:junction:measure},
    \begin{equation}\label{limsup:poly:W}
    \begin{split}
        \frac1\e\int_{\Sigma_\rho\cap U}W(v_\e)\,dx&\leq\sum_{(i,j)\in\mathcal I_U}\frac1\e\int_{R^{i,j}_\rho}W(v^{i,j}_\e)\,dx+\frac{M_W}\e\mathcal L^d\big((\Lambda)^{\hat\sigma}\cap\Sigma_{4\e}\big)\\
        &\leq\sum_{(i,j)\in\mathcal I_U}\frac1\e\int_{R^{i,j}_\rho}W(v^{i,j}_\e)\,dx+M_Wc_\Sigma\hat\sigma\mathcal H^{d-2}(\Lambda).
    \end{split}
    \end{equation}
    For the seminorm we use the inclusion
    \begin{multline*}
    (\Sigma_\rho\cap U)^{\times2}\subset\bigcup_{(i,j)\in\mathcal I_U}(R^{i,j}_\rho\times R^{i,j}_\rho)\cup\bigcup_{i,j}\Big[\big(P^{i,j}_\rho\times(\Sigma_\rho\setminus R^{i,j}_\rho)\big)\cup\big((\Sigma_\rho\setminus R^{i,j}_\rho)\times P^{i,j}_\rho\big)\Big]\\
    \cup\Big(\Sigma_\rho\setminus\bigcup_{i,j}P^{i,j}_\rho\Big)^{\times2}\cup\bigcup_{(i,j)\ne(i',j')}(R^{i,j}_\rho\times R^{i',j'}_\rho),
    \end{multline*}
    which, together with \eqref{limsup:poly:v-outside} and \eqref{limsup:poly:cover}, gives
    \begin{equation}\label{limsup:poly:J}
    \begin{split}
        \e^{2(k+s)-1}&\semin{v_\e}{k+s}^2(\Sigma_\rho\cap U)\leq\sum_{(i,j)\in\mathcal I_U}\e^{2(k+s)-1}\semin{v^{i,j}_\e}{k+s}^2(R^{i,j}_\rho)\\
        &+2\sum_{i,j}\e^{2(k+s)-1}\semin{v_\e}{k+s}^2(P^{i,j}_\rho,\Sigma_\rho\setminus R^{i,j}_\rho)\\
        &+\e^{2(k+s)-1}\semin{u*\theta_\e}{k+s}^2\big((\Lambda)^{\hat\sigma}\big)
        +\sum_{(i,j)\ne(i',j')}\e^{2(k+s)-1}\semin{v_\e}{k+s}^2(R^{i,j}_\rho,R^{i',j'}_\rho).
    \end{split}
    \end{equation}
    We claim that $\e^{2k-1}\int_{\Sigma_\rho}\abs{\Der kv_\e}^2dx$ is bounded uniformly in $\e$. On $(R^{i,j}_\rho)_{\delta/2}$ this follows from Theorem~\ref{Theo:interpolation} (applied with $A=(R^{i,j}_\rho)_{\delta/2}$ and $\Omega=R^{i,j}_\rho$, which is allowed for $c_k\e<\delta/2$) and from \eqref{limsup:poly:modif}; on the rest of $\Sigma_\rho$, the function $v_\e$ coincides with the mollification of a function with a polyhedral jump set, so that $\abs{\Der kv_\e}\le C_\theta\e^{-k}$ there and $\Der kv_\e=0$ at a distance larger than $\e$ from $\Sigma$, whence $\e^{2k-1}\int\abs{\Der kv_\e}^2dx\le C_\theta^2\e^{-1}\mathcal L^d(\Sigma_{2\e})\le C$. Since $\operatorname{dist}(P^{i,j}_\rho,\Sigma_\rho\setminus R^{i,j}_\rho)>0$ and $\operatorname{dist}(R^{i,j}_\rho,R^{i',j'}_\rho)>0$ for $(i,j)\ne(i',j')$, Lemma~\ref{Lemma:energy-distant-sets} and the claim show that the second and fourth groups of terms in \eqref{limsup:poly:J} tend to $0$ as $\e\to0^+$; the third one is bounded by $c_1\hat\sigma\mathcal H^{d-2}(\Lambda)$ by Lemma~\ref{Lemma:limsup-junction}. Combining \eqref{limsup:poly:modif}, \eqref{limsup:poly:W} and \eqref{limsup:poly:J}, and using $\sum_{(i,j)\in\mathcal I_U}\psi(\nu^i)\H(R^{i,j})\le\int_{\Sigma\cap(U)^\sigma}\psi(\nu_u)\,d\H$, we obtain
    \begin{eqnarray*}
    \limsup_{\e\to0^+}F_\e(v_\e;\Sigma_\rho\cap U)&\leq&\int_{\Sigma\cap(U)^\sigma}\psi(\nu_u)\,d\H+\eta\H(\Sigma)\\
    &&+\Big(\sum_{i,j}\kappa_1^{i,j}\Big)\hat\sigma+(M_Wc_\Sigma+c_1)\hat\sigma\mathcal H^{d-2}(\Lambda).
    \end{eqnarray*}
    Since $\eta\H(\Sigma)<\sigma/4$, and since $\sum_{i,j}\kappa_1^{i,j}$, $c_\Sigma$, $c_1$ and $\mathcal H^{d-2}(\Lambda)$ are independent of $\hat\sigma$, the conclusion \eqref{limsup:poly:local} follows by taking $\hat\sigma$ small enough.
\end{proof}

\begin{proof}[Proof of Theorem {\rm\ref{Theo:Gammalimsup}}]
    By \cite[Lemma 3.1]{Baldo}, for every $u\in\BVom$ there exists a sequence $\{z_m\}$ in $\BVom$ converging to $u$ in $\elleom2$ and such that $z_m$ is the restriction to $\Omega$ of a function $\hat z_m\in BV_{\rm loc}(\R^d;\{-1,1\})$ whose jump set $S_{\hat z_m}=\Sigma_m$ is a bounded polyhedral set of dimension $d-1$, with $\H(\Sigma_m\cap\partial\Omega)=0$ and $\H(S_{z_m})=\H(\Sigma_m\cap\Omega)\to\H(S_u)$ (see also \cite[Theorem 1.1]{CCLPS26}).
    Since $\psi$ is continuous on $\Sd$ by Proposition~\ref{Prop:psi-continuity}, and since $0<\inf_{\Sd}\psi\le\sup_{\Sd}\psi<+\infty$ by Proposition~\ref{Prop:psi-bounds}, Reshetnyak's continuity theorem (see e.g. \cite{Spector}) yields
    \[\lim_{m\to+\infty}\int_{S_{z_m}}\psi(\nu_{z_m})\,d\H=\int_{S_u}\psi(\nu_u)\,d\H.\]
    Since $F''(\cdot;\Omega)$ is lower semicontinuous with respect to the convergence in $\elleom2$, it suffices to prove \eqref{limsup:main} for $u\in\BVom$ which is the restriction to $\Omega$ of a function $\hat u\in BV_{\rm loc}(\R^d;\{-1,1\})$ with $S_{\hat u}=\Sigma$ a bounded polyhedral set of dimension $d-1$ such that $\H(\Sigma\cap\partial\Omega)=0$; then $S_u=\Sigma\cap\Omega$.

    In this case, given $\sigma>0$ let $0<\delta<\rho$ and $v_\e\in H^{k+s}(\Sigma_\rho)$ be as in Lemma~\ref{Lemma:limsup-poly}, applied to $\hat u$, and define $u_\e:=v_\e$ on $\Sigma_\rho\cap\Omega$ and $u_\e:=u$ on $\Omega\setminus\Sigma_\rho$; then $u_\e\in\Hks$, $u_\e\to u$ in $\elleom2$, and $u_\e=u$ on $\Omega\setminus\Sigma_{\rho-\delta}$ for $\e$ small, so that
    $\frac1\e\int_\Omega W(u_\e)\,dx=\frac1\e\int_{\Sigma_\rho\cap\Omega}W(v_\e)\,dx$, because $W(u)=0$ almost everywhere. Moreover, from
    \begin{multline*}
    \Omega\times\Omega\subset\big((\Sigma_\rho\cap\Omega)\times(\Sigma_\rho\cap\Omega)\big)\cup\big(\Sigma_{\rho-\delta}\times(\Omega\setminus\Sigma_\rho)\big)\\
    \cup\big((\Omega\setminus\Sigma_\rho)\times\Sigma_{\rho-\delta}\big)\cup\big((\Omega\setminus\Sigma_{\rho-\delta})\times(\Omega\setminus\Sigma_{\rho-\delta})\big)
    \end{multline*}
    and from $\Der ku_\e=\Der ku=0$ on $\Omega\setminus\Sigma_{\rho-\delta}$ we get
    \[
    \e^{2(k+s)-1}\semin{u_\e}{k+s}^2(\Omega)\leq\e^{2(k+s)-1}\Big(\semin{v_\e}{k+s}^2(\Sigma_\rho\cap\Omega)+2\semin{v_\e}{k+s}^2\big(\Sigma_{\rho-\delta},\Omega\setminus\Sigma_\rho\big)\Big),
    \]
    and the last term tends to $0$ by Lemma~\ref{Lemma:energy-distant-sets}, the two sets being at distance $\delta/2$, since the quantity $\e^{2k-1}\int_{\Sigma_\rho}\abs{\Der kv_\e}^2dx$ is bounded uniformly in $\e$, as shown in the proof of Lemma~\ref{Lemma:limsup-poly}. Hence, by \eqref{limsup:poly:local} with $U=\Omega$, we get
    \[
    F''(u;\Omega)\le\limsup_{\e\to0^+} F_\e(u_\e;\Omega)\le\limsup_{\e\to0^+}F_\e(v_\e;\Sigma_\rho\cap\Omega)\le\int_{\Sigma\cap(\Omega)^\sigma}\psi(\nu_u)\,d\H+\sigma .
    \]
    As $\sigma\to0^+$, the sets $\Sigma\cap(\Omega)^\sigma$ decrease to $\Sigma\cap\overline\Omega$, and $\H(\Sigma\cap\overline\Omega)=\H(\Sigma\cap\Omega)=\H(S_u)$ because $\H(\Sigma\cap\partial\Omega)=0$; since $\psi$ is bounded, we obtain \eqref{limsup:main}.
\end{proof}

\begin{proof}[Proof of Theorem {\rm\ref{Theo:Gammalimit}}]
    Combine Theorem~\ref{Theo:compactness}, Theorem~\ref{Theo:Gammaliminf} and Theorem~\ref{Theo:Gammalimsup}.
\end{proof}

\section*{Acknowledgements:}
We wish to thank Giovanni Leoni for kindly answering our questions on higher-order interpolation estimates and Alec Jacopo Almo Schiavoni Piazza for the conversation on the properties of matrix norms that led to the final version of the interpolation lemma. 
A.B. is grateful for the hospitality at SISSA and to all the very interactive participants in the course ``Singular perturbations in fractional Sobolev spaces'' at SISSA in the Winter semester 2024-2025, after which this work was initiated.  

A.B. and M.P. are members of the GNAMPA group of INdAM. M.P. was supported by the Italian Ministry of University and Research (MUR) through the programme ``Fondo Italiano per la Scienza'' (FIS~3), project ``Modern challEnges in Geometric Analysis -- MEGA'' (PI: N.~Gigli), CUP G53C25000920001.

\medskip
The authors used Claude Opus 5.5 (Anthropic) as a writing assistant throughout the preparation of this manuscript and to independently re-derive and check the computations, constants, and bibliographic references. All the statements and proofs have been verified by the authors, who are solely responsible for the content.

\medskip
The authors declare no conflicts of interests.

\bibliographystyle{abbrv} 
\bibliography{bibliografia} 

@article {BMS,
    AUTHOR = {Braides, Andrea and Maslennikov, Mikhail and Sigalotti, Laura},
     TITLE = {Homogenization by blow-up},
   JOURNAL = {Appl. Anal.},
  FJOURNAL = {Applicable Analysis. An International Journal},
    VOLUME = {87},
      YEAR = {2008},
    NUMBER = {12},
     PAGES = {1341--1356},
      ISSN = {0003-6811,1563-504X},
   MRCLASS = {35B27 (49J45)},
  MRNUMBER = {2482386},
MRREVIEWER = {Dmitry\ Golovaty},
       DOI = {10.1080/00036810802555458},
       URL = {https://doi.org/10.1080/00036810802555458},
}

@article {FMu,
    AUTHOR = {Fonseca, Irene and M\"uller, Stefan},
     TITLE = {Quasi-convex integrands and lower semicontinuity in {$L^1$}},
   JOURNAL = {SIAM J. Math. Anal.},
  FJOURNAL = {SIAM Journal on Mathematical Analysis},
    VOLUME = {23},
      YEAR = {1992},
    NUMBER = {5},
     PAGES = {1081--1098},
      ISSN = {0036-1410},
   MRCLASS = {49J45 (49Q20)},
  MRNUMBER = {1177778},
MRREVIEWER = {Anna\ Salvadori},
       DOI = {10.1137/0523060},
       URL = {https://doi.org/10.1137/0523060},
}

@article {AmbBra,
    AUTHOR = {Ambrosio, Luigi and Braides, Andrea},
     TITLE = {Functionals defined on partitions in sets of finite perimeter.
              {II}.\ {S}emicontinuity, relaxation and homogenization},
   JOURNAL = {J. Math. Pures Appl. (9)},
  FJOURNAL = {Journal de Math\'ematiques Pures et Appliqu\'ees. Neuvi\`eme
              S\'erie},
    VOLUME = {69},
      YEAR = {1990},
    NUMBER = {3},
     PAGES = {307--333},
      ISSN = {0021-7824},
   MRCLASS = {49J45 (49K10)},
  MRNUMBER = {1070482},
}

@article{ABS-full,
    AUTHOR = {Alberti, Giovanni and Bouchitt\'e, Guy and Seppecher, Pierre},
     TITLE = {Phase transition with the line-tension effect},
   JOURNAL = {Arch. Rational Mech. Anal.},
  FJOURNAL = {Archive for Rational Mechanics and Analysis},
    VOLUME = {144},
      YEAR = {1998},
    NUMBER = {1},
     PAGES = {1--46},
      ISSN = {0003-9527},
   MRCLASS = {76M30 (49Q20 58E50 76B45)},
  MRNUMBER = {1657316},
MRREVIEWER = {Matthias\ Wilhelm\ Winter},
       DOI = {10.1007/s002050050111},
       URL = {https://doi.org/10.1007/s002050050111},
}

@incollection{Gurtin,
    AUTHOR = {Gurtin, Morton E.},
     TITLE = {Some results and conjectures in the gradient theory of phase
              transitions},
 BOOKTITLE = {Metastability and incompletely posed problems ({M}inneapolis,
              {M}inn., 1985)},
    SERIES = {IMA Vol. Math. Appl.},
    VOLUME = {3},
     PAGES = {135--146},
 PUBLISHER = {Springer, New York},
      YEAR = {1987},
      ISBN = {0-387-96462-2},
   MRCLASS = {76T05 (35R35 73B99 80A20)},
  MRNUMBER = {870014},
MRREVIEWER = {C.\ Eugene\ Wayne},
       DOI = {10.1007/978-1-4613-8704-6\_9},
       URL = {https://doi.org/10.1007/978-1-4613-8704-6_9},
}

@article{FonsecaMantegazza,
  author    = {I. Fonseca and C. Mantegazza},
  title     = {Second order singular perturbation models for phase transitions},
  journal   = {SIAM J. Math. Anal.},
  volume    = {{31}},
  pages     = {1121--1143},
  year      = {2000}
}

@article{FonsecaTartar,
  author    = {I. Fonseca and L. Tartar},
  title     = {The gradient theory of phase transitions for systems with two potential wells},
  journal   = {Proc. Roy. Soc. Edinburgh Sect. A},
  volume    = {{111}},
  number    = {1--2},
  pages     = {89--102},
  year      = {1989}
}

@article{Modica,
  author    = {L. Modica},
  title     = {The gradient theory of phase transitions and the minimal interface criterion},
  journal   = {Arch. Ration. Mech. Anal.},
  volume    = {{98}},
  pages     = {123--142},
  year      = {1987}
}

@article{ModicaMortola,
  author    = {L. Modica and S. Mortola},
  title     = {Un esempio di {{$\Gamma^-$}}-convergenza},
  journal   = {Boll. Un. Mat. It. B},
  volume    = {{14}},
  pages     = {285--299},
  year      = {1977}
}

@article{CahnHilliard,
  author    = {J. W. Cahn and J. E. Hilliard},
  title     = {Free energy of a nonuniform system. {I}. {I}nterfacial free energy},
  journal   = {J. Chem. Phys.},
  volume    = {{28}},
  number    = {2},
  pages     = {258--267},
  year      = {1958}
}

@article{ABS,
    AUTHOR = {Alberti, Giovanni and Bouchitt\'e, Guy and Seppecher, Pierre},
     TITLE = {Un r\'esultat de perturbations singuli\`eres avec la norme
              {$H^{1/2}$}},
   JOURNAL = {C.R. Acad. Sci. Paris S\'er. I Math.},
  FJOURNAL = {Comptes Rendus de l'Acad\'emie des Sciences. S\'erie I.
              Math\'ematique},
    VOLUME = {319},
      YEAR = {1994},
    NUMBER = {4},
     PAGES = {333--338},
      ISSN = {0764-4442},
   MRCLASS = {49J45 (35B25)},
  MRNUMBER = {1289307},
}

@article {BDS-higherorder,
    AUTHOR = {Brusca, Giuseppe Cosma and Donati, Davide and Solci,
              Margherita},
     TITLE = {Higher-order singular perturbation models for phase
              transitions},
   JOURNAL = {SIAM J. Math. Anal.},
  FJOURNAL = {SIAM Journal on Mathematical Analysis},
    VOLUME = {57},
      YEAR = {2025},
    NUMBER = {3},
     PAGES = {3146--3170},
      ISSN = {0036-1410,1095-7154},
   MRCLASS = {49J45 (35B25 35Q56 49J10 74A50)},
  MRNUMBER = {4918627},
       DOI = {10.1137/24M1715325},
       URL = {https://doi.org/10.1137/24M1715325},
}

@book{BraidesBook,
    AUTHOR = {Braides, Andrea},
     TITLE = {{$\Gamma$}-convergence for {B}eginners},
    SERIES = {Oxford Lecture Series in Mathematics and its Applications},
    VOLUME = {22},
 PUBLISHER = {Oxford University Press, Oxford},
      YEAR = {2002},
     PAGES = {xii+218},
      ISBN = {0-19-850784-4},
   MRCLASS = {49-02 (35B27 49J45 49K40 74Q05)},
  MRNUMBER = {1968440},
MRREVIEWER = {Ilaria\ Fragal\`a},
       DOI = {10.1093/acprof:oso/9780198507840.001.0001},
       URL = {https://doi.org/10.1093/acprof:oso/9780198507840.001.0001},
}

@book{DalMasoBook,
    author = {Dal Maso, Gianni},
    title = {An Introduction to {{$\Gamma$}}-Convergence},
    publisher = {Birkh{\"a}user Boston, MA},
    year = {2012},
    month = {12},
    isbn={978-0-8176-3679-1},
    doi = {https://doi.org/10.1007/978-1-4612-0327-8}
}

@book {MR4567945,
    AUTHOR = {Leoni, Giovanni},
     TITLE = {A {F}irst {C}ourse in {F}ractional {S}obolev {S}paces},
    SERIES = {Graduate Studies in Mathematics},
    VOLUME = {229},
 PUBLISHER = {American Mathematical Society, Providence, RI},
      YEAR = {2023},
     PAGES = {xv+586},
      ISBN = {[9781470468989]; [9781470472535]; [9781470472528]},
   MRCLASS = {46-01 (30H05 35R11 42Bxx 42C40 46E35)},
  MRNUMBER = {4567945},
MRREVIEWER = {E.\ S.\ Dubtsov},
       DOI = {10.1090/gsm/229},
       URL = {https://doi.org/10.1090/gsm/229},
}

@Article{DalFonLeo16,
  author = {Dal Maso, Gianni and Fonseca, Irene and Leoni, Giovanni },
  title = {Asymptotic Analysis of Second Order Nonlocal Cahn-Hilliard-Type Functionals },
  journal = {Trans. Amer. Math. Soc. },
  year = {2018 },
  doi = {https://doi.org/10.1090/tran/7151 },
  volume = {370 },
  number = {4 },
  pages = {2785–2823 }
}

@article {SVa-nonlocal-ext,
    AUTHOR = {Savin, Ovidiu and Valdinoci, Enrico},
     TITLE = {{$\Gamma$}-convergence for nonlocal phase transitions},
   JOURNAL = {Ann. Inst. H. Poincar{\'e} C Anal. Non Lin{\'e}aire},
    VOLUME = {29},
      YEAR = {2012},
    NUMBER = {4},
     PAGES = {479--500},
      ISSN = {0294-1449,1873-1430},
   MRCLASS = {35B27 (35J20)},
  MRNUMBER = {2948285},
       DOI = {10.1016/j.anihpc.2012.01.006},
       URL = {https://doi.org/10.1016/j.anihpc.2012.01.006},
}

@article {Picerni-s12,
    AUTHOR = {M. Picerni},
     TITLE = {Analysis for non-local phase transitions close to the critical exponent {$s=\frac{1}{2}$}},
   JOURNAL = {Ric. Mat.},
  FJOURNAL = {Ricerche di Matematica. A Journal of Pure and Applied Mathematics},
    VOLUME = {{74}},
      YEAR = {2025},
    NUMBER = {3},
     PAGES = {1599--1626},
       DOI = {10.1007/s11587-025-00967-9},
}

@article{ADpM-FracPer,
    AUTHOR = {Ambrosio, Luigi and De Philippis, Guido and Martinazzi, Luca},
     TITLE = {Gamma-convergence of nonlocal perimeter functionals},
   JOURNAL = {Manu\-scripta Math.},
  FJOURNAL = {Manuscripta Mathematica},
    VOLUME = {134},
      YEAR = {2011},
    NUMBER = {3-4},
     PAGES = {377--403},
      ISSN = {0025-2611,1432-1785},
   MRCLASS = {49Q15 (49J45 49Q20)},
  MRNUMBER = {2765717},
MRREVIEWER = {Matteo\ Focardi},
       DOI = {10.1007/s00229-010-0399-4},
       URL = {https://doi.org/10.1007/s00229-010-0399-4},
}

@article{Solci-higherorder,
  author    = {M. Solci},
  title     = {Higher-order non-local gradient theory of phase transitions},
  journal   = {Milan J. Math},
  year      = {2025},
  volume={93},
  pages={455--486}
}

@article{PVi-GammaLim-s01,
  author    = {G. Palatucci and S. Vincini},
  title     = {Gamma-convergence for one-dimensional non-local phase transition energies},
  journal   = {Matematiche (Catania)},
  volume    = {{75}},
  pages     = {195--220},
  year      = {2020}
}

@book{AmbrosioFuscoPallara,
    AUTHOR = {Ambrosio, Luigi and Fusco, Nicola and Pallara, Diego},
     TITLE = {Functions of {B}ounded {V}ariation and {F}ree {D}iscontinuity
              {P}roblems},
    SERIES = {Oxford Mathematical Monographs},
 PUBLISHER = {The Clarendon Press, Oxford University Press, New York},
      YEAR = {2000},
     PAGES = {xviii+434},
      ISBN = {0-19-850245-1},
   MRCLASS = {49-02 (49J45 49K10 49Qxx)},
  MRNUMBER = {1857292},
MRREVIEWER = {J.\ E.\ Brothers},
}

@article{SolciSIAM,
author = {Solci, M.},
title = {Nonlocal-Interaction Vortices},
journal = {SIAM Journal on Mathematical Analysis},
volume = {56},
number = {3},
pages = {3430-3451},
year = {2024},
doi = {10.1137/23M1563438},
}

@article{Baldo,
    AUTHOR = {Baldo, Sisto},
     TITLE = {Minimal interface criterion for phase transitions in mixtures
              of {C}ahn-{H}illiard fluids},
   JOURNAL = {Ann. Inst. H. Poincar\'e{} C Anal. Non Lin\'eaire},
  FJOURNAL = {Annales de l'Institut Henri Poincar\'e{} C. Analyse Non
              Lin\'eaire},
    VOLUME = {7},
      YEAR = {1990},
    NUMBER = {2},
     PAGES = {67--90},
      ISSN = {0294-1449,1873-1430},
   MRCLASS = {76A99 (49Q05 76E99 76M30 80A15)},
  MRNUMBER = {1051228},
MRREVIEWER = {John\ M.\ Ball},
       DOI = {10.1016/S0294-1449(16)30304-3},
       URL = {https://doi.org/10.1016/S0294-1449(16)30304-3},
}

@book{EvansGariepy,
  author    = {L. C. Evans and R. F. Gariepy},
  title     = {Measure Theory and Fine Properties of Functions},
  series    = {Studies in Advanced Mathematics},
  publisher = {CRC Press, Boca Raton, FL},
  year      = {1992}
}

@article{Spector,
  author  = {D. Spector},
  title   = {Simple proofs of some results of {R}eshetnyak},
  journal = {Proc. Amer. Math. Soc.},
  volume  = {{139}},
  number  = {5},
  pages   = {1681--1690},
  year    = {2011},
  doi     = {10.1090/S0002-9939-2010-10593-2}
}

@book{SchneiderWeil,
  author    = {R. Schneider and W. Weil},
  title     = {Stochastic and Integral Geometry},
  series    = {Probability and its Applications},
  publisher = {Springer-Verlag, Berlin},
  year      = {2008},
  doi       = {10.1007/978-3-540-78859-1}
}

@article{PSV13,
  author  = {G. Palatucci and O. Savin and E. Valdinoci},
  title   = {Local and global minimizers for a variational energy involving a fractional norm},
  journal = {Ann. Mat. Pura Appl. (4)},
  volume  = {{192}},
  number  = {4},
  pages   = {673--718},
  year    = {2013},
  doi     = {10.1007/s10231-011-0243-9}
}

@incollection{BBM01,
  author    = {J. Bourgain and H. Brezis and P. Mironescu},
  title     = {Another look at {S}obolev spaces},
  booktitle = {Optimal Control and Partial Differential Equations},
  publisher = {IOS Press, Amsterdam},
  pages     = {439--455},
  year      = {2001}
}

@article{MazShap02,
  author  = {V. Maz'ya and T. Shaposhnikova},
  title   = {On the {B}ourgain, {B}rezis, and {M}ironescu theorem concerning limiting embeddings of fractional {S}obolev spaces},
  journal = {J. Funct. Anal.},
  volume  = {{195}},
  number  = {2},
  pages   = {230--238},
  year    = {2002}
}

@article{CCLPS26,
  author  = {A. Carbotti and S. Cito and D. A. {La Manna} and A. Pratelli and G. Stefani},
  title   = {On the approximation of finite perimeter sets},
  journal = {Preprint},
  note    = {\texttt{arXiv:2603.18984}},
  year    = {2026}
}
\bigskip\goodbreak

\end{document}